\documentclass[11pt,a4paper]{amsart}
\usepackage[T1]{fontenc}
\usepackage{lmodern,microtype}
\newcommand{\pairlabel}{\blacklozenge}
\usepackage[a4paper,margin=27mm]{geometry}
\usepackage{amsmath,amssymb,mathtools}
\usepackage[mathcal]{euscript}
\usepackage{mathrsfs}
\usepackage{enumitem}
\usepackage{array}
\usepackage{aliascnt}
\usepackage[hidelinks]{hyperref}
\usepackage[nameinlink,noabbrev]{cleveref}
\numberwithin{equation}{section}
\setlist[enumerate]{leftmargin=2.2em,itemsep=2pt,topsep=3pt}
\allowdisplaybreaks
\newtheorem{theorem}{Theorem}[section]
\newaliascnt{lemma}{theorem}
\newtheorem{lemma}[lemma]{Lemma}
\aliascntresetthe{lemma}
\newaliascnt{proposition}{theorem}
\newtheorem{proposition}[proposition]{Proposition}
\aliascntresetthe{proposition}
\newaliascnt{corollary}{theorem}
\newtheorem{corollary}[corollary]{Corollary}
\aliascntresetthe{corollary}
\newaliascnt{conjecture}{theorem}

\aliascntresetthe{conjecture}
\theoremstyle{definition}
\newaliascnt{definition}{theorem}
\newtheorem{definition}[definition]{Definition}
\aliascntresetthe{definition}
\theoremstyle{remark}
\newaliascnt{remark}{theorem}
\newtheorem{remark}[remark]{Remark}
\aliascntresetthe{remark}
\newaliascnt{example}{theorem}
\newtheorem{example}[example]{Example}
\aliascntresetthe{example}

\crefname{theorem}{theorem}{theorems}
\Crefname{theorem}{Theorem}{Theorems}
\crefname{lemma}{lemma}{lemmas}
\Crefname{lemma}{Lemma}{Lemmas}
\crefname{proposition}{proposition}{propositions}
\Crefname{proposition}{Proposition}{Propositions}
\crefname{corollary}{corollary}{corollaries}
\Crefname{corollary}{Corollary}{Corollaries}
\crefname{conjecture}{conjecture}{conjectures}
\Crefname{conjecture}{Conjecture}{Conjectures}
\crefname{definition}{definition}{definitions}
\Crefname{definition}{Definition}{Definitions}
\crefname{remark}{remark}{remarks}
\Crefname{remark}{Remark}{Remarks}
\crefname{example}{example}{examples}
\Crefname{example}{Example}{Examples}
\newcommand{\C}{\mathbb C}
\newcommand{\Z}{\mathbb Z}
\newcommand{\cO}{\mathcal O}
\newcommand{\cP}{\mathcal P}
\newcommand{\cJ}{\mathcal J}
\newcommand{\cD}{\mathcal D}
\newcommand{\bQ}{\mathbf Q}
\newcommand{\semiinfT}{\mathbf{t}}
\newcommand{\NovikovQ}{\mathsf{Q}}
\newcommand{\gch}{\operatorname{gch}}
\newcommand{\QK}{QK}
\newcommand{\F}{\mathcal F}
\newcommand{\M}{\mathcal M}
\newcommand{\1}{\mathbf 1}
\newcommand{\eps}{\varepsilon}
\newcommand{\spn}{{\mathrm{spin}}}
\newcommand{\bra}[1]{\langle #1\rvert}
\newcommand{\ket}[1]{\lvert #1\rangle}
\newcommand{\braket}[2]{\langle #1\mid #2\rangle}
\title[$q$-difference Toda Hamiltonians and Quantum $K$-theory]
{$q$-difference Toda Hamiltonians\\
and Quantum $K$-theory}
\author[K. Brahma]{Koushik Brahma}
\author[Y. Huang]{Yicen Huang}
\author[T. Ikeda]{Takeshi Ikeda}
\author[T. Kouno]{Takafumi Kouno}
\author[K. Yamaguchi]{Kohei Yamaguchi}
\address{{Waseda University, Faculty of Science and Engineering,
3-4-1 Okubo, Shinjuku-ku Tokyo 169-8555, Japan}}
\date{}
\begin{document}
\begin{abstract}
We present explicit formulas for the full family of commuting $q$-difference Toda Hamiltonians
associated with the $q$-Whittaker polynomials of untwisted classical affine type.
In types $\mathrm B_n$, $\mathrm C_n$, and $\mathrm D_n$, we express the Hamiltonians
at non-spin nodes in terms of transfer matrices and those at spin nodes as sums over signs.
Using the $K$-theory of the semi-infinite flag manifold, we show that specializing the
Hamiltonians at $q=1$ yields the defining relations for a Borel-type presentation of the
equivariant quantum $K$-ring $\QK_T(G/B)$ of the flag variety $G/B$.
\end{abstract}
\maketitle
\raggedbottom
\enlargethispage{8pt}

\section{Introduction}
The defining relations of the quantum cohomology ring of the flag variety
$G/B$ are given, as Kim \cite{KimToda} showed, by the integrals of motion
of the nonperiodic Toda lattice for the Langlands dual group $G^\vee$.
In quantum $K$-theory, Givental and Lee
\cite{GiventalLee} conjectured that the $\cJ$-function
of $G/B$ is a joint eigenfunction of
a suitable family of $q$-difference Toda Hamiltonians and proved the conjecture
in type~$\mathrm A$.
For simply laced $G$, Braverman--Finkelberg \cite{BravermanFinkelberg}
proved that the $\cJ$-function constructed using Zastava
spaces satisfies the $q$-difference Toda equation.

In this paper, we give explicit formulas for the family of commuting
$q$-difference Toda Hamiltonians indexed by the nodes of each classical Dynkin diagram.
Using these formulas, we derive a Borel-type presentation
of $QK_T(G/B)$ that generalizes the results of
Maeno--Naito--Sagaki \cite{MaenoNaitoSagaki} in type $\mathrm A$
and Kouno--Naito \cite{KounoNaito} in type $\mathrm C$.


Let $\mathfrak g=\operatorname{Lie}(G)$, and write $\alpha_j^\vee$ ($j\in I$)
for the simple coroots determined by $B$. Let $\rho$ be the half-sum of the positive roots
and $P$ the weight lattice of $G$.
Van Diejen and Emsiz \cite[Theorem~3.2]{VanDiejenEmsiz} gave explicit Pieri formulas
for Macdonald polynomials covering all fundamental weights in the classical types.
Di Francesco and Kedem \cite[(3.31), (3.37), and \S6.4]{DiFrancescoKedem} constructed
the Pieri operators $\mathcal H_i^{\mathfrak g}(s;q^{-1},t)$ from the Macdonald
operators for the dual Lie algebra $\mathfrak{g}^\vee$.
The coefficients are rational functions of $s\in S$, where $S$ is the torus with character
lattice $P^\vee$, the coweight lattice of $\mathfrak g$.
Di Francesco and Kedem obtain the commuting $q$-difference Toda Hamiltonians as the limits
\[
H_i=\lim_{t\to\infty}
 \mathcal H_i^{\mathfrak g}(t^\rho Y^{-1};q^{-1},t)
 \qquad {(i \in I)}.
\]
We take the limit coefficientwise in the shifts $T_\nu$
($\nu\in P$), keeping the $Y_j$ fixed
(see \S\ref{subsec:Pieri-limits}).
They write out $H_1$ in each type
\cite[Theorem~3.9]{DiFrancescoKedem}.
In types $\mathrm B_n^{(1)}$, $\mathrm C_n^{(1)}$, and $\mathrm D_n^{(1)}$,
we give a transfer-matrix formula for $H_i$ at each non-spin node
and a sum over signs at each spin node
(\S\S~\ref{subsec:explicit-B}--\ref{subsec:explicit-C}).
Expanding the matrix product gives the coefficient of
each $T_\nu$ (Appendix~\ref{app:expanded},
\eqref{eq:expanded-nonspin}).
For a dominant weight $\lambda$, let $\Pi_\lambda(x;q^{-1})$
denote the $q$-Whittaker polynomial obtained as the $t\to\infty$ limit of
the corresponding Macdonald polynomial.
The Pieri formulas show that the function $\lambda\mapsto\Pi_\lambda(x;q^{-1})$
is a joint eigenfunction of the $H_i$.

{To derive the defining relations of $QK_T(G/B)$ from the Pieri
formulas for $\Pi_\lambda$, we use the equivariant $K$-theory of the
semi-infinite flag manifold $\bQ_G$.
For a dominant weight $\lambda$, let $\cO_{\bQ_G}(\lambda)$ denote 
the associated line bundle on $\bQ_G$. 
By Kato--Naito--Sagaki's description of global sections
\cite{KatoNaitoSagaki} and Naito--Sagaki's character formula
\cite{NaitoSagakiDemazure},
the graded character of
$H^0(\bQ_G,\cO_{\bQ_G}(\lambda))$ 
equals the normalized $q$-Whittaker polynomial $\widetilde\Pi_\lambda(x^{-1};q)$
(Proposition~\ref{prop:global-sections}).
Since the character map of Kato--Naito--Sagaki is injective
(\S~\ref{subsec:characters}), the Pieri formulas give relations among
line bundle classes in $K_{T\times\C^\times}(\bQ_G)$.
Setting the loop rotation parameter $q$ to $1$, we transport these
relations to the equivariant quantum $K$-ring
$QK_T(G/B)$ via Kato's isomorphism \cite{KatoLoop}.
In the Borel presentation, the $Y_i$ become the Novikov variables $\NovikovQ_i$
up to reindexing.} 

\subsection{\texorpdfstring{The $q$-Whittaker map}{The q-Whittaker map}}
\label{subsec:intro-Hamiltonians}
Let $G$ be a connected, simply connected, simple algebraic group
over $\C$ with root system $\Phi$. Fix a Borel subgroup $B\subset G$ and a maximal torus
$T\subset B$.
We use complex coefficients for all $K$-groups and representation rings.
We denote by $W$ the Weyl group, by $P$ the weight lattice, and by $P_+$ the set of dominant weights.
For $\nu\in P$, write $x^\nu$ for the character of $T$ of weight $\nu$.
We identify the representation ring $R(T)=K_T(\mathrm{pt})$ with the group algebra
$\C[P]=\bigoplus_{\nu\in P}\C x^\nu$, where $x^\nu x^\mu=x^{\nu+\mu}$.
Write $\Pi_\bullet(x;q^{-1})$ for the function
$P_+\to\C(q)\otimes\C[P]$, $\lambda\mapsto\Pi_\lambda(x;q^{-1})$.
Let $\cD_q$ be the $\C(q)$-algebra generated by commuting invertible elements
$Y_i$ ($i\in I$) and invertible elements $T_\nu$ ($\nu\in P$), subject to
\[
 T_\mu T_\nu=T_{\mu+\nu},\qquad
 T_\nu Y_i=q^{\langle\alpha_i^\vee,\nu\rangle}Y_iT_\nu.
\]
For $\beta=\sum_i b_i\alpha_i^\vee$ in the coroot lattice
$Q^\vee$, write $Y^\beta=\prod_i Y_i^{b_i}$ in $\cD_q$
(see \S~\ref{subsec:difference-operators}).
We write $\cD_q^+$ for the subalgebra generated over $\C[q^{\pm1}]$
by the $T_\nu$ and the $Y_i$. 
{For $D=\sum_{\nu\in P}a_\nu(Y;q)T_\nu\in\cD_q^+$
and $\lambda\in P_+$, set
\begin{equation}\label{eq:weight-action}
 \bigl(D\,\Pi_\bullet(x;q^{-1})\bigr)(\lambda)
 :=\sum_{\nu\in P,\ \lambda+\nu\in P_+}
 a_\nu(q^\lambda;q)\,\Pi_{\lambda+\nu}(x;q^{-1}).
\end{equation}}
Here $q^\lambda=(q^{\langle\alpha_i^\vee,\lambda\rangle})_{i\in I}$.

In the classical types, the elements $f_i$ ($i\in I$) defined in
\S~\ref{subsec:invariant-generators} are algebraically independent, and
$R(T)^W=\C[f_i\mid i\in I]$.

{\begin{proposition}[$q$-Whittaker map]\label{prop:q-Whittaker-map}
Assume that $G$ is of classical type.
There is a unique $\C$-algebra homomorphism $\kappa:R(T)^W\to\cD_q^+$ such that
\begin{equation}\label{eq:finite-Pieri}
 \kappa(f)\,\Pi_\bullet(x;q^{-1})=f(x)\,\Pi_\bullet(x;q^{-1})
 \qquad \Bigl(f\in R(T)^W\Bigr).
\end{equation}
The map $\kappa$ is injective, and every coefficient of $\kappa(f)$ is regular
at {$q=1$}.
For $f\in R(T)^W$, we have
$\left.\kappa(f)\right|_{Y=0,\,T_\nu=x^\nu}=f(x)$.
Moreover, $\kappa(f_i)=H_i$ for every $i\in I$.
\end{proposition}}

In particular we have $H_i\in \cD_q^+.$
Our proof that the coefficients of each $H_i$ are polynomials in the $Y_j$
uses explicit formulas for the Hamiltonians in the classical types.
This polynomiality can also be deduced from the Pieri formulas
of van Diejen and Emsiz \cite[Theorem~3.2]{VanDiejenEmsiz}.
We leave the extension of \Cref{prop:q-Whittaker-map} to the exceptional types for future work.

\subsection{\texorpdfstring{Explicit formulas for the $q$-difference Toda Hamiltonians $H_i$}{Explicit formulas for the q-difference Toda Hamiltonians H\_i}}
\label{subsec:intro-explicit-formulas}
The non-spin nodes are indexed by $1\le i<n$ in type $\mathrm B_n$,
$1\le i\le n$ in type $\mathrm C_n$, and $1\le i\le n-2$ in type $\mathrm D_n$.
By \Cref{thm:B-identification,thm:D-identification,thm:C-identification},
for each non-spin node $i$ we have
\begin{equation}
\label{eq:Hi}
 H_i=[u^i]\bigl(\bra{\mathrm L}L_1(u)\cdots L_{n-1}(u)\ket{\mathrm R(u)}\bigr),
\end{equation}
where $[u^i]$ denotes the coefficient of $u^i$.
Here the transfer matrices $L_k(u)$ are $d\times d$ matrices with entries in $\cD_q^+[u]$,
with $d=4$ in types $\mathrm B_n$ and $\mathrm D_n$ and $d=5$ in type $\mathrm C_n$.
The row vector $\bra{\mathrm L}$ 
and the column vector $\ket{\mathrm R(u)}$ have coefficients in $\C$ and
$\cD_q^+[u]$ respectively 
(\S\S~\ref{subsec:explicit-B}--\ref{subsec:explicit-C}).
At each spin node $i$, $H_i$ is a sum over sign vectors
$\sigma\in\{\pm1\}^n$, with prescribed parity at each half-spin node in
type $\mathrm D_n$ (\Cref{thm:B-identification,thm:D-identification}).

For each non-spin node $i$, let $H_i'\in\cD_q^+$ denote the right-hand side of \eqref{eq:Hi}.
In type $\mathrm B_n$, let $H_n'$ denote the sum in \eqref{eq:expanded-B-spin}.
In type $\mathrm D_n$, let $H_{n-1}'$ and $H_n'$ denote the sums in
\eqref{eq:expanded-D-spin} with $\prod_k\sigma_k=-1$ and $\prod_k\sigma_k=1$, respectively.
We use \Cref{lem:recognition}, a $q$-difference analogue
of Kim's lemma \cite[Lemma~1]{KimToda}.
To conclude that $H_i'=H_i$, it suffices to verify
\[
 \left.H_i'\right|_{Y=0,\,T_\nu=x^\nu}=f_i(x),\qquad [H_i',H_1]=0.
\]
In \S\S~\ref{subsec:explicit-B}--\ref{subsec:explicit-C}, we use commutator
identities for the matrices $L_j(u)$ and the summands $H_1^{(k)}$ of $H_1$
to show how terms from adjacent positions in the matrix product cancel
in the expansion of $[H_i',H_1]$.

\subsection{\texorpdfstring{Quantum $K$-theory relations}{Quantum K-theory relations}}
\label{subsec:notation}
We assume that $\Phi$ is of classical type in
\S\S~\ref{subsec:notation}--\ref{subsec:intro-J-function}.
Write $\langle\ ,\ \rangle:Q^\vee\times P\to\Z$ for
the natural pairing and ${w_\circ}$ for the longest element.
{We index the simple roots by $I=\{1,\ldots,n-1\}$ in type $\mathrm A_{n-1}$
and $I=\{1,\ldots,n\}$ in types $\mathrm B_n$, $\mathrm C_n$, and $\mathrm D_n$.}
Write $\alpha_i$, $\alpha_i^\vee$, and $\varpi_i$ for the simple roots,
simple coroots, and fundamental weights, respectively.
{The involution $\iota=-w_\circ$ on $P$ and $Q^\vee$ induces the permutation of $I$
given by $\iota\varpi_i=\varpi_{\iota(i)}$ and $\iota\alpha_i^\vee=\alpha_{\iota(i)}^\vee$.}
Write $\Phi_+$ for the positive roots determined by $B$.
Put 
$Q_+^\vee=\bigoplus_i\Z_{\geq0}\alpha_i^\vee$.
For $\beta=\sum_i d_i\alpha_i^\vee$, write $\NovikovQ^\beta=\prod_i\NovikovQ_i^{d_i}$.

The involution $f\mapsto f^\vee$ of $R(T)$ sends
$x^\mu$ to $x^{-\mu}$, so $f^\vee(x)=f(x^{-1})$.

Put $\NovikovQ=(\NovikovQ_i)_{i\in I}$. For a coefficient ring $A$, set
$A[\![\NovikovQ]\!]:=\prod_{\beta\in Q_+^\vee}A \NovikovQ^\beta$
and $\mathfrak m_{\NovikovQ}=(\NovikovQ_i\mid i\in I)$.
Maps between completed rings are assumed continuous.
For $\lambda\in P_+$, write ${L(\lambda)}$ for the irreducible
$G$-module of highest weight $\lambda$, and put
$\chi_\lambda=\operatorname{ch}{L(\lambda)}\in R(T)^W$
for its $T$-character.

We use the small quantum product $\star$ on
\begin{equation}\label{eq:standard-QK}
 \QK_T(G/B):={K_T(G/B)}[\![\NovikovQ]\!].
\end{equation}
For the one-dimensional $B$-module $\C_\lambda$ of weight $\lambda$, set
$\cO_{G/B}(\lambda)=G\times^B\C_{-\lambda}$ for $\lambda\in P$,
where $b\in B$ acts on $G\times\C_{-\lambda}$ by
$b\cdot(g,z)=(gb^{-1},bz)$, as in
\cite[\S5]{MaenoNaitoSagaki}.
Each $[\cO_{G/B}(-\varpi_i)]$ is a unit in $\QK_T(G/B)$. 
Thus
\begin{equation}\label{eq:quantum-lines}
 {\mathscr L}:P\longrightarrow\QK_T(G/B)^\times,\qquad
 {\mathscr L}(\lambda)
 =\prod_{i\in I}^{\star}[\cO_{G/B}(-\varpi_i)]^{\star(-\langle\alpha_i^\vee,\lambda\rangle)}
\end{equation}
is a group homomorphism, and
${\mathscr L}(\lambda)\equiv[\cO_{G/B}(\lambda)]\pmod{\mathfrak m_{\NovikovQ}}$
for every $\lambda\in P$.

Let $R(T)_y$ be a second copy of $R(T)$, with
basis $\{y^\lambda\mid\lambda\in P\}$ and multiplication
$y^\lambda y^\mu=y^{\lambda+\mu}$. 
The coefficients of $\kappa(f)$ are regular at $q=1$, so {we can define} the algebra homomorphism
$\cP:R(T)^W\to R(T)_y[\NovikovQ]$ by
\begin{equation}\label{eq:P-map-preview}
 \cP(f;y,\NovikovQ)
 =\left.\kappa(f)\right|_{q=1,\;Y^\gamma
 =\NovikovQ^{{-w_\circ\gamma}},\;T_\lambda=y^{{w_\circ\lambda}}}, 
\end{equation}
where $\gamma\in Q_+^\vee$ and $\lambda\in P$.
In $\cP(f;{\mathscr L},\NovikovQ)$ we substitute
$y^\lambda\mapsto{\mathscr L}(\lambda)$, taking products with respect to
$\star$ and fixing the Novikov variables.

\begin{theorem}\label{thm:main}
For every $f\in R(T)^W$,
\begin{equation}\label{eq:quantum-relations}
 \cP(f;{\mathscr L},\NovikovQ)=f^\vee(x)\quad\text{in }\QK_T(G/B).
\end{equation}
\end{theorem}


\subsection{Borel presentations}
\label{subsec:intro-Borel}
The relations in \Cref{thm:main} for $f=\chi_{\varpi_i}^\vee$
($i\in I$) give a presentation of $\QK_T(G/B)$ by Laurent
polynomials in the fundamental line bundle variables over
$R(T)[\![\NovikovQ]\!]$ (\Cref{thm:presentation}).
For explicit formulas for these relations, see
\eqref{eq:A-Borel-generators} in type $\mathrm A_{n-1}$
and Appendix~\ref{app:Borel-generators} in types
$\mathrm B_n$, $\mathrm C_n$, and $\mathrm D_n$.

For an approach in type~$\mathrm A$ via Nakajima quiver varieties,
see Koroteev--Pushkar--Smirnov--Zeitlin \cite{KoroteevPushkarSmirnovZeitlin}.
{Under the change of variables in \Cref{rem:C-KN-comparison},}
our type $\mathrm C_n$ presentation agrees with
that of Kouno--Naito {\cite{KounoNaito}}.
Ikeda--Iwao--Kouno--Naito--Yamaguchi
\cite
{IkedaIwaoKounoNaitoYamaguchi}
connected these relations with the type $\mathrm B_n$
relativistic Toda system.

\subsection{\texorpdfstring{Difference equations for the $\cJ$-function}{Difference equations for the J-function}}
\label{subsec:intro-J-function}
From the identity \eqref{eq:class-identity} in semi-infinite
$K$-theory we derive both the relations in $QK_T(G/B)$ at $q=1$
(\Cref{thm:main}) and, before specialization, the $q$-difference equations
for the $\cJ$-function (\Cref{thm:J-annihilation}).
In simply laced types, Braverman--Finkelberg
\cite[Corollary~1.6]{BravermanFinkelberg}
showed that the $\cJ$-function constructed from Zastava
spaces is an eigenfunction of the $q$-difference Toda
system in the sense of Feigin, Feigin, Jimbo, Miwa, and
Mukhin~\cite{FeiginFeiginJimboMiwaMukhin}.
They also explained why the equations require modification in
nonsimply laced types {\cite
{BravermanFinkelberg}}.
Iritani--Milanov--Tonita {\cite
{IMT}} showed that
difference equations for the $\cJ$-function are equivalent
to relations among quantum $K$-theoretic shift operators
acting on the unit.
For $G/B$, Kato's map $\Psi_q$ intertwines the quantum
shift operators $A_i(q)$ with tensoring by line bundles
on the semi-infinite flag manifold {\cite
{KatoLoop}}
(see \S\S~\ref{subsec:J-shifts}--\ref{subsec:graded-comparison}).
As explained in \Cref{rem:IMT-relations}, one can also recover the
quantum relations from the difference equations, since at $q=1$ the shift
operator $A_i(q)$ acts by quantum multiplication by
$[\cO_{G/B}(-\varpi_i)]$
{\cite
{ACT}}.

\subsection{Related work}
\label{subsec:intro-related-work}
\subsubsection*{\texorpdfstring{$q$-Whittaker functions and Toda equations}{q-Whittaker functions and Toda equations}}
Cherednik obtained the $q$-Whittaker function
as a $t\to0$ limit of the global $(q,t)$-spherical function and showed that it
satisfies the $q$-difference Toda equations \cite[Theorem~3.2]{CherednikWhittaker}.
Note that in nonsimply laced types, the construction
uses the twisted affine root system.

{Braverman and Finkelberg proved an analogue of
\eqref{eq:finite-Pieri} for their operators $\mathscr{M}_f^{\mathrm{lat}}$
\cite[Conjecture~1.1(1c), Theorems~1.2--1.3]{BravermanFinkelbergWeyl}.
In types~$\mathrm A$ and~$\mathrm D$, passing from global to local Weyl module
characters for $\mathfrak g[z]$ conjugates $\mathscr{M}_f^{\mathrm{lat}}$
to $\kappa(f)$ (see \S~\ref{subsec:normalized-Pieri}).
In types~$\mathrm B$ and~$\mathrm C$, they use twisted Zastava spaces to identify
their normalized $q$-Whittaker functions with local Weyl module characters for
twisted current algebras
\cite[Theorems~4.2 and 4.5, Corollary~4.3]{BravermanFinkelbergTwisted}.
The polynomials $\Pi_\lambda$ in \eqref{eq:finite-Pieri} are
characters of local Weyl modules for the untwisted current algebra $\mathfrak g[z]$
\cite[Theorem~4.2]{ChariIon}.}

\subsubsection*{\texorpdfstring{Related constructions in $K$-theory}{Related constructions in K-theory}}
For simply laced $G$, Kouno, Naito, Orr, and Sagaki \cite{KounoNaitoOrrSagaki}
computed $f[\cO_{\bQ_G}]$ for every $f\in R(T)^W$.
Our formula in \S~\ref{subsec:semi-infinite-relations} recovers their result in types $\mathrm A$ and $\mathrm D$.
In type $\mathrm C_n$, the case $f=\chi_{\varpi_1}$ also follows from the work of Kouno, Naito, and Orr \cite{KounoNaitoOrrTypeC}.

Bezrukavnikov, Finkelberg, and Mirkovi\'c \cite{BezrukavnikovFinkelbergMirkovic}
showed that the equivariant $K$-theory $K_G(\mathrm{Gr}_G)$ of the affine Grassmannian $\mathrm{Gr}_G$ of $G$
is commutative under convolution.
Kato \cite
{KatoDarboux} interprets the $q$-deformation of
$K_G(\mathrm{Gr}_G)$ obtained by loop rotation as the
quantized phase space of the relativistic Toda lattice.
He embeds a localization of the deformed algebra into
a ring of $q$-difference operators.
It would be interesting to compare the restriction
of this embedding to the representation ring $R(G)=R(T)^W$
with the $q$-Whittaker map $\kappa$.

\subsubsection*{Twisted affine types}
After a change of variables, Di Francesco--Kedem
\cite[Remark~3.10]{DiFrancescoKedem} identify
the first Toda Hamiltonians for $\mathrm{D}_{n+1}^{(2)}$ and
$\mathrm{A}_{2n-1}^{(2)}$ with the $q$-difference Toda Hamiltonians
obtained from the quantum groups of types $\mathrm B_n$ and $\mathrm C_n$, respectively.
See Etingof~\cite{EtingofToda} and
Gonin--Tsymbaliuk~\cite{GoninTsymbaliuk}.
Chari--Ion \cite[Theorem~4.2, Proposition~4.3(ii)]{ChariIon} identify
specialized symmetric Macdonald polynomials in twisted affine types with graded characters
of local Weyl modules. Dividing these polynomials by their squared norms gives the graded
characters of global Weyl modules.

In nonsimply laced types, Finkelberg and Tsymbaliuk
\cite[Corollary~3.8]{FinkelbergTsymbaliuk}
use a twisted affine Grassmannian in their geometric
realization of the spherical nil-DAHA.
They conjectured that this algebra is isomorphic to a quantum Hamiltonian reduction
of the algebra of quantum differential operators on $G$ \cite[Conjecture~3.17]{FinkelbergTsymbaliuk}.

\subsection{Organization of the paper}
\label{subsec:intro-organization}
{%
In Section~\ref{sec:pieri-algebra}, 
we recall the Pieri rule of
Di Francesco--Kedem (\Cref{prop:dfk-finite-Pieri}).
\Cref{prop:q-Whittaker-map,prop:dfk-Whittaker-Pieri} give
$\kappa(f_i)=H_i$ and the Pieri identity for $\Pi_\lambda$;
the proofs are in \S~\ref{subsec:construction-Whittaker-map} and Appendix~\ref{app:type-A}.
In Section~\ref{sec:character-identities}, we derive
the relations in $K_{T\times\C^\times}(\bQ_G)$
(\Cref{thm:character-equality}) from the Pieri identity.
In Section~\ref{sec:quantum-relations}, we use Kato's
isomorphism $\Psi$ (\Cref{thm:quantum-comparison})
to prove \Cref{thm:main}.
In Section~\ref{sec:completion}, we prove the Borel presentation
(\Cref{thm:presentation}).
In Section~\ref{sec:J-function}, we derive the $\cJ$-function equations
(\Cref{thm:J-annihilation}) from \Cref{thm:character-equality}.
In Section~\ref{sec:explicit-formulas}, we prove the formulas for $H_i$
(\Cref{thm:B-identification,thm:D-identification,thm:C-identification}).
In \S~\ref{subsec:construction-Whittaker-map}, we prove \Cref{prop:q-Whittaker-map}
in types $\mathrm B$, $\mathrm C$, and $\mathrm D$.
The proof is independent of
Sections~\ref{sec:character-identities}--\ref{sec:J-function}.

In Appendix~\ref{app:type-A}, we prove the type $\mathrm A_{n-1}$ case
(\Cref{prop:A-results}). Appendix~\ref{app:commutator-matrices} gives explicit formulas for the matrices
used in \S\S~\ref{subsec:explicit-B}--\ref{subsec:explicit-C}, where we verify the identities they satisfy.
Appendix~\ref{app:expanded} gives the expanded formulas for $H_i$.
In Appendix~\ref{app:Borel-generators}, we give explicit
formulas for the defining relations in \Cref{thm:presentation}.
In Appendix~\ref{app:subset-Borel-generators}, we give an equivalent
set of defining relations in types $\mathrm B$, $\mathrm C$, and $\mathrm D$
using sums over subsets or signs.
}

\subsection*{Acknowledgments}
The authors are grateful to Satoshi Naito for valuable advice.
They thank Leonardo Mihalcea for drawing their attention
to Kato's paper \cite{KatoDarboux} and Michael Finkelberg
for pointing out his joint work with Tsymbaliuk
\cite{FinkelbergTsymbaliuk}.
They thank Daniel Orr and Rinat Kedem for their comments. 
They also thank Hiroshi Iritani, Shinsuke Iwao, Yuki Koto, \mbox{Yuan-Pin Lee}, Mark Shimozono{, and Kanehisa Takasaki}
for helpful discussions and Ryosuke Kodera for bringing
$q$-Whittaker functions to their attention.

K. Brahma was supported by a JSPS Postdoctoral Fellowship for Research in Japan, during which this research was carried out.
This work was supported by JSPS KAKENHI Grant Numbers
JP24KF0258 (K.~Brahma),
JP22K03239 and JP23K25772 (T.~Ikeda),
and JP24K22842 (T.~Kouno).

\subsection*{Use of AI}
{We conjectured the explicit expansions of the $q$-difference Toda
Hamiltonians $H_i$ in Appendix~\ref{app:expanded} through computational
experiments using SageMath code written by OpenAI's ChatGPT.
The idea of using transfer matrices arose in discussions with ChatGPT.
We also used it to help solve the resulting equations in SageMath.

These explicit formulas led us to conjecture that the Pieri identities
for the $H_i$ yield relations in $QK_T(G/B)$ in types $\mathrm B$,
$\mathrm C$, and $\mathrm D$. We tested this conjecture in low ranks
using affine double $gp$ functions~\cite{IkedaShimozonoYamaguchiGP},
affine double $gq$ and $gd$ functions~\cite{BrahmaIkedaShimozono},
and the Chevalley formula of Lenart--Naito--Sagaki~\cite{LenartNaitoSagakiChevalley},
with computational assistance from ChatGPT. It suggested the argument
in Sections~\ref{sec:character-identities} and~\ref{sec:quantum-relations},
combining results of Kato--Naito--Sagaki~\cite{KatoNaitoSagaki} and Naito--Sagaki with Kato's isomorphism.

We conjectured the vanishing in \eqref{eq:dfk-finite-vanishing}, for which
ChatGPT supplied a proof. It also proposed and wrote a proof of
\Cref{lem:Borel-finite-generation} and supplied the proof of
\Cref{prop:q-Whittaker-map} and the argument in Section~\ref{sec:J-function}.
We used ChatGPT to help organize the proof of \Cref{thm:presentation}.

Through further discussions with ChatGPT, we simplified the arguments
and improved the exposition.
We independently verified all mathematical arguments and calculations.
The authors take full responsibility for the content of this paper.}

\section{\texorpdfstring{The $q$-Whittaker map}{The q-Whittaker map}}\label{sec:pieri-algebra}
We recall Macdonald polynomials and define the algebra of difference operators
on the weight lattice. {We then describe the Toda limit of the Pieri rule of Di Francesco
and Kedem (\Cref{prop:dfk-finite-Pieri,prop:dfk-Whittaker-Pieri}).}

\subsection{Macdonald and \texorpdfstring{$q$}{q}-Whittaker polynomials}\label{subsec:Macdonald}

{Let $q$ and $t$ be indeterminates.}
We use the admissible pair $(\Phi,\Phi)$ in \cite[\S1]{MacdonaldRoot},
with $q_\alpha=q^{-1}$ and $t_\alpha=t$ for every $\alpha\in\Phi$.
For $\lambda\in P_+$, put
$m_\lambda({x})=\sum_{\xi\in W\lambda}{x}^\xi$.
The symmetric Macdonald polynomials are normalized by
\[
 P_\lambda^{\mathfrak{g}}({x};q^{-1},t)
 =m_\lambda({x})+
 \sum_{\substack{\mu\in P_+\\\mu<\lambda}}
 c_{\lambda\mu}(q^{-1},t)m_\mu({x}),
 \qquad c_{\lambda\mu}(q^{-1},t)\in\C(q,t),
\]
where $\mu<\lambda$ means
$\lambda-\mu\in\sum_i\Z_{\geq0}\alpha_i\setminus\{0\}$.
They are pairwise orthogonal for the scalar product
\cite[(3.3)--(3.4), Theorem~4.1]{MacdonaldRoot}
\[
 \begin{aligned}
 (f,g)_{q^{-1},t}
 &=\frac{1}{|W|}\operatorname{CT}
   \bigl(f({x})g({x}^{-1})\Delta_{q^{-1},t}({x})\bigr),\\
 \Delta_{q^{-1},t}({x})
 &=\prod_{\alpha\in\Phi}
   \frac{({x}^\alpha;q^{-1})_\infty}
        {(t{x}^\alpha;q^{-1})_\infty},
 \qquad (a;q^{-1})_\infty=\prod_{j\geq0}(1-aq^{-j}).
 \end{aligned}
\]
The symbol $\operatorname{CT}$ denotes the constant term as in
\cite[\S3]{MacdonaldRoot}. 
For affine types $\mathrm{B}_n^{(1)}$, $\mathrm{C}_n^{(1)}$, and
$\mathrm{D}_n^{(1)}$, we use the normalization of $P_\lambda^{\mathfrak g}$ in
\cite[Table~1, Definition~3.6, Appendix~A.1, footnote~8]{DiFrancescoKedem}.
For the untwisted affine root system associated with $\Phi$,
Chari--Ion \cite[\S3.4]{ChariIon} index $P_\lambda^{\mathfrak g}$ by
${w_\circ}\lambda$, the antidominant weight in $W\lambda$.
Their inversion formula
\cite[(5.3.1)--(5.3.2)]{MacdonaldAffine} (see also \cite[(3.5)]{ChariIon}) reads
\begin{equation}\label{eq:Macdonald-inversion}
 P_{-{w_\circ}\lambda}^{\mathfrak g}(x;q^{-1},t^{-1})
 =P_\lambda^{\mathfrak g}(x^{-1};q,t)\qquad(\lambda\in P_+).
\end{equation}

Define the \emph{$q$-Whittaker polynomials} by
\begin{equation}\label{eq:monic-limit}
 \Pi_\lambda({x};q^{-1})=\lim_{t\to\infty}
 P_\lambda^{\mathfrak{g}}({x};q^{-1},t)\qquad(\lambda\in P_+).
\end{equation}
The limit is coefficientwise; see \cite[Theorem~3.1(i)]{ChariIon}
and \cite[(3.32)]{DiFrancescoKedem}.
By triangularity, the $\Pi_\lambda$, for $\lambda\in P_+$, form a
$\C(q)$-basis of $\C(q)[P]^W$.

\subsection{\texorpdfstring{$q$-difference operators}{q-difference operators}}\label{subsec:difference-operators}
Let $\Phi$ be a root system of arbitrary type and let $I$ index
its simple roots.
Let {$\cD_q$} be the {$\C(q)$-algebra} generated by $Y^\beta$
($\beta\in Q^\vee$) and $T_\nu$ ($\nu\in P$), with
\begin{equation}\label{eq:D-relations}
 Y^\beta Y^\gamma=Y^{\beta+\gamma},\quad
 T_\nu T_\eta=T_{\nu+\eta},\quad
 T_\nu Y^\beta=q^{\langle\beta,\nu\rangle}Y^\beta T_\nu,
 \quad Y^0=T_0=1.
\end{equation}
Put $Y_i=Y^{\alpha_i^\vee}$.
Write $Y=(Y_i)_{i\in I}$.
At weight $\lambda$, $Y^\beta$ evaluates to
$q^{\langle\beta,\lambda\rangle}$.
The elements of {$\cD_q$} have unique finite expressions
$D=\sum_\nu a_\nu(Y)T_\nu$, with coefficients in the group algebra
{$\C(q)[Y^{Q^\vee}]$} placed to the left of the $T_\nu$.
The {$\C[q^{\pm1}]$-submodule}
\[
 \cD^+_q=\bigoplus_{\nu\in P}
 \C[q^{\pm1}][Y_i\mid i\in I]T_\nu
\]
is a subalgebra, since
\[
 (Y^\beta T_\nu)(Y^\gamma T_\eta)
 =q^{\langle\gamma,\nu\rangle}Y^{\beta+\gamma}T_{\nu+\eta}.
\]
Evaluation at $Y=0$ is the algebra homomorphism
\[
 \cD^+_q\longrightarrow\bigoplus_{\nu\in P}\C[q^{\pm1}]T_\nu,
 \qquad \sum_\nu a_\nu(Y)T_\nu\longmapsto\sum_\nu a_\nu(0)T_\nu.
\]


\subsection{\texorpdfstring{Invariant generators}{Invariant generators}}\label{subsec:invariant-generators}
In types $\mathrm{B}_n$, $\mathrm{C}_n$, and $\mathrm{D}_n$, we use weights
$\eps_1,\ldots,\eps_n\in P$ and the $W$-invariant inner product
normalized by $(\eps_i,\eps_j)=\delta_{ij}$.
Representing coroots by $\alpha_i^\vee=2\alpha_i/(\alpha_i,\alpha_i)$,
we choose the coordinates so that
\[
 \alpha_i=\alpha_i^\vee=\eps_i-\eps_{i+1}\quad(i<n),
 \qquad
 \begin{array}{c|c|c}
  \Phi&\alpha_n&\alpha_n^\vee\\ \hline
  \mathrm{B}_n&\eps_n&2\eps_n\\
  \mathrm{C}_n&2\eps_n&\eps_n\\
  \mathrm{D}_n&\eps_{n-1}+\eps_n&\eps_{n-1}+\eps_n
 \end{array}
\]

Put $T_k=T_{\eps_k}$ and ${x}_k={x}^{\eps_k}$. Let
\[
 \widehat e_i=e_i({x}_1,\ldots,{x}_n,{x}_1^{-1},\ldots,{x}_n^{-1}),
\]
where $e_i$ is the elementary symmetric polynomial.
In types $\mathrm B_n$ and $\mathrm D_n$, we write
$\prod_{k=1}^n x_k^{\sigma_k/2}$ for $x^{\frac12\sum_k\sigma_k\eps_k}$,
where $\sigma\in\{\pm1\}^n$.
Define
$f_i\in R(T)^W$ for $i\in I$ by
\begin{align}
  \mathrm{B}_n:\quad &f_i(x)=\widehat e_i\quad(1\leq i<n),\qquad
  f_n(x)=\prod_{j=1}^n({x}_j^{1/2}+{x}_j^{-1/2}),
  \label{eq:distinguished-generators}\\[4pt]
  \mathrm{C}_n:\quad &f_i(x)=\widehat e_i\quad(1\leq i\leq n),
  \label{eq:C-generators}\\[4pt]
  \mathrm{D}_n:\quad &f_i(x)=\widehat e_i\quad(1\leq i\leq n-2),
  \label{eq:D-nonspin-generators}
\end{align}
and in type $\mathrm{D}_n$ set
\begin{equation}\label{eq:D-generators}
 f_{n-1}({x})=\sum_{\prod_j\sigma_j=-1}{x}^{\frac12\sum_j\sigma_j\eps_j},
 \qquad
 f_n({x})=\sum_{\prod_j\sigma_j=1}{x}^{\frac12\sum_j\sigma_j\eps_j},
 \qquad \sigma_j\in\{\pm1\}.
\end{equation}

In type $\mathrm{A}_{n-1}$, put $f_i=\chi_{\varpi_i}$.
The fundamental characters $(\chi_{\varpi_i})_{i\in I}$
are algebraically independent and generate $R(T)^W$;
see \cite[Theorem~6.1, Lemma~6.3]{SteinbergRegular}.
They are related to the $f_i$ by
\[
\begin{array}{ll}
 \mathrm{B}_n:&\chi_{\varpi_i}=f_i+f_{i-1}\ (i<n),\quad\chi_{\varpi_n}=f_n,\\
 \mathrm{C}_n:&\chi_{\varpi_i}=f_i-f_{i-2},\\
 \mathrm{D}_n:&\chi_{\varpi_i}=f_i,
\end{array}
\]
with $f_0=1$ in types $\mathrm{B}_n,\mathrm{C}_n$ and $f_j=0$ for $j<0$ in type $\mathrm{C}_n$.
See \cite[Appendix~A.3.3]{DiFrancescoKedem}.
Since these relations are triangular,
$(f_i)_{i\in I}$ are algebraically independent and
\begin{equation}\label{eq:invariant-generators}
 R(T)^W=\C[f_i\mid i\in I].
\end{equation}

\subsection{Pieri rules of Di Francesco--Kedem}\label{subsec:Pieri-limits}
{In this subsection $\Phi$ is of type $\mathrm B_n$, $\mathrm C_n$, or $\mathrm D_n$.}
Let $\mathfrak{g}^\vee$ be the simple Lie algebra with root system
$\Phi^\vee$.
Write $\widehat{\mathfrak{g}}$ and $\widehat{\mathfrak{g}}^*$ for the untwisted
affine types of $\mathfrak{g}$ and $\mathfrak{g}^\vee$, respectively
\cite[\S3.2.2, Table~1]{DiFrancescoKedem}.
\begin{equation}\label{eq:root-data-table}
\begin{array}{c|c|c|c}
 \widehat{\mathfrak{g}}&\widehat{\mathfrak{g}}^*&\Phi&\Phi^\vee\\ \hline
 \mathrm{B}_n^{(1)}&\mathrm{C}_n^{(1)}&\mathrm{B}_n&\mathrm{C}_n\\
 \mathrm{C}_n^{(1)}&\mathrm{B}_n^{(1)}&\mathrm{C}_n&\mathrm{B}_n\\
 \mathrm{D}_n^{(1)}&\mathrm{D}_n^{(1)}&\mathrm{D}_n&\mathrm{D}_n
\end{array}
\end{equation}
Write
\[
 \rho=\frac12\sum_{\alpha\in\Phi_+}\alpha,
 \qquad
 \rho^\vee=\frac12\sum_{\alpha\in\Phi_+}\alpha^\vee.
\]

Let $S$ be the torus with character group $X^*(S)=P^\vee$. 
We take $K=\C(q^{1/2},t^{1/2})$ in types $\mathrm B_n$, $\mathrm C_n$, and $\mathrm D_{2m}$
and $K=\C(q^{1/4},t^{1/2})$ in type $\mathrm D_{2m+1}$.
Let $s\in S(K)=\operatorname{Hom}(P^\vee,K^\times)$.
Let $\mathcal D_i^{\mathfrak{g}^\vee}(s;q^{-1},t)$ be the Macdonald operator of
\cite[Definition~3.5]{DiFrancescoKedem} for the affine type $\widehat{\mathfrak{g}}^*$
and admissible pair $(\Phi^\vee,\Phi^\vee)$.

The shift $T_\nu$ acts on functions $F$ on $S$ by
$(T_\nu F)(s)=F(q^{-\nu}s)$,
where $\nu$ is a coweight of $\Phi^\vee$ and hence lies in $P$.
For each character $\xi\in X^*(S)$, we have
$(q^{-\nu}s)^\xi=q^{-\langle\xi,\nu\rangle}s^\xi$, using the rational
extension of the pairing $Q^\vee\times P\to\Z$.

Following Di Francesco--Kedem \cite[\S3.2.3, (3.29)--(3.31)]{DiFrancescoKedem},
we first set $s=q^{-\lambda}t^\rho$ with $\lambda\in P$.
The shift $T_\nu$ then sends $\lambda$ to $\lambda+\nu$.
Here the $K$-valued point $q^{-\lambda}t^\rho\in S(K)$
sends $\xi$ to $q^{-\langle\xi,\lambda\rangle}t^{\langle\xi,\rho\rangle}$.

We use Macdonald duality to turn the eigenvalue equation for
$\mathcal D_i^{\mathfrak{g}^\vee}$ into the Pieri rule for multiplication by $f_i(x)$.
Put
\[
 \Delta^{\mathfrak{g}^\vee}(s)
 =\prod_{\beta\in\Phi^\vee_+}
 \frac{(q^{-1}s^{-\beta};q^{-1})_\infty}
      {(t^{-1}q^{-1}s^{-\beta};q^{-1})_\infty},
\]
as in \cite[(3.27)]{DiFrancescoKedem}.
We define the Pieri operators
$\mathcal H_i^{\mathfrak g}$ for $i\in I$ by
\begin{equation}\label{eq:dfk-pieri-conjugation}
 \mathcal H_i^{\mathfrak g}\!(q^{-\lambda}t^\rho;q^{-1},t)
 :=t^{-\langle\rho^\vee,\varpi_i\rangle}\,
 t^{\langle\rho^\vee,\lambda\rangle}
 \Delta^{\mathfrak g^\vee}\!(q^{-\lambda}t^\rho)^{-1}
 \mathcal D_i^{\mathfrak g^\vee}\!(q^{-\lambda}t^\rho;q^{-1},t)
 \Delta^{\mathfrak g^\vee}\!(q^{-\lambda}t^\rho)
 t^{-\langle\rho^\vee,\lambda\rangle}.
\end{equation}
In the notation of
\cite[(3.31), (A.34)--(A.35)]{DiFrancescoKedem}, we have
$\theta_i^{(\mathfrak g^*)}=t^{\langle\rho^\vee,\varpi_i\rangle}$.
For $\nu\in P$,
\[
 t^{\langle\rho^\vee,\lambda\rangle}\Delta^{\mathfrak g^\vee}(q^{-\lambda}t^\rho)^{-1}
 T_\nu\Delta^{\mathfrak g^\vee}(q^{-\lambda}t^\rho)t^{-\langle\rho^\vee,\lambda\rangle}
 =t^{-\langle\rho^\vee,\nu\rangle}
 \frac{\Delta^{\mathfrak g^\vee}(q^{-(\lambda+\nu)}t^\rho)}
      {\Delta^{\mathfrak g^\vee}(q^{-\lambda}t^\rho)}T_\nu.
\]
Since $\langle\beta,\nu\rangle\in\Z$ for every $\beta\in\Phi^\vee_+$,
all but finitely many factors cancel in the quotient on the right-hand side.
Thus the coefficient of $T_\nu$ in \eqref{eq:dfk-pieri-conjugation}
is a rational function of $s=q^{-\lambda}t^\rho$.
We now regard $s$ as a variable on $S$ and write
\[
 \mathcal H_i^{\mathfrak{g}}(s;q^{-1},t)
 =\sum_{\nu\in P}b_{i,\nu}^{\mathfrak{g}}(s;q^{-1},t)T_\nu,
 \qquad
 b_{i,\nu}^{\mathfrak{g}}(s;q^{-1},t)
 \in K(s^{\alpha_j^\vee}\mid j\in I).
\]

\begin{proposition}[{\cite[Theorem~3.8]{DiFrancescoKedem}, cf.
\cite[Theorem~3.2]{VanDiejenEmsiz}}]\label{prop:dfk-finite-Pieri}
For every $i\in I$ and $\lambda\in P_+$,
\begin{equation}\label{eq:dfk-finite-Pieri}
 \sum_{\substack{\nu\in P\\\lambda+\nu\in P_+}}
 b_{i,\nu}^{\mathfrak{g}}(q^{-\lambda}t^\rho;q^{-1},t)
 P_{\lambda+\nu}^{\mathfrak{g}}(x;q^{-1},t)
 =f_i(x)\,P_\lambda^{\mathfrak{g}}(x;q^{-1},t).
\end{equation}
If $\nu\in P$ and $\lambda+\nu\notin P_+$, then
\begin{equation}\label{eq:dfk-finite-vanishing}
 b_{i,\nu}^{\mathfrak{g}}(q^{-\lambda}t^\rho;q^{-1},t)=0.
\end{equation}
\end{proposition}
\begin{proof}
We omit the parameters $(q^{-1},t)$ from the Macdonald polynomials.
We apply Macdonald duality and the evaluation formula
(see Cherednik \cite[Duality Theorem~3.2, (3.3)]{CherednikEvaluation}
and Macdonald \cite[(5.3.5), (5.3.12)]{MacdonaldAffine})
in the forms given in \cite[(3.26), (3.28)]{DiFrancescoKedem}
to obtain
\begin{equation}\label{eq:dfk-normalized-duality}
 \Delta^{\mathfrak{g}^\vee}(q^{-\lambda}t^\rho)
 t^{-\langle\rho^\vee,\lambda\rangle}
 P_\lambda^{\mathfrak{g}}(q^{-\eta}t^{\rho^\vee})
 =\frac{\Delta^{\mathfrak{g}^\vee}(t^\rho)}
       {P_\eta^{\mathfrak{g}^\vee}(t^\rho)}
 P_\eta^{\mathfrak{g}^\vee}(q^{-\lambda}t^\rho),
\end{equation}
where $\eta$ is a dominant weight of $\mathfrak{g}^\vee.$
By \cite[(3.23), Table~2, (A.32)]{DiFrancescoKedem},
\begin{equation}\label{eq:dfk-Macdonald-eigenvalue}
 \mathcal D_i^{\mathfrak{g}^\vee}(s;q^{-1},t)
 P_\eta^{\mathfrak{g}^\vee}(s)
 ={t^{\langle\rho^\vee,\varpi_i\rangle}}f_i(q^{-\eta}t^{\rho^\vee})
 P_\eta^{\mathfrak{g}^\vee}(s).
\end{equation}
First choose $\lambda\in P_+$ so that $\lambda+\nu\in P_+$
for every shift $T_\nu$ occurring in $\mathcal H_i^{\mathfrak g}$.
We evaluate \eqref{eq:dfk-Macdonald-eigenvalue} at $s=q^{-\lambda}t^\rho$
and apply \eqref{eq:dfk-normalized-duality} to
$P_\eta^{\mathfrak g^\vee}(q^{-(\lambda+\nu)}t^\rho)$
in the term corresponding to $T_\nu$ on the left
and to $P_\eta^{\mathfrak g^\vee}(q^{-\lambda}t^\rho)$ on the right-hand side.
By the definition of $\mathcal H_i^{\mathfrak g}$
in \eqref{eq:dfk-pieri-conjugation}, we obtain
\eqref{eq:dfk-finite-Pieri} at $x=q^{-\eta}t^{\rho^\vee}$.
Since the points $q^{-\eta}t^{\rho^\vee}$ with $\eta$ dominant
are Zariski dense, \eqref{eq:dfk-finite-Pieri} holds for all $x$
and all such $\lambda$.

To obtain \eqref{eq:dfk-finite-Pieri} for every $\lambda\in P_+$,
it remains to prove \eqref{eq:dfk-finite-vanishing}.

Write
$b_{i,\nu}(s)=b_{i,\nu}^{\mathfrak{g}}(s;q^{-1},t)$.
We first show that $b_{i,\nu}$ is regular at $q^{-\mu}t^\rho$ for every $\mu\in P$.
The formulas in \cite[Appendices~A.1--A.2]{DiFrancescoKedem} and the product
defining $\Delta^{\mathfrak{g}^\vee}$ show that, up to invertible monomials, the denominators
of $b_{i,\nu}$ are products of factors of the form
\begin{equation}\label{eq:dfk-denominator-factors}
 1-q^a s^\beta \qquad\text{or}\qquad 1-q^at^{-1}s^{-\beta}
 \qquad(a\in\Z,\ \beta\in\Phi^\vee_+).
\end{equation}
Since $\langle\beta,\rho\rangle>0$, the factors in \eqref{eq:dfk-denominator-factors} do not vanish at
$q^{-\mu}t^\rho$ for any $\mu\in P$.

{The invariant generators satisfy $f_{\iota(i)}=f_i^\vee$.}
We claim that
\begin{equation}\label{eq:dfk-coefficient-relation}
 b_{i,\nu}(s)=b_{{\iota(i)},-\nu}(q^{-\nu}s)R_\nu(s),
\end{equation}
where $r_\alpha=\langle\alpha^\vee,\nu\rangle$ and
\[
 R_\nu(s)=\prod_{\alpha\in\Phi_+}
 \frac{(s^{\alpha^\vee};q^{-1})_{r_\alpha}
       (q^{-1}s^{\alpha^\vee};q^{-1})_{r_\alpha}}
      {(q^{-1}t^{-1}s^{\alpha^\vee};q^{-1})_{r_\alpha}
       (t s^{\alpha^\vee};q^{-1})_{r_\alpha}},
 \qquad
 (a;q^{-1})_r=\frac{(a;q^{-1})_\infty}{(aq^{-r};q^{-1})_\infty}
 \quad(r\in\Z).
\]
Let $n_\lambda=(P_\lambda^{\mathfrak{g}},P_\lambda^{\mathfrak{g}})_{q^{-1},t}$
for $\lambda\in P_+$.
Choose $\lambda$ so that $\lambda,\lambda+\nu\in P_+$ and
$\lambda+\mu,\lambda+\nu+\mu\in P_+$ for every shift $T_\mu$ occurring in
$\mathcal H_i^{\mathfrak{g}}$ or $\mathcal H_{{\iota(i)}}^{\mathfrak{g}}$.
By \eqref{eq:dfk-finite-Pieri} and orthogonality,
\[
\begin{aligned}
 b_{i,\nu}(q^{-\lambda}t^\rho)n_{\lambda+\nu}
 &=(f_iP_\lambda^{\mathfrak{g}},P_{\lambda+\nu}^{\mathfrak{g}})_{q^{-1},t}\\
 &=(P_\lambda^{\mathfrak{g}},f_{\iota(i)}P_{\lambda+\nu}^{\mathfrak{g}})_{q^{-1},t}\\
 &=b_{\iota(i),-\nu}(q^{-\lambda-\nu}t^\rho)n_\lambda.
\end{aligned}
\]
The norm formula \cite[(12.6) and Foreword]{MacdonaldRoot}
(see also \cite[(5.3.13)]{MacdonaldAffine}) gives
$R_\nu(q^{-\lambda}t^\rho)=n_\lambda/n_{\lambda+\nu}$ whenever
$\lambda,\lambda+\nu\in P_+$.
Equation \eqref{eq:dfk-coefficient-relation} follows by Zariski density.

Let $\lambda\in P_+$ and $\lambda+\nu\notin P_+$.
For $\alpha\in\Phi_+$, put $z=s^{\alpha^\vee}$,
$m_\alpha=\langle\alpha^\vee,\lambda\rangle\geq0$, and
$d_\alpha=\langle\alpha^\vee,\rho\rangle\geq1$.
Specializing $s$ to $q^{-\lambda}t^\rho$ gives $z=q^{-m_\alpha}t^{d_\alpha}$.
If $r_\alpha\geq0$, the denominator of the quotient indexed by $\alpha$
in $R_\nu$ is nonzero.
If $r_\alpha=-\ell<0$, the quotient equals
\begin{equation}\label{eq:dfk-negative-root-quotient}
 \prod_{k=0}^{\ell-1}
 \frac{(1-q^kt^{-1}z)(1-q^{k+1}t z)}
      {(1-q^{k+1}z)(1-q^kz)}.
\end{equation}
The denominator in \eqref{eq:dfk-negative-root-quotient} is also nonzero.
Thus $R_\nu$ is regular at $q^{-\lambda}t^\rho$.

Choose $j\in I$ with
$m=\langle\alpha_j^\vee,\lambda\rangle\geq0$ and
$r=-\langle\alpha_j^\vee,\nu\rangle>m$.
For $\alpha=\alpha_j$, specializing $s$ to $q^{-\lambda}t^\rho$ gives
$z=q^{-m}t$. Since $0\leq m<r$, the numerator in
\eqref{eq:dfk-negative-root-quotient} contains the factor $1-q^mt^{-1}z=0$.
By \eqref{eq:dfk-denominator-factors} with $\mu=\lambda+\nu\in P$,
$b_{{\iota(i)},-\nu}$ is regular at $q^{-\lambda-\nu}t^\rho$.
Thus \eqref{eq:dfk-coefficient-relation} gives $b_{i,\nu}(q^{-\lambda}t^\rho)=0$.
Since $\langle\beta,\rho\rangle>0$ for every $\beta\in\Phi^\vee_+$,
we have $\Delta^{\mathfrak g^\vee}(q^{-(\lambda+\nu)}t^\rho)/
\Delta^{\mathfrak g^\vee}(q^{-\lambda}t^\rho)\ne0$.
Thus, by \eqref{eq:dfk-pieri-conjugation} and \eqref{eq:dfk-finite-vanishing}, only terms with
$\lambda+\nu\in P_+$ contribute to the left-hand side of
\eqref{eq:dfk-Macdonald-eigenvalue} at $s=q^{-\lambda}t^\rho$.
Applying \eqref{eq:dfk-normalized-duality} as above gives
\eqref{eq:dfk-finite-Pieri} for every $\lambda\in P_+$.
\end{proof}

In \eqref{eq:dfk-finite-Pieri}, the Pieri coefficients
are evaluated at $s=q^{-\lambda}t^\rho$ for $\lambda\in P_+$.
Put $Y_j=t\,s^{-\alpha_j^\vee}$ for $j\in I$.
Since $\langle\alpha_j^\vee,\rho\rangle=1$, we have $Y_j=q^{\langle\alpha_j^\vee,\lambda\rangle}$ at this point.
As $\lambda$ varies, the exponents $\langle\alpha_j^\vee,\lambda\rangle$ range independently
over the nonnegative integers. We write $s=t^\rho Y^{-1}$ for the substitution
\[
 s^\beta=t^{\langle\beta,\rho\rangle}Y^{-\beta}
 \qquad(\beta\in Q^\vee).
\]
We hold the $Y_j$ fixed as $t\to\infty$.
Di Francesco and Kedem
\cite[\S3.3.2, (3.37)]{DiFrancescoKedem} define the $q$-difference Toda
Hamiltonians by
\begin{equation}\label{eq:dfk-pieri-limit}
 H_i\coloneqq\lim_{t\to\infty}
 \mathcal H_i^{\mathfrak{g}}(t^\rho Y^{-1};q^{-1},t)
 \qquad(i\in I).
\end{equation}
Fix $\nu\in P$. By \Cref{prop:dfk-finite-Pieri}, for sufficiently
dominant $\lambda$, the coefficient of $P_{\lambda+\nu}^{\mathfrak g}$ in
$f_iP_\lambda^{\mathfrak g}$ is $b_{i,\nu}^{\mathfrak g}(q^{-\lambda}t^\rho;q^{-1},t)$.
This coefficient lies in
$\C(q,t)$ by triangularity. By Zariski density of the points $Y=q^\lambda$,
it follows that
\[
 b_{i,\nu}^{\mathfrak g}(t^\rho Y^{-1};q^{-1},t)\in\C(q,t)(Y).
\]
Since the Macdonald basis specializes to $\{\Pi_\mu\}$
by \eqref{eq:monic-limit}, the Pieri coefficients in \eqref{eq:dfk-finite-Pieri}
have limits at $Y=q^\lambda$ for sufficiently dominant $\lambda$, hence
for generic $Y$ by Zariski density.

\begin{proposition}[{\cite[Theorem~3.8, (3.37)]{DiFrancescoKedem}}]\label{prop:dfk-Whittaker-Pieri}
In types $\mathrm{B}_n$, $\mathrm{C}_n$, and $\mathrm{D}_n$, for every $i\in I$,
\begin{equation}\label{eq:dfk-Whittaker-Pieri}
 H_i\,\Pi_\bullet(x;q^{-1})=f_i(x)\Pi_\bullet(x;q^{-1}),
\end{equation}
namely, for every $\lambda\in P_+$,
{%
\begin{equation}\label{eq:dfk-Whittaker-Pieri-expanded}
 \sum_{\substack{\nu\in P\\\lambda+\nu\in P_+}}
 a_\nu^{f_i}(q^\lambda;q)\Pi_{\lambda+\nu}(x;q^{-1})
 =f_i(x)\Pi_\lambda(x;q^{-1}),
\end{equation}}
where $H_i=\sum_{\nu\in P}a_\nu^{f_i}(Y;q)T_\nu$.

\end{proposition}
In \S\ref{subsec:construction-Whittaker-map} we derive
\eqref{eq:dfk-Whittaker-Pieri} from \eqref{eq:dfk-finite-Pieri} by letting
$t\to\infty$ and prove \Cref{prop:q-Whittaker-map}
in these three types.

{
\begin{example}[Pieri products in type $\mathrm B_3$]\label{ex:B3-Pieri}
Let $G=\operatorname{Spin}_7(\C)$ and write $\Pi_\lambda=\Pi_\lambda(x;q^{-1})$.
At $\lambda=\varpi_3=(\eps_1+\eps_2+\eps_3)/2$, \eqref{eq:weight-action}
sets $(Y_1,Y_2,Y_3)=(1,1,q)$. By \eqref{eq:B-G} and
\eqref{eq:B-formulas}, evaluating the coefficients of $H_2$ at this point
gives $T_1T_2-qT_1+(1-q)$. Hence
\[
 f_2\Pi_{\varpi_3}
 =\Pi_{\varpi_2+\varpi_3}-q\Pi_{\varpi_1+\varpi_3}+(1-q)\Pi_{\varpi_3}.
\]
By \eqref{eq:B-spin-coeff}, the only nonzero coefficients
in $H_3$ at this point are $1$ for $(+,+,+)$ and $1-q$ for
$(+,+,-),(+,-,-),(-,-,-)$.
Thus
\[
 f_3\Pi_{\varpi_3}
 =\Pi_{2\varpi_3}+(1-q)(\Pi_{\varpi_2}+\Pi_{\varpi_1}+1).
\]
\end{example}}

In type $\mathrm{A}_{n-1}$, \Cref{prop:A-results}
gives $\kappa(f_i)=H_i$ for the {operators $H_i$} defined by \eqref{eq:A-Pieri}.
Thus, in all four types, \eqref{eq:invariant-generators}
and \Cref{prop:q-Whittaker-map} give the isomorphism
\[
 \kappa:R(T)^W\xrightarrow{\sim}\C[H_i\mid i\in I]\subset\cD_q^+.
\]

\section{\texorpdfstring{Relations in semi-infinite $K$-theory}{Relations in semi-infinite K-theory}}\label{sec:character-identities}
We first transpose the Pieri identity of
\Cref{prop:q-Whittaker-map} with respect to the $q$-Whittaker scalar
product (\Cref{lem:normalized-Pieri}).
The character formula for global sections of
$\cO_{\bQ_G}(\lambda)$ (\Cref{prop:global-sections})
and the injectivity of the character map (\Cref{prop:character-translation})
then give \Cref{thm:character-equality}.

\subsection{\texorpdfstring{The normalized Pieri identity}{The normalized Pieri identity}}\label{subsec:normalized-Pieri}
For $\lambda\in P_+$, set
\begin{equation}\label{eq:d-lambda}
 d_\lambda(q)=\prod_i\prod_{k=1}^{\langle\alpha_i^\vee,\lambda\rangle}(1-q^k),
 \qquad
 \widetilde\Pi_\lambda(x;q^{-1})=\frac{\Pi_\lambda(x;q^{-1})}{d_\lambda(q)}.
\end{equation}

Let $\langle\, ,\,\rangle_q$ denote
the
$\C(q)$-bilinear form on $\C(q)[P]^W$, with $q$ replaced by $q^{-1}$
in \cite[(3.8)]{ChariIon}.
In terms of the scalar product in \S~\ref{subsec:Macdonald}, we have
\[
 \langle f,g\rangle_q
 =\lim_{t\to\infty}\frac{(f,g)_{q^{-1},t}}{(1,1)_{q^{-1},t}}
 \qquad(f,g\in\C(q)[P]^W).
\]
Their constant-term formula and orthogonality theorem
\cite[Theorem~3.3]{ChariIon} give
\begin{equation}\label{eq:Whittaker-norms}
 \langle\Pi_\mu,\Pi_\nu\rangle_q=\delta_{\mu,\nu}d_\mu(q),
 \qquad
 \langle fp,g\rangle_q=\langle p,f^\vee g\rangle_q,
\end{equation}
where $\Pi_\mu=\Pi_\mu({x};q^{-1})$ and
$f,p,g\in\C(q)[P]^W$. We extend the involution
$f\mapsto f^\vee$ of \S\ref{subsec:notation} by $\C(q)$-linearity.

For the Pieri identity we take $\Phi$ of classical type.

\begin{lemma}\label{lem:normalized-Pieri}
For $f\in R(T)^W$, write
\[
 \kappa(f)=\sum_{\nu\in P}a_\nu^f(Y;q)T_\nu.
\]
For every $\lambda\in P_+$,
\begin{equation}\label{eq:normalized-Pieri}
 \sum_{\substack{\nu\in P\\\lambda+\nu\in P_+}}
 a_{-\nu}^f(q^{\lambda+\nu};q)
 \widetilde\Pi_{\lambda+\nu}({x};q^{-1})
 =f^\vee({x})\widetilde\Pi_\lambda({x};q^{-1}).
\end{equation}

\end{lemma}
\begin{proof}
Let $\lambda\in P_+$ and $\nu\in P$ satisfy
$\lambda+\nu\in P_+$. By \Cref{prop:q-Whittaker-map} and \eqref{eq:Whittaker-norms},
\begin{equation}\label{eq:coefficient-transpose}
\begin{aligned}
 a_\nu^{f^\vee}(q^\lambda;q)d_{\lambda+\nu}(q)
 &=\langle f^\vee\Pi_\lambda,\Pi_{\lambda+\nu}\rangle_q\\
 &=\langle\Pi_\lambda,f\Pi_{\lambda+\nu}\rangle_q
 =a_{-\nu}^f(q^{\lambda+\nu};q)d_\lambda(q).
\end{aligned}
\end{equation}
Apply \Cref{prop:q-Whittaker-map} to $f^\vee$ and divide by $d_\lambda(q)$.
Then \eqref{eq:coefficient-transpose} and \eqref{eq:d-lambda} give \eqref{eq:normalized-Pieri}.
\end{proof}

{
\begin{example}\label{ex:B3-normalized}
By \Cref{ex:B3-Pieri}, $a_{\eps_1}^{f_2}(q^{\varpi_3};q)=-q$.
Since $f_2^\vee=f_2$, \eqref{eq:coefficient-transpose}
in the proof of \Cref{lem:normalized-Pieri} gives
\[
 a_{-\eps_1}^{f_2}(q^{\varpi_1+\varpi_3};q)
 =-q\,\frac{d_{\varpi_1+\varpi_3}(q)}{d_{\varpi_3}(q)}=-q(1-q).
\]
\end{example}}

We now make explicit the conjugation mentioned in
\S~\ref{subsec:intro-related-work}.
In simply laced types, {the operator $\mathscr{M}_f^{\mathrm{lat}}$
of Braverman and Finkelberg} has eigenfunction
$\lambda\mapsto\widetilde\Pi_\lambda(x;q^{-1})$ with eigenvalue $f(x)$
\cite[\S1.1, Theorems~1.2--1.3]{BravermanFinkelbergWeyl}, \cite[Theorem~4.2]{ChariIon}.
In types~$\mathrm A$ and~$\mathrm D$, conjugation by
multiplication by $d_\lambda(q)$ takes ${\mathscr{M}_f^{\mathrm{lat}}}$ to $\kappa(f)$
on functions on $P_+$ extended by zero.

\subsection{\texorpdfstring{Global sections of line bundles on $\bQ_G$ and $q$-Whittaker polynomials}{Global sections of line bundles on Q\_G and q-Whittaker polynomials}}\label{subsec:global-sections}
\leavevmode
Let $\bQ_G$ be the semi-infinite flag
manifold. A point of $\bQ_G$ is a family of $\C$-lines
$L^\lambda\subset L(\lambda)[\![z]\!]$ $(\lambda\in P_+)$ satisfying
the Drinfeld--Pl\"ucker relations \cite[Definition~4.2]{KatoNaitoSagaki}.
The map $(L^\lambda)_{\lambda\in P_+}\mapsto
(L^{\varpi_i})_{i\in I}$ defines a closed embedding
\[
 \bQ_G\hookrightarrow\prod_{i\in I}\mathbb P(L(\varpi_i)[\![z]\!])
\]
\cite[Lemma~4.4]{KatoNaitoSagaki}.
Let $\pi_i$ be the projection of this embedding onto the $i$th factor. For
$\lambda\in P$, set
\[
 \cO_{\bQ_G}(\lambda)=
 \bigotimes_{i\in I}\pi_i^*\cO_{\mathbb P(L(\varpi_i)[\![z]\!])}
 \bigl(\langle\alpha_i^\vee,\lambda\rangle\bigr)
\]
\cite[\S3.1]{MaenoNaitoSagaki}, \cite[\S4.2]{KatoNaitoSagaki}.
Kato \cite[\S1.4]{KatoLoop} indexes our line bundle
$\cO_{\bQ_G}(\lambda)$ by $\iota\lambda$
(see also \cite[\S3.1]{MaenoNaitoSagaki}).

The orbits in $\bQ_G$ of the Iwahori subgroup
$\mathbf I=\operatorname{ev}_0^{-1}(B)\subset G[\![z]\!]$, where
$\operatorname{ev}_0$ is evaluation at $z=0$, are indexed by
\[
 W_{\mathrm{af}}^{\ge0}=\{ut_\beta\mid u\in W,\ \beta\in Q_+^\vee\}
 \subset W_{\mathrm{af}}=W\ltimes Q^\vee,
\]
where $t_\beta$ denotes translation by $\beta$.
For $w\in W_{\mathrm{af}}^{\ge0}$, the semi-infinite Schubert variety
$\bQ_G(w)$ is the closure in $\bQ_G$ of the $\mathbf I$-orbit indexed by $w$.
For the identity element $e\in W$, we have
$\bQ_G(e)=\bQ_G$ \cite[\S4.2]{KatoNaitoSagaki},
\cite[\S3.1]{MaenoNaitoSagaki}.

For $\lambda\in P_+$, $H^0(\bQ_G,\cO_{\bQ_G}(\lambda))$ has finite-dimensional
$T\times\C^\times$-weight spaces, where $\C^\times$ acts by loop rotation
\cite[\S4.2, Corollary~4.31]{KatoNaitoSagaki}. Its graded character $\gch_q$
records $T$-weight $\xi$ and loop-rotation weight $d$ by $x^\xi q^d$.\par

\begin{proposition}[{\cite{KatoNaitoSagaki}, \cite{NaitoSagakiDemazure}}]\label{prop:global-sections}
For every $\lambda\in P_+$,
\begin{equation}\label{eq:dual-character}
 \gch_q H^0(\bQ_G,\cO_{\bQ_G}(\lambda))
 =\widetilde\Pi_\lambda(x^{-1};q)
 \in R(T)[\![q^{-1}]\!].
\end{equation}
\end{proposition}
\begin{proof}
Let $V(\iota\lambda)$ be the level-zero extremal weight module
over the untwisted quantum affine algebra associated with $\mathfrak g$.
Its Demazure submodule $V_e^-(\iota\lambda)$ is generated by the extremal vector
of weight $\iota\lambda$ under the negative part of the quantum affine algebra \cite[(2.19)]{KatoNaitoSagaki}.
An affine weight $\xi+d\delta$, with $\delta$ the null root,
contributes $x^\xi q^d$ to the character \cite[(2.21)]{KatoNaitoSagaki}.
By Kato--Naito--Sagaki \cite[Corollary~4.31]{KatoNaitoSagaki} and
Naito--Sagaki \cite[Theorem~6.1.1]{NaitoSagakiDemazure}, respectively,
\[
 \gch_q H^0(\bQ_G,\cO_{\bQ_G}(\lambda))
 =\gch_q V_e^-(\iota\lambda)
 =\frac{P_{\iota\lambda}^{\mathfrak g}(x;q^{-1},0)}{d_{\iota\lambda}(q^{-1})}.
\]
Since $\iota$ permutes the simple coroots, \eqref{eq:d-lambda} gives
$d_{\iota\lambda}=d_\lambda$. Letting $t\to\infty$ in \eqref{eq:Macdonald-inversion}
and using \eqref{eq:monic-limit} gives
$P_{\iota\lambda}^{\mathfrak g}(x;q^{-1},0)=\Pi_\lambda(x^{-1};q)$.
Now \eqref{eq:dual-character} follows from \eqref{eq:d-lambda}
with $(x,q)$ replaced by $(x^{-1},q^{-1})$.
\end{proof}

\subsection{\texorpdfstring{The character map of Kato--Naito--Sagaki}{The character map of Kato--Naito--Sagaki}}\label{subsec:characters}
Following \cite[\S3.1]{MaenoNaitoSagaki}, we
define the $T\times\C^\times$-equivariant $K$-group
$K_{T\times\C^\times}(\bQ_G)$ to be the $R(T)[q^{\pm1}]$-module of formal sums
\begin{equation}\label{eq:schubert-expansion}
 \mathcal E=\sum_{w\in W_{\mathrm{af}}^{\ge0}}
 a_w(q)[\cO_{\bQ_G(w)}],
 \qquad a_w(q)\in R(T)[q^{\pm1}],
\end{equation}
where the coefficients satisfy
\begin{equation}\label{eq:schubert-degree-finiteness}
 \#\{w\in W_{\mathrm{af}}^{\ge0}\mid \deg_q a_w(q)\ge d\}<\infty
 \qquad(d\in\Z).
\end{equation}
Here we set $\deg_q 0=-\infty$.
Condition \eqref{eq:schubert-degree-finiteness} holds if and only if the coefficients
$q^{-N}a_w(q)$ satisfy the condition in \cite[Proposition~5.11]{KatoNaitoSagaki}
for some integer $N\geq 0$ independent of $w$.

Put $P_{++}=\sum_i\Z_{>0}\varpi_i$. For $\nu\in P_{++}$ define
\[
 \widetilde\Theta(\nu)(\mathcal E)=\sum_{w\in W_{\mathrm{af}}^{\ge0}}
 a_w(q)\,\gch_q H^0(\bQ_G,\cO_{\bQ_G(w)}(\iota\nu)).
\]
Each graded character belongs to $R(T)[\![q^{-1}]\!]$ by
\cite[Corollary~4.31]{KatoNaitoSagaki}. By \eqref{eq:schubert-degree-finiteness},
only finitely many $w$ contribute to the coefficient of each power of $q$.
We say that a condition holds for $\nu\gg0$ if there is an $N\ge0$
such that it holds for every $\nu\in P$ with
$\langle\alpha_i^\vee,\nu\rangle\ge N$ for all $i\in I$.
Let $\mathscr F_P$ be the $R(T)[q^{\pm1}]$-module of
$R(T)((q^{-1}))$-valued functions defined for $\nu\gg0$,
where we identify functions that agree for $\nu\gg0$.
We write $\Theta$ for the character map of Kato--Naito--Sagaki
\cite[Theorem~5.8]{KatoNaitoSagaki} with the twist parameter $\mu=\iota\nu$.
Thus
\begin{equation}\label{eq:character-map}
 \Theta:K_{T\times\C^\times}(\bQ_G)\longrightarrow\mathscr F_P,
 \qquad \mathcal E\longmapsto
 [\nu\longmapsto\widetilde\Theta(\nu)(\mathcal E)].
\end{equation}
For $\gamma\in Q_+^\vee$, define the right translation $\semiinfT_\gamma$ by
\[
 \semiinfT_\gamma\mathcal E
 =\sum_{w\in W_{\mathrm{af}}^{\ge0}}a_w(q)[\cO_{\bQ_G(wt_\gamma)}].
\]

\begin{proposition}[{\cite{KatoNaitoSagaki}, \cite{KounoLenartNaito}}]\label{prop:character-translation}
\leavevmode\par\nopagebreak
\begin{enumerate}[label=\textup{(\roman*)},beginpenalty=10000]
\item For every $\lambda\in P$, the class $[\cO_{\bQ_G}(\lambda)]$
belongs to $K_{T\times\C^\times}(\bQ_G)$.
\item The map $\Theta$ is injective.
\item For every $\lambda\in P$, we have
\[
 \widetilde\Theta(\nu)([\cO_{\bQ_G}(\lambda)])
 =\gch_q H^0(\bQ_G,\cO_{\bQ_G}(\lambda+\iota\nu))
 \qquad(\nu\gg0).
\]
\item The operators $\semiinfT_\gamma$, $\gamma\in Q_+^\vee$,
preserve $K_{T\times\C^\times}(\bQ_G)$. For every $\mathcal E\in K_{T\times\C^\times}(\bQ_G)$, we have
\begin{equation}\label{eq:translation}
 \widetilde\Theta(\nu)(\semiinfT_\gamma \mathcal E)
 =q^{-\langle\gamma,\nu\rangle}
 \widetilde\Theta(\nu)(\mathcal E)
 \qquad(\nu\gg0).
\end{equation}
\end{enumerate}
\end{proposition}

For \textup{(i)}, see \cite[Theorem~5.16]{KounoLenartNaito} and
\cite[Corollary~5.12]{KatoNaitoSagaki}. See also \cite[\S3.1]{MaenoNaitoSagaki}.
For \textup{(ii)} and \textup{(iii)}, see
\cite[Corollary~4.31, Theorem~5.8]{KatoNaitoSagaki}.
For \textup{(iv)}, we have $ut_\beta t_\gamma=ut_{\beta+\gamma}$, so
the map $w\mapsto wt_\gamma$ is injective on $W_{\mathrm{af}}^{\ge0}$.
Hence $\semiinfT_\gamma$ preserves \eqref{eq:schubert-degree-finiteness}.
On each Schubert class,
\cite[Corollary~4.31 and Proposition~D.1]{KatoNaitoSagaki} give
\eqref{eq:translation} for $\nu\in P_{++}$, since $-w_\circ(\iota\nu)=\nu$.
Summing with the coefficients $a_w(q)$ proves \eqref{eq:translation}.

\begin{corollary}\label{cor:line-bundle-character}
\leavevmode For every $\lambda\in P$, we have in $\mathscr F_P$
\[
 \Theta([\cO_{\bQ_G}(\lambda)])
 =\bigl[\nu\longmapsto\widetilde\Pi_{\lambda+\iota\nu}(x^{-1};q)\bigr],
\]
where the function on the right-hand side is defined for $\nu\in P_{++}$ with
$\lambda+\iota\nu\in P_+$.
\end{corollary}
\begin{proof}
For $\nu\gg0$, the weight $\lambda+\iota\nu$ is dominant.
Hence the graded character in
\Cref{prop:character-translation}\textup{(iii)} equals
$\widetilde\Pi_{\lambda+\iota\nu}(x^{-1};q)$
by \Cref{prop:global-sections}.
The assertion follows from \eqref{eq:character-map}.
\end{proof}

\subsection{\texorpdfstring{Relations in semi-infinite $K$-theory}{Relations in semi-infinite K-theory}}\label{subsec:semi-infinite-relations}
For $f\in R(T)^W$, write
\begin{equation}\label{eq:raw-expansion}
 \kappa(f)=\sum_{\lambda\in P,\,\gamma\in Q_+^\vee}
 a_{\lambda,\gamma}^f(q)Y^\gamma T_\lambda,
 \qquad a_{\lambda,\gamma}^f(q)\in\C[q^{\pm1}].
\end{equation}

\begin{samepage}
\begin{theorem}\label{thm:character-equality}
Let $f\in R(T)^W$ and $\eta\in P$. Then
\begin{equation}\label{eq:class-identity}
 \sum_{\lambda,\gamma}a_{\lambda,\gamma}^f(q^{-1})
 q^{\langle\gamma,\lambda-\eta\rangle}
 \semiinfT_{\iota\gamma}[\cO_{\bQ_G}(\eta-\lambda)]
 =f[\cO_{\bQ_G}(\eta)]
\end{equation}
in $K_{T\times\C^\times}(\bQ_G)$.
\end{theorem}

\end{samepage}
\begin{proof}
In \eqref{eq:normalized-Pieri} of \Cref{lem:normalized-Pieri},
replace $(\lambda,\nu)$ by $(\mu+\eta,-\lambda)$ and $(x,q)$ by $(x^{-1},q^{-1})$.
Using \eqref{eq:raw-expansion} and $(f^\vee)^\vee=f$, we obtain, for $\mu\gg0$,
\begin{equation}\label{eq:inverted-Pieri}
 \sum_{\lambda,\gamma}a_{\lambda,\gamma}^f(q^{-1})
 q^{-\langle\gamma,\mu+\eta-\lambda\rangle}
 \widetilde\Pi_{\mu+\eta-\lambda}(x^{-1};q)
 =f\widetilde\Pi_{\mu+\eta}(x^{-1};q).
\end{equation}
We expand both sides in $q^{-1}$.

\begingroup\emergencystretch=1em
By \Cref{prop:character-translation}\textup{(i)},
each $[\cO_{\bQ_G}(\eta-\lambda)]$ in \eqref{eq:class-identity} belongs to
$K_{T\times\C^\times}(\bQ_G)$. Since \eqref{eq:raw-expansion} is a finite sum,
for $\mu\gg0$ we may apply \Cref{cor:line-bundle-character} at $\nu=\iota\mu$
to $\eta$ and all $\eta-\lambda$ occurring in \eqref{eq:class-identity}.
By \Cref{prop:character-translation}\textup{(iv)} and
$R(T)[q^{\pm1}]$-linearity, we obtain
\[
\begin{aligned}
 \widetilde\Theta(\iota\mu)
 \bigl(\semiinfT_{\iota\gamma}[\cO_{\bQ_G}(\eta-\lambda)]\bigr)
 &=q^{-\langle\iota\gamma,\iota\mu\rangle}
   \widetilde\Pi_{\mu+\eta-\lambda}(x^{-1};q),\\
 \widetilde\Theta(\iota\mu)\bigl(f[\cO_{\bQ_G}(\eta)]\bigr)
 &=f\widetilde\Pi_{\mu+\eta}(x^{-1};q).
\end{aligned}
\]\endgroup
Since $\langle\gamma,\lambda-\eta\rangle-\langle\iota\gamma,\iota\mu\rangle
=-\langle\gamma,\mu+\eta-\lambda\rangle$,
\eqref{eq:inverted-Pieri} shows that the two sides of
\eqref{eq:class-identity} agree under $\widetilde\Theta(\iota\mu)$ for $\mu\gg0$.
Since $\iota$ permutes the simple coroots, the two sides of \eqref{eq:class-identity} have the same image under $\Theta$ by \eqref{eq:character-map}.
Now apply \Cref{prop:character-translation}\textup{(ii)}.
\end{proof}

Setting $\eta=0$ in \eqref{eq:class-identity} gives a formula for $f[\cO_{\bQ_G}]$.
For simply laced $G$, Orr
\cite[Proposition~2.4, Theorem~5.1]{OrrNilDAHA}
showed that the Schubert classes
$[\cO_{\bQ_G(w)}]$, $w\in W$, freely generate
a right module over the $q$-Heisenberg algebra
that is stable under the left action of the nil-DAHA.
Let $\varrho_0$ denote the matrix representation
of the nil-DAHA in this basis.
Kouno, Naito, Orr, and Sagaki
\cite[Appendix~A.5, (A.9)]{KounoNaitoOrrSagaki} write
\mbox{$f[\cO_{\bQ_G}]=[\cO_{\bQ_G}]\cdot\varrho_0(f^\vee)_{e,e}$}.
In type $\mathrm C_n$, the first fundamental character is
$\chi_{\varpi_1}=\sum_{\mu\in W\varpi_1}x^\mu$.
Summing the inverse Chevalley formulas of Kouno, Naito, and Orr
\cite[Theorems~1.1--1.2 and p.~433]{KounoNaitoOrrTypeC} for $x^\mu[\cO_{\bQ_G}]$
over this orbit therefore gives another expression for $\chi_{\varpi_1}[\cO_{\bQ_G}]$.

\section{\texorpdfstring{Transfer to quantum $K$-theory}{Transfer to quantum K-theory}}\label{sec:quantum-relations}

\subsection{\texorpdfstring{Kato's isomorphism}{Kato's isomorphism}}\label{subsec:quantum-comparison}
By \cite[\S3.1]{MaenoNaitoSagaki}, specializing the
Schubert coefficients at $q=1$ gives the map
\[
 \begin{aligned}
 K_{T\times\C^\times}(\bQ_G)&\longrightarrow
 K_T(\bQ_G)=\prod_{w\in W_{\mathrm{af}}^{\ge0}}R(T)[\cO_{\bQ_G(w)}],\\
 \sum_w a_w(q)[\cO_{\bQ_G(w)}]&\longmapsto
 \sum_w a_w(1)[\cO_{\bQ_G(w)}].
 \end{aligned}
\]
Each $a_w(q)$ is a Laurent polynomial by \eqref{eq:schubert-expansion},
so $a_w(1)$ is well defined.
{Evaluation at $q=1$ commutes with $\semiinfT_\gamma$.
For $\lambda\in P$, the class $[\cO_{\bQ_G}(\lambda)]$ in $K_T(\bQ_G)$
is obtained by specializing its Schubert coefficients at $q=1$
\cite[\S3.1]{MaenoNaitoSagaki}.}
We use Kato's isomorphism in the conventions of
\cite[\S5, (5.1)--(5.2)]{MaenoNaitoSagaki}.\par

\begin{samepage}
\begin{theorem}[{\cite[Corollary~3.13, Theorem~4.17]{KatoLoop}}]
\leavevmode\label{thm:quantum-comparison}
There is a $\C$-linear isomorphism
\[
 \Psi:\QK_T(G/B)\xrightarrow{\sim}K_T(\bQ_G)
\]
such that, for every $a\in\QK_T(G/B)$,
$\mu\in P$, $\gamma\in Q_+^\vee$, and $i\in I$,
\begin{gather}
 \Psi(x^\mu a)=x^{-\mu}\Psi(a),\label{eq:Kato-coefficients}\\
 \Psi([\cO_{G/B}])=[\cO_{\bQ_G}]|_{q=1},\label{eq:Kato-unit}\\
 \Psi(\NovikovQ^\gamma a)=\semiinfT_\gamma\Psi(a),\label{eq:Kato-Novikov}\\
 \Psi\bigl([\cO_{G/B}(-\varpi_i)]\star a\bigr)
 =\cO_{\bQ_G}(-\iota\varpi_i)\otimes\Psi(a).
 \label{eq:Kato-line-bundle}
\end{gather}
\end{theorem}
\end{samepage}

\begin{corollary}[{\cite[Corollary~3.13]{KatoLoop}}]\label{cor:quantum-line-comparison}
For every $\gamma\in Q_+^\vee$ and $\eta\in P$,
\begin{equation}\label{eq:Kato-comparison}
 \Psi\bigl(\NovikovQ^\gamma{\mathscr L}(\eta)\bigr)
 =\semiinfT_\gamma[\cO_{\bQ_G}(\iota\eta)]|_{q=1}.
\end{equation}
\end{corollary}
\begin{proof}
The classes $[\cO_{G/B}(-\varpi_i)]$ are units in $\QK_T(G/B)$,
and tensoring with a line bundle defines an automorphism of
$K_T(\bQ_G)$ \cite[\S3.1]{MaenoNaitoSagaki}.
Hence \eqref{eq:Kato-line-bundle} applies also to the negative
powers.
Thus \eqref{eq:Kato-comparison} follows from
\eqref{eq:Kato-unit} and \eqref{eq:Kato-Novikov}.
\end{proof}

\subsection{\texorpdfstring{Quantum $K$-theory relations from $W$-invariant characters}{Quantum K-theory relations from W-invariant characters}}\label{sec:pieri-symbol}
\begin{definition}\label{def:specialized-map}
For $f\in R(T)^W$, let $\cP(f;y,\NovikovQ)$ be obtained from $\kappa(f)$
by setting $q=1$, $Y^\gamma=\NovikovQ^{\iota\gamma}$, and
$T_\lambda=y^{-\iota\lambda}$.
The assignment $f\mapsto\cP(f;y,\NovikovQ)$ defines a $\C$-algebra homomorphism
$\cP:R(T)^W\to R(T)_y[\NovikovQ]$.
\end{definition}

By \Cref{prop:q-Whittaker-map} and the $W$-invariance of $f$,
the specialization at $\NovikovQ=0$ gives $\cP(f;y,0)=f(y)$, since $-\iota={w_\circ}$.

With the coefficients in \eqref{eq:raw-expansion},
we have
\begin{equation}\label{eq:def-P-symbol}
 \cP(f;y,\NovikovQ)=\sum_{\lambda,\gamma}a_{\lambda,\gamma}^f(1)
 \NovikovQ^{\iota\gamma}y^{-\iota\lambda}.
\end{equation}

\begin{proof}[Proof of \Cref{thm:main}]
Setting $\eta=0$ and $q=1$ in \eqref{eq:class-identity} of
\Cref{thm:character-equality} gives, in $K_T(\bQ_G)$,
\[
 \sum_{\lambda,\gamma}a_{\lambda,\gamma}^f(1)
 \semiinfT_{\iota\gamma}[\cO_{\bQ_G}(-\lambda)]|_{q=1}
 =f[\cO_{\bQ_G}]|_{q=1}.
\]
Apply $\Psi^{-1}$. By \Cref{cor:quantum-line-comparison} with degree
$\iota\gamma$ and weight $-\iota\lambda$, and by \eqref{eq:Kato-coefficients}
and \eqref{eq:Kato-unit}, we obtain
\[
 \sum_{\lambda,\gamma}a_{\lambda,\gamma}^f(1)\NovikovQ^{\iota\gamma}
 {\mathscr L}(-\iota\lambda)=f^\vee(x)
 \qquad\text{in }\QK_T(G/B).
\]
By \eqref{eq:def-P-symbol}, the left-hand side is $\cP(f;{\mathscr L},\NovikovQ)$.
\end{proof}

\section{A Borel presentation of equivariant quantum \texorpdfstring{$K$}{K}-theory}\label{sec:completion}

\subsection{\texorpdfstring{The Borel presentation}{The Borel presentation}}\label{subsec:Borel-presentation}
Write $\chi_i=\chi_{\varpi_i}$ and
$L=(L_i)_{i\in I}$ with $L_i=y^{-\varpi_i}$.
Using the map $\cP$ of \Cref{def:specialized-map}, define
\begin{equation}\label{eq:fundamental-Borel-generators}
 \mathcal R_i(L,\NovikovQ)=\cP(\chi_i^\vee;y,\NovikovQ)
 \in\C[L_j^{\pm1}\mid j\in I][\NovikovQ]\qquad(i\in I).
\end{equation}
For explicit formulas for $\mathcal R_i$, see \eqref{eq:A-Borel-generators}
in type $\mathrm A$ and Appendix~\ref{app:Borel-generators}
in types $\mathrm B$, $\mathrm C$, and $\mathrm D$.

\begin{theorem}\label{thm:presentation}
The substitution {$L_i\mapsto[\cO_{G/B}(-\varpi_i)]$}
induces an isomorphism of
$R(T)[\![\NovikovQ]\!]$-algebras
\begin{equation}\label{eq:main-presentation}
 \frac{R(T)[\![\NovikovQ]\!][L_i^{\pm1}\mid i\in I]}
 {(\mathcal R_i(L,\NovikovQ)-\chi_i(x)\mid i\in I)}
 \xrightarrow{\ \sim\ }\QK_T(G/B).
\end{equation}
\end{theorem}
Set $S=R(T)[\![\NovikovQ]\!]$, $A=S\otimes_\C R(T)_y=S[L_i^{\pm1}\mid i\in I]$, and
\[
 J=(\mathcal R_i(L,\NovikovQ)-\chi_i(x)\mid i\in I)\subset A.
\]

Modulo $J$, the algebra homomorphisms $f\mapsto\cP(f;y,\NovikovQ)$ and $f\mapsto f^\vee(x)$
agree on the dual fundamental characters $\chi_i^\vee$, which generate $R(T)^W$. Hence
\begin{equation}\label{eq:full-ideal}
 J=(\cP(f;y,\NovikovQ)-f^\vee\mid f\in R(T)^W).
\end{equation}

\begin{lemma}\label{lem:Borel-finite-generation}
The classes of the monomials
\begin{equation}
 \bigl\{y^{w\lambda}\ \big|\ w\in W,\quad
\lambda=\textstyle\sum_{j\in I}m_j\varpi_j,\quad m_j\in\{0,1\}\bigr\}
\label{eq:Sspan}
\end{equation}
span $A/J$ over $S$.
\end{lemma}
\begin{proof}
For $i\in I$, write
$\cP(f_i;y,\NovikovQ)=\sum_{\mu\in P}b_\mu(\NovikovQ)y^\mu$.
By \Cref{rem:Borel-weight-support} in types $\mathrm B_n,\mathrm C_n,\mathrm D_n$
and by \eqref{eq:A-Pieri} in type $\mathrm A_{n-1}$,
\[
 b_\mu(\NovikovQ)\ne0\ \Longrightarrow\ \mu\in\operatorname{conv}(W\varpi_i),
 \qquad b_{w\varpi_i}(0)=1\quad(w\in W).
\]
Here $\operatorname{conv}(W\varpi_i)$ denotes the convex hull of
$\{w\varpi_i\mid w\in W\}$ in $P\otimes_\Z\mathbb R$.

We prove by induction on $\|w\lambda\|^2$
that the class of 
$y^{w\lambda}$ is an $S$-linear combination of the classes of the monomials in the set \eqref{eq:Sspan}.
Write an arbitrary weight as $w\lambda$ with $\lambda=\sum_j m_j\varpi_j$ dominant.
If every $m_j\le1$, then $y^{w\lambda}$ is one of the stated generators.
Otherwise, choose $i$ with $m_i\ge2$. Then $\lambda-2\varpi_i$ is dominant.
For $u\in W$, $u\varpi_i$ is a weight of ${L(\varpi_i)}$, so
$\varpi_i-u\varpi_i$ is a nonnegative integral combination of simple roots. By convexity,
$\varpi_i-\nu\in\sum_j\mathbb R_{\ge0}\alpha_j$ for
$\nu\in\operatorname{conv}(W\varpi_i)$. Hence
$(\lambda-2\varpi_i,\nu-\varpi_i)\le0$. Together with
$\|\nu\|\le\|\varpi_i\|$, this gives
\[
 \|\lambda-\varpi_i+\nu\|^2
 \le \|\lambda\|^2-\|\nu-\varpi_i\|^2.
\]
By \eqref{eq:full-ideal}, $\cP(f_i;y,\NovikovQ)=f_i^\vee(x)$ in $A/J$.
Multiplying by $y^{w(\lambda-\varpi_i)}$ and isolating the term
with $\mu=w\varpi_i$, we obtain
\[
 b_{w\varpi_i}(\NovikovQ)y^{w\lambda}
 = f_i^\vee(x)y^{w(\lambda-\varpi_i)}
   -\sum_{\mu\ne w\varpi_i} b_\mu(\NovikovQ)y^{w(\lambda-\varpi_i)+\mu}.
\]
For the first term on the right, take $\mu=0$.
Indeed, $0=\frac{1}{|W|}\sum_{u\in W}u\varpi_i$ since $W$ has no nonzero
fixed vector in $P\otimes_\Z\mathbb R$.
For each nonzero term on
the right, $\nu=w^{-1}\mu$ lies in $\operatorname{conv}(W\varpi_i)$ and
differs from $\varpi_i$. Substituting this $\nu$ in the norm inequality gives
\[
 \|w(\lambda-\varpi_i)+\mu\|^2
 \le \|w\lambda\|^2-\|\mu-w\varpi_i\|^2<\|w\lambda\|^2.
\]
Since $b_{w\varpi_i}(0)=1$, we may divide by $b_{w\varpi_i}(\NovikovQ)$
and apply the induction hypothesis to each monomial on the right.
\end{proof}

\begin{proof}[Proof of \Cref{thm:presentation}]
By \Cref{thm:main}, the substitution $y^\lambda\mapsto{\mathscr L}(\lambda)$
induces an $S$-algebra map $\phi:A/J\to\QK_T(G/B)$.
The reduction of $\phi$ modulo $\mathfrak m_{\NovikovQ}$
sends $y^\lambda$ to $[\cO_{G/B}(\lambda)]$.
Since $\cP(f;y,0)=f(y)$, the classical equivariant Borel
presentation of $K_T(G/B)$
\cite{McLeod}, \cite[Theorem~4.4]{KostantKumar}
implies that this map is an isomorphism.

The ring $S$ is a Noetherian integral domain complete for the
$\mathfrak m_{\NovikovQ}$-adic topology. The Schubert basis makes
$\QK_T(G/B)$ free over $S$ and its reduction $K_T(G/B)$ free over
$R(T)$, both of rank $|W|$.
By \Cref{lem:Borel-finite-generation}, $A/J$ is finitely generated over $S$.
Thus \cite[Proposition~2.1]{GuMihalceaSharpeXuZhangZou} implies that $\phi$ is an isomorphism.
\end{proof}

{
\begin{example}[The second defining relation in type $\mathrm B_3$]\label{ex:B3-Borel}
Since $\chi_2^\vee=\chi_2=f_1+f_2$, the polynomial $\mathcal R_2$ is obtained
from $H_1+H_2$. The coefficients of $T_1$ in $H_1$ and $H_2$ are $1$ and
$qY_2Y_3-(1+q)Y_3$, respectively, by \eqref{eq:B-H1} and \Cref{ex:B3-transfer}.
Here $\iota=\mathrm{id}$, so \Cref{def:specialized-map} sends $Y_i$ to
$\NovikovQ_i$ and $T_1$ to $y^{-\eps_1}=L_1$. At $q=1$ the two terms give
\[
 \bigl(1+\NovikovQ_2\NovikovQ_3-2\NovikovQ_3\bigr)L_1
\]
in $\mathcal R_2$. See \eqref{eq:B3-borel-F2} for the full expression for $\mathcal R_2$.
\end{example}}

\begin{remark}\leavevmode\label{rem:other-generators}
Let $g_1,\ldots,g_m$ generate $R(T)^W$ as a $\C$-algebra.
By \eqref{eq:full-ideal},
\[
 J=(\cP(g_a^\vee;y,\NovikovQ)-g_a(x)\mid 1\le a\le m).
\]
\end{remark}

\subsection{\texorpdfstring{Comparison in type $\mathrm C$}{Comparison in type C}}\label{subsec:C-comparison}
\begin{remark}\leavevmode\label{rem:C-KN-comparison}
In type $\mathrm{C}_n$, set $\NovikovQ_0=0$ and
$z_k=\frac{1-\NovikovQ_{k-1}}{1-\NovikovQ_k}y^{-\eps_k}$ for $1\leq k\leq n$.
Then $\cP(f_i;y,\NovikovQ)$ is the polynomial $F_i(z;\NovikovQ)$ of
Kouno--Naito \cite[Definitions~3.1 and~3.3]{KounoNaito}.
For the comparison of the coefficients, see \Cref{subsec:Fi-app-C}.
Since $\chi_i=f_i-f_{i-2}$, our relations $\mathcal R_i(L,\NovikovQ)=\chi_i(x)$
and the relations $F_i(z;\NovikovQ)=f_i(x)$ of \cite[Theorem~3.6]{KounoNaito}
generate the same ideal in $R(T)[\![\NovikovQ]\!][z_1^{\pm1},\ldots,z_n^{\pm1}]$.
Under this change of variables, the two presentations induce the same map
from this Laurent polynomial ring to $\QK_T(G/B)$ \cite[Proposition~4.2]{KounoNaito}.
\end{remark}

\section{Difference equations for the \texorpdfstring{$\cJ$}{J}-function}
\label{sec:J-function}
We use the embedding
$\Psi_q\colon K_T(G/B)[q^{\pm1}][\NovikovQ]\hookrightarrow K_{T\times\C^\times}(\bQ_G)$
(\Cref{subsec:graded-comparison}) to deduce
$\widehat H_f\cJ=f\cJ$ (\Cref{thm:J-annihilation}) from \Cref{thm:character-equality}.

\subsection{\texorpdfstring{The $\cJ$-function and shift operators}{The J-function and shift operators}}\label{subsec:J-shifts}
Put $\mathcal V={K_T(G/B)}((q))[\![\NovikovQ]\!]$.
Rational functions of $q$ act through their Laurent expansions
at $q=0$. For $\eta\in P$, define $q^{\pm\partial_\eta}$
and $D_\eta$ on $\mathcal V$ coefficientwise by
\[
 q^{\pm\partial_\eta}(\NovikovQ^\beta a)
 =q^{\pm\langle\beta,\eta\rangle}\NovikovQ^\beta a,
 \qquad
 D_\eta=[\cO_{G/B}(\eta)]q^{-\partial_\eta}
 \quad(\beta\in Q_+^\vee,\ a\in K_T(G/B)((q))).
\]
Line bundles act by the classical product.
In the notation of \cite[\S2.5]{IMT},
$\partial_{\varpi_i}=\NovikovQ_i\partial/\partial\NovikovQ_i$. In particular,
$q^{-\partial_{\varpi_i}}$ acts by
\[
 q^{-\partial_{\varpi_i}}F(\NovikovQ_1,\ldots,\NovikovQ_i,\ldots)
 =F(\NovikovQ_1,\ldots,q^{-1}\NovikovQ_i,\ldots).
\]
Thus
\begin{equation}\label{eq:J-D-relations}
 D_\eta D_\zeta=D_{\eta+\zeta},\qquad
 D_\eta \NovikovQ^\beta=q^{-\langle\beta,\eta\rangle}\NovikovQ^\beta D_\eta.
\end{equation}
Let $\mathsf T_q\colon\mathcal V\xrightarrow{\sim}\mathcal V$
be the $T$-equivariant fundamental solution of \cite[\S2.4]{IMT}
with the big quantum parameter set to zero \cite[(1.24)]{KatoLoop}. It is
$R(T)((q))[\![\NovikovQ]\!]$-linear. Set
\[
 \cJ(\NovikovQ,q)=\mathsf T_q([\cO_{G/B}]),\qquad
 A_i(q)=\mathsf T_q^{-1}D_{-\varpi_i}\mathsf T_q,
 \qquad
 A^\eta=\prod_i A_i(q)^{-\langle\alpha_i^\vee,\eta\rangle}.
\]
The function $\cJ$ is $(1-q)^{-1}$ times
the function in \cite[Definition~2.4]{IMT}
under the same specialization. Hence
$\cJ|_{\NovikovQ=0}=[\cO_{G/B}]$.
With the line-bundle convention of \S\ref{subsec:notation},
$A_i(q)$ denotes the shift operator of \cite[\S2.5, (2)]{IMT},
including the shift $\NovikovQ_i\mapsto q\NovikovQ_i$. In particular,
$\mathsf T_q A^\eta=D_\eta\mathsf T_q$.
Consequently, for any finite noncommutative Laurent polynomial $F$
in the shift operators, with coefficients in $R(T)[q^{\pm1}][\![\NovikovQ]\!]$,
\begin{equation}\label{eq:IMT-J-shift}
 F\bigl((D_{-\varpi_i})_{i\in I}\bigr)\cJ=0
 \quad\Longleftrightarrow\quad
 F\bigl((A_i(q))_{i\in I}\bigr)[\cO_{G/B}]=0.
\end{equation}
To prove \eqref{eq:IMT-J-shift}, apply the isomorphism $\mathsf T_q$
to the equation on the right. The map $\mathsf T_q$ commutes with the coefficients of $F$,
conjugates each $A_i(q)$ to $D_{-\varpi_i}$, and sends $[\cO_{G/B}]$ to $\cJ$.
See also \cite[Remark~2.11, Proposition~2.12]{IMT}
and \cite[Theorem~1.33, Remark~1.34]{KatoLoop}.

The operator $A_i(q)q^{-\partial_{\varpi_i}}$ is
$R(T)((q))[\![\NovikovQ]\!]$-linear.
In the Schubert basis, each coefficient of $\NovikovQ^\beta$
in its matrix is regular at $q=1$ by \cite[Proposition~2.10]{IMT}. Put
\begin{equation}\label{eq:IMT-A-com}
 A_{i,\mathrm{com}}
 :=\left.\bigl(A_i(q)q^{-\partial_{\varpi_i}}\bigr)\right|_{q=1}
 =A_i(1).
\end{equation}
By \cite[Corollary~2.9]{IMT}, $A_{i,\mathrm{com}}$ commutes
with the map $b\mapsto b\star a$ for every $a\in\QK_T(G/B)$.
Hence $A_{i,\mathrm{com}}(a)=A_{i,\mathrm{com}}([\cO_{G/B}])\star a$.
For $G/B$, Anderson--Chen--Tseng~\cite[\S2.2, Lemma~6]{ACT} prove
\begin{equation}\label{eq:IMT-line-multiplication}
 A_{i,\mathrm{com}}(a)=[\cO_{G/B}(-\varpi_i)]\star a
 \qquad(a\in\QK_T(G/B)).
\end{equation}
It follows from \eqref{eq:quantum-lines} that, as endomorphisms of
$\QK_T(G/B)$,
\begin{equation}\label{eq:IMT-general-line}
 \left.A^\eta\right|_{q=1}
 =\prod_i A_{i,\mathrm{com}}^{-\langle\alpha_i^\vee,\eta\rangle}
 ={\mathscr L}(\eta)\star
 \qquad(\eta\in P).
\end{equation}

\subsection{\texorpdfstring{The comparison map $\Psi_q$}{The comparison map Psi\_q}}\label{subsec:graded-comparison}
Let
\[
 \Psi_q\colon K_T(G/B)[q^{\pm1}][\NovikovQ]
 \hookrightarrow K_{T\times\C^\times}(\bQ_G)
\]
be the restriction of the graded embedding in \cite[Remark~3.12]{KatoLoop}
to polynomials in the Novikov variables.
By \cite[Corollary~4.19]{KatoLoop}, each shift operator $A_i(q)$ preserves the domain of $\Psi_q$.
We use the conventions of \cite[\S5]{MaenoNaitoSagaki} and \Cref{subsec:global-sections}.
After inverting the Novikov variables, apply \cite[(3.21)]{KatoLoop}
to the unit, the $A_i(q)$ and $\NovikovQ^\beta$.
Since each $\semiinfT_\gamma$ is injective on
$K_{T\times\C^\times}(\bQ_G)$, we have, even before localization,
\begin{equation}\label{eq:graded-comparison}
 \Psi_q\bigl(x^\mu q^k\NovikovQ^\beta A^\xi[\cO_{G/B}]\bigr)
 =x^{-\mu}q^k\semiinfT_\beta[\cO_{\bQ_G}(\iota\xi)]
\end{equation}
for $\mu\in P$, $k\in\Z$, $\beta\in Q_+^\vee$, and $\xi\in-P_+$.\par

\subsection{\texorpdfstring{Difference equations}{Difference equations}}\label{subsec:J-equations}
{Write $\NovikovQ^\iota=(\NovikovQ_{\iota(i)})_{i\in I}$.}
For $f\in R(T)^W$, define a difference operator on $\mathcal V$ by
\begin{equation}\label{eq:J-operator}
\begin{aligned}
 \widehat H_f
 &=\sum_{\lambda,\gamma}a_{\lambda,\gamma}^{f^\vee}(q^{-1})
 q^{\langle\gamma,\lambda\rangle}\NovikovQ^{\iota\gamma}D_{-\iota\lambda}\\
 &=\sum_\lambda D_{-\iota\lambda}\,
 a_\lambda^{f^\vee}(\NovikovQ^\iota;q^{-1}),
\end{aligned}
\end{equation}
where $a_\lambda^{f^\vee}(Y;q)=\sum_\gamma a_{\lambda,\gamma}^{f^\vee}(q)Y^\gamma$
as in \eqref{eq:raw-expansion}.
The assignments
\[
 q\longmapsto q^{-1},\qquad
 Y^\gamma\longmapsto \NovikovQ^{\iota\gamma},\qquad
 T_\lambda\longmapsto D_{-\iota\lambda}
 \qquad (\gamma\in Q_+^\vee,\ \lambda\in P)
\]
extend to a $\C$-algebra antihomomorphism from $\cD_q^+$ to
$\operatorname{End}_{R(T)((q))}(\mathcal V)$.
Indeed, \eqref{eq:J-D-relations} gives
\[
 \NovikovQ^{\iota\gamma}D_{-\iota\lambda}
 =q^{-\langle\gamma,\lambda\rangle}
 D_{-\iota\lambda}\NovikovQ^{\iota\gamma},
\]
as required by \eqref{eq:D-relations}.
Applying the antihomomorphism to ${\kappa}(f^\vee)$ gives \eqref{eq:J-operator}.
Since the image of $\kappa$ is commutative,
$f\mapsto\widehat H_f$ is a $\C$-algebra homomorphism.

\begin{theorem}\label{thm:J-annihilation}
For every $f\in R(T)^W$,
\begin{equation}\label{eq:J-annihilation}
 (\widehat H_f-f)\cJ(\NovikovQ,q)=0.
\end{equation}
\end{theorem}

\begin{proof}
Applying \Cref{thm:character-equality} to $f^\vee$ gives,
for every $\eta\in P$,
\begin{equation}\label{eq:semi-inf-rel}
 \sum_{\lambda,\gamma}a_{\lambda,\gamma}^{f^\vee}(q^{-1})
 q^{\langle\gamma,\lambda-\eta\rangle}
 \semiinfT_{\iota\gamma}[\cO_{\bQ_G}(\eta-\lambda)]
 =f^\vee[\cO_{\bQ_G}(\eta)].
\end{equation}
Since the sum is finite, we may choose $\eta\in-P_+$ such that
$\eta-\lambda\in-P_+$ for every $\lambda$ occurring in
\eqref{eq:semi-inf-rel}.
Since $\iota$ preserves $-P_+$, the powers of $A_i(q)$ in
$A^{\iota\eta}$ and $A^{\iota(\eta-\lambda)}$ are nonnegative.

By \eqref{eq:graded-comparison} and the injectivity of $\Psi_q$,
\eqref{eq:semi-inf-rel} gives
\begin{equation}\label{eq:rel_O}
 \sum_{\lambda,\gamma}a_{\lambda,\gamma}^{f^\vee}(q^{-1})
 q^{\langle\gamma,\lambda-\eta\rangle}
 \NovikovQ^{\iota\gamma}A^{\iota(\eta-\lambda)}[\cO_{G/B}]
 =fA^{\iota\eta}[\cO_{G/B}].
\end{equation}

Under $\mathsf T_q$, the left-hand side of \eqref{eq:rel_O}
becomes, using $\mathsf T_q A^\xi=D_\xi\mathsf T_q$, 
\begin{equation}\label{eq:J-calibrated}
\begin{aligned}
 {}&\sum_{\lambda,\gamma}a_{\lambda,\gamma}^{f^\vee}(q^{-1})
 q^{\langle\gamma,\lambda-\eta\rangle}
 \NovikovQ^{\iota\gamma}D_{\iota(\eta-\lambda)}\cJ
 =D_{\iota\eta}\sum_{\lambda,\gamma}a_{\lambda,\gamma}^{f^\vee}(q^{-1})
 q^{\langle\gamma,\lambda\rangle}
 \NovikovQ^{\iota\gamma}D_{-\iota\lambda}\cJ
 =D_{\iota\eta}\widehat H_f\cJ.
\end{aligned}
\end{equation}
The right-hand side becomes $D_{\iota\eta}f\cJ$.
Hence $D_{\iota\eta}(\widehat H_f-f)\cJ=0$.
Since $D_{\iota\eta}$ is invertible on $\mathcal V$,
cancellation proves \eqref{eq:J-annihilation}.
\end{proof}

\begin{remark}\label{rem:IMT-relations}
The relations in \Cref{thm:main} can also be recovered from
\Cref{thm:J-annihilation} by \cite[Proposition~2.12]{IMT}.
Indeed, \eqref{eq:IMT-J-shift} gives
\[
 \sum_{\lambda,\gamma}a_{\lambda,\gamma}^{f^\vee}(q^{-1})
 q^{\langle\gamma,\lambda\rangle}
 \NovikovQ^{\iota\gamma}A^{-\iota\lambda}[\cO_{G/B}]
 =f[\cO_{G/B}].
\]
The coefficients and the shift operators are regular at $q=1$ by
\eqref{eq:raw-expansion} and
\eqref{eq:IMT-A-com}--\eqref{eq:IMT-general-line}.
Specializing and using \eqref{eq:IMT-general-line} gives
$\cP(f^\vee;{\mathscr L},\NovikovQ)=f$.
Replacing $f$ by $f^\vee$ yields \Cref{thm:main}.
\end{remark}

\section{{\texorpdfstring{Explicit formulas for the $q$-difference Toda Hamiltonians}{Explicit formulas for the q-difference Toda Hamiltonians}}}\label{sec:explicit-formulas}

\subsection{\texorpdfstring{The universal solution and the characterization of $H_i$}{The universal solution and the characterization of H\_i}}\label{subsec:common-identification}
{Assume} that $\Phi$ is of type
$\mathrm{B}_n$ or $\mathrm{C}_n$ with $n\geq2$, or of type
$\mathrm{D}_n$ with $n\geq4$.
Using the universal solution of \Cref{prop:universal}, we characterize
the $H_i$ of \eqref{eq:dfk-pieri-limit} in \Cref{lem:recognition}.
We then apply the lemma to derive the formulas in
\S\S\ref{subsec:explicit-B}--\ref{subsec:explicit-C}.

We use the invariant generators $f_i$ in
\eqref{eq:distinguished-generators}--\eqref{eq:D-generators}.
For an indeterminate $u$, we have
$f_i(x)=[u^i]\prod_k(1+ux_k)(1+ux_k^{-1})$ at each non-spin node
\cite[Table~2, Definition~A.14, (A.30)--(A.32)]{DiFrancescoKedem}.
Adjoin $v=q^{1/2}$ and put $\cD_v=\C(v)\otimes_{\C(q)}\cD_q$.
In \S\S\ref{subsec:B-spin-commutation} and~\ref{subsec:D-spin-commutation}
we extend $\cD_v$ by adjoining $T_{\pm\eps_k/2}$ for $1\le k\le n$.
Set
\[
 \F=\operatorname{Frac}(\C(v)[P]),\quad
 \M=\F[\![Y_1,\ldots,Y_n]\!],\quad
 \M^{\mathrm{rat}}=\C(v)(Y)\otimes_{\C(v)[Y]}\M.
\]
The natural map $\M\to\M^{\mathrm{rat}}$ is injective, since $\M$
is torsion-free over $\C(v)[Y]$. Let $\cD_v^{\mathrm{rat}}$ consist of
finite sums $\sum_{\nu\in P} a_\nu(Y)T_\nu$ with $a_\nu\in\C(v)(Y)$.
It acts $\F$-linearly on $\M^{\mathrm{rat}}$:
a rational function $a(Y)$ acts by multiplication, and, for
$\nu\in P$ and $h\in\M^{\mathrm{rat}}$,
\begin{equation}\label{eq:universal-action}
 T_\nu h(Y)={x}^\nu
 h(q^{\langle\alpha_1^\vee,\nu\rangle}Y_1,\ldots,
 q^{\langle\alpha_n^\vee,\nu\rangle}Y_n).
\end{equation}
The substitution in \eqref{eq:universal-action} preserves $\M$
and extends to $\M^{\mathrm{rat}}$.
The operators $Y^\beta$ and $T_\nu$ satisfy \eqref{eq:D-relations}.
The factor $x^\nu$ in \eqref{eq:universal-action} comes from shifting
$x^\lambda$ in \cite[(5.20)]{DiFrancescoKedem} to $x^{\lambda+\nu}$.
By \Cref{subsec:Pieri-limits}, the limit in \eqref{eq:dfk-pieri-limit}
is a finite sum of shifts with coefficients in $\C(q)(Y)$, so $H_i\in\cD_v^{\mathrm{rat}}$.

\begin{proposition}[{\cite[(5.20), (5.23), \S5.3]{DiFrancescoKedem}}]\label{prop:universal}
There is a series
\[
 {\mathcal K}=1+\sum_{0\ne\beta\in Q_+^\vee}k_\beta({x})Y^\beta\in\M
\]
such that ${H_i}{\mathcal K}={f_i({x})}{\mathcal K}$
for every $i\in I$. Every solution of
${H_1} f={f_1({x})}f$ in $\M$ is
$c{\mathcal K}$ for a unique $c\in\F$.
\end{proposition}

\begin{lemma}[{\cite[\S5.3]{DiFrancescoKedem}}]\label{lem:faithfulness}
If $D\in\cD_v^{\mathrm{rat}}$ and $D{\mathcal K}=0$, then $D=0$.
\end{lemma}
\begin{proof}
After clearing denominators, we may assume
$D=\sum_\nu b_\nu(Y)T_\nu$ with $b_\nu\in\C(v)[Y]$.
If $D\ne0$, choose a monomial $Y^\beta$ of least total degree
occurring in its coefficients. Since $\mathcal K|_{Y=0}=1$,
$[Y^\beta](D\mathcal K)=\sum_\nu([Y^\beta]b_\nu)x^\nu\ne0$
by linear independence of the monomials $x^\nu$ over $\C(v)$,
a contradiction.
\end{proof}

\begin{lemma}[{\cite[\S2.3, Lemma]{GiventalLee}}, cf. {\cite[Lemma~1]{KimToda}}]\label{lem:recognition}
Fix $i\in I$. Let $D=\sum_{\nu\in\Omega}a_\nu(Y)T_\nu$, where
$\Omega\subset P$ is finite and $a_\nu(Y)\in\C(v)[Y]$.
If $[D,H_1]=0$ and $\sum_{\nu\in\Omega}a_\nu(0)x^\nu=f_i(x)$,
then $D=H_i$.
\end{lemma}
\begin{proof}
Since $[D,{H_1}]=0$ and $D$ is $\F$-linear,
\Cref{prop:universal} gives
${H_1}(D{\mathcal K})={f_1({x})}D{\mathcal K}$.
The constant term of $D{\mathcal K}\in\M$ is
${f_i({x})}$, so \Cref{prop:universal} gives
$D{\mathcal K}={f_i({x})}{\mathcal K}={H_i}{\mathcal K}$.
Apply \Cref{lem:faithfulness} to $D-{H_i}$.
\end{proof}

\begin{samepage}
\subsection{Type \texorpdfstring{$\mathrm{B}_n^{(1)}$}{B(n)(1)}}\label{subsec:explicit-B}
\subsubsection{\texorpdfstring{The first $q$-difference Toda Hamiltonian}{The first q-difference Toda Hamiltonian}}
In type $\mathrm B_n$, \eqref{eq:D-relations} and \Cref{subsec:invariant-generators} give
\[
 T_kY_i=q^{\delta_{k,i}-\delta_{k,i+1}}Y_iT_k\ (i<n),
 \qquad T_kY_n=q^{2\delta_{k,n}}Y_nT_k.
\]
\end{samepage}

Let $u$ be an indeterminate commuting with all coefficients
and shifts.

The first {$q$-difference Toda Hamiltonian} is
\begin{align}\label{eq:B-H1}
 {H_1}={}&T_1+\sum_{k=2}^n(1-Y_{k-1})T_k
 +\sum_{k=1}^{n-1}(1-Y_k)T_k^{-1}\notag\\*
 &+(1-Y_n)(1-q^{-1}Y_n)T_n^{-1}
 +qY_{n-1}Y_n-(1+q)Y_n,
\end{align}
by the $\mathrm{B}_n^{(1)}$ formula following (3.39) in \cite[\S3.3.2, Theorem~3.9]{DiFrancescoKedem}.

\subsubsection{Transfer matrices and spin coefficients}
\label{subsubsec:B-transfer}
We write $\braket{\mathrm L}{\mathrm R}$ for the product of the row vector
$\bra{\mathrm L}$ and the column vector $\ket{\mathrm R}$.
Index the rows and columns of $L_i(u)$ in the order $\Xi=(0,+,-,\pairlabel)$, and set
\[
 |0|=0,\quad |+|=|-|=1,\quad |\pairlabel|=2,
 \qquad\chi(+) =1,\quad\chi(-)=-1,
\]
with $\chi(0)=\chi(\pairlabel)=0$.
In row $\xi$ of $L_i(u)$, $|\xi|$ is the degree in $u$ and $\chi(\xi)$ is the
exponent of $T_i$.
The left boundary row is $\bra{\mathrm L}=(1,1,1,1)$.
Put
\begin{equation}\label{eq:B-C}
 {C_{\mathrm{B}}(Y_i)=\begin{pmatrix}
 1&1-Y_i&1&1-Y_i\\
 1&1&1&1\\
 1-Y_i&(1-Y_i)(1-q^{-1}Y_i)&1&1-Y_i\\
 1-qY_i&1-Y_i&1&1
 \end{pmatrix},}
\end{equation}
and $L_i(u)_{\xi,\xi'}=C_{\mathrm{B}}(Y_i)_{\xi,\xi'}T_i^{\chi(\xi)}u^{|\xi|}$
for $1\leq i\leq n-1$. {The right boundary vector is}
\begin{equation}\label{eq:B-end}
 {\ket{\mathrm R(u)}}=\begin{pmatrix}
 1-uY_n\\
 uT_n\\
 u(1-Y_n)(1-q^{-1}Y_n)T_n^{-1}\\
 u^2-quY_n
 \end{pmatrix}.
\end{equation}
 Define
\begin{equation}\label{eq:B-G}
 \mathcal G_{\mathrm{B}}(u)={\bra{\mathrm L}} L_1(u)\cdots L_{n-1}(u){\ket{\mathrm R(u)}}.
\end{equation}

{
\begin{example}[Coefficients of $T_1$ and $T_1^{-1}$ in the type $\mathrm B_3$ Hamiltonian $H_2$]\label{ex:B3-transfer}
To obtain the shifts $T_1$ and $T_1^{-1}$ in degree two, take the entries
$uT_1$ and $u(1-Y_1)T_1^{-1}$ in column $0$ of $L_1(u)$,
in rows $+$ and $-$, respectively. In row $0$ of $L_2(u)\ket{\mathrm R(u)}$,
the degree-one term with identity shift is $-uY_3-qu(1-Y_2)Y_3$.
Thus \eqref{eq:B-formulas} gives
\[
 a_{\eps_1}^{f_2}(Y;q)=qY_2Y_3-(1+q)Y_3,\qquad
 a_{-\eps_1}^{f_2}(Y;q)=(1-Y_1)a_{\eps_1}^{f_2}(Y;q).
\]
\end{example}}

For $\sigma\in\{\pm1\}^n$, put $\lambda_\sigma=\frac12\sum_k\sigma_k\eps_k\in P$
and
\begin{equation}\label{eq:B-spin-coeff}
 {b_\sigma}(Y)=\prod_{i<n}(1-Y_i)^{\1_{\{\sigma_i=-1,\sigma_{i+1}=1\}}}
 (1-Y_n)^{\1_{\{\sigma_n=-1\}}}.
\end{equation}
The indicator $\1_{\{C\}}$ is $1$ if the condition $C$ holds and $0$ otherwise.

\subsubsection{\texorpdfstring{The coefficient of $u$ and the specialization at $Y=0$}{The coefficient of u and the specialization at Y=0}}
\begin{lemma}\label{lem:B-first}
$[u]\mathcal G_{\mathrm{B}}(u)={H_1}$.
\end{lemma}
\begin{proof}
Substituting \eqref{eq:B-C} and \eqref{eq:B-end} into
\eqref{eq:B-G} and taking the coefficient of $u$ gives \eqref{eq:B-H1}.
\end{proof}
\begin{lemma}\label{lem:B-zero}
One has
\[
 \mathcal G_{\mathrm{B}}(u)|_{Y=0}=\prod_k(1+uT_k)(1+uT_k^{-1}),
 \qquad {b_\sigma}(0)=1\quad(\sigma\in\{\pm1\}^n).
\]
\end{lemma}
\begin{proof}
Set ${\ket{c_i}}={}^t(1,uT_i,uT_i^{-1},u^2)$.
Then $L_i|_{Y=0}={\ket{c_i}}{\bra{\mathrm L}}$ and
${\ket{\mathrm R}}|_{Y=0}=\ket{c_n}$.
The first equality follows from
$\braket{\mathrm L}{c_i}=(1+uT_i)(1+uT_i^{-1})$.
The assertion about ${b_\sigma}$ follows from \eqref{eq:B-spin-coeff}.
\end{proof}

\subsubsection{\texorpdfstring{Commutation with $H_1$ at non-spin nodes}{Commutation with H1 at non-spin nodes}}
\label{subsec:B-nonspin-commutation}
For $n\geq3$, write ${H_1}=\sum_{i=1}^{n-1}{H_1^{(i)}}$, where
\begin{align*}
 {H_1^{(1)}}&=T_1+(1-Y_1)(T_1^{-1}+T_2),\\
 {H_1^{(i)}}&=(1-Y_i)(T_i^{-1}+T_{i+1})\quad(2\leq i\leq n-2),\\
 {H_1^{(n-1)}}&=(1-Y_{n-1})(T_{n-1}^{-1}+T_n)
 +(1-Y_n)(1-q^{-1}Y_n)T_n^{-1}\\
 &\hspace{12mm}+qY_{n-1}Y_n-(1+q)Y_n.
\end{align*}
For a matrix $A$ and an operator $h$, put
\mbox{$[A,h]_{ij}=A_{ij}h-hA_{ij}$}.
\begin{lemma}\label{lem:B-nonspin}
$\bigl[[u^i]\mathcal G_{\mathrm{B}}(u),{H_1}\bigr]=0$ for $1\leq i<n$.
\end{lemma}
\begin{proof}
{For $n\geq3$, take the matrices $X_{i,i+1}(u)$ from \S\ref{app:B-nonspin}.
We omit the argument $u$ from $X_{i,i+1}$, $L_i$, and $\ket{\mathrm R}$.}
Substituting \eqref{eq:B-C} and \eqref{eq:B-end} and using
\eqref{eq:D-relations} to place coefficients before shifts gives
\begin{align}
 [L_{i-1}L_iL_{i+1},{H_1^{(i)}}]
 &=X_{i-1,i}L_{i+1}-L_{i-1}X_{i,i+1}&& (2\leq i\leq n-2),
 \label{eq:B-ns-interior}\\
 {\bra{\mathrm L}}[L_1L_2,{H_1^{(1)}}]&=-{\bra{\mathrm L}}X_{1,2},\label{eq:B-ns-left}\\
 [L_{n-2}L_{n-1}{\ket{\mathrm R}},H_1^{(n-1)}]
 &=X_{n-2,n-1}{\ket{\mathrm R}}.\label{eq:B-ns-right}
\end{align}
The relations \eqref{eq:D-relations} also show that $L_j$ commutes
with ${H_1^{(i)}}$ for $1\leq i\leq n-2$ and $|j-i|\geq2$, and that
${\ket{\mathrm R}}$ commutes with ${H_1^{(i)}}$ for $1\leq i\leq n-2$.
For $j\leq n-3$, $L_j$ commutes with
$H_1^{(n-1)}$. Therefore
\begin{align*}
 [\mathcal G_{\mathrm{B}},{H_1}]
 ={}&-{\bra{\mathrm L}}X_{1,2}L_3\cdots L_{n-1}{\ket{\mathrm R}}\\*
 &+\sum_{i=2}^{n-2}{\bra{\mathrm L}}L_1\cdots L_{i-2}
 (X_{i-1,i}L_{i+1}-L_{i-1}X_{i,i+1})
 L_{i+2}\cdots L_{n-1}{\ket{\mathrm R}}\\*
 &+{\bra{\mathrm L}}L_1\cdots L_{n-3}X_{n-2,n-1}{\ket{\mathrm R}}=0.
\end{align*} For $n=3$ the sum is empty.
Extracting $[u^i]$ proves the assertion. For $n=2$ it is \Cref{lem:B-first}.
\end{proof}

\subsubsection{\texorpdfstring{Commutation with $H_1$ at the spin node}{Commutation with H1 at the spin node}}
\label{subsec:B-spin-commutation}
To allow $T_k^{1/2}=T_{\eps_k/2}$ in \eqref{eq:B-spin-transfer},
we enlarge $\cD_v$ by adjoining $T_{\pm\eps_k/2}$ for $1\le k\le n$
since $\eps_k/2\notin P$. Put
$\widehat P=\frac12\bigoplus_k\Z\eps_k$ and let
$\widehat\cD_v$ be the $\C(v)$-algebra generated by $Y^\beta$
for $\beta\in Q^\vee$ and $T_\nu$ for $\nu\in\widehat P$, with
the relations \eqref{eq:D-relations}, where
$T_\nu Y^\beta=v^{2\langle\beta,\nu\rangle}Y^\beta T_\nu$.
Then $\cD_v\subset\widehat\cD_v$.

Index the rows and columns by $(+,-)$.
Put ${\bra{\mathrm L_{\spn}}}=(1,1)$ and
\begin{equation}\label{eq:B-spin-transfer}
 S_i=\begin{pmatrix}T_i^{1/2}&T_i^{1/2}\\
 (1-Y_i)T_i^{-1/2}&T_i^{-1/2}\end{pmatrix}\ (i<n),
 \qquad{\ket{\mathrm R_{\spn}}}=\begin{pmatrix}T_n^{1/2}\\(1-Y_n)T_n^{-1/2}\end{pmatrix}.
\end{equation}
\begin{lemma}\label{lem:B-spin-transfer}
\[
 \sum_{\sigma\in\{\pm1\}^n}{b_\sigma}(Y)T_{\lambda_\sigma}
 ={\bra{\mathrm L_{\spn}}}S_1\cdots S_{n-1}{\ket{\mathrm R_{\spn}}}.
\]
\end{lemma}
\begin{proof}
Expand the matrix product over sign sequences
$\sigma\in\{\pm1\}^n$. For $1\leq i<n$, the factor at position $i$ contributes
$T_i^{\sigma_i/2}$ and, when $(\sigma_i,\sigma_{i+1})=(-1,1)$,
a factor $1-Y_i$. The last entry contributes $1-Y_n$ when $\sigma_n=-1$.
Each shift commutes with all coefficients to its right, so the summand is
${b_\sigma}(Y)T_{\lambda_\sigma}$.
Since $\lambda_\sigma\in P$, the matrix product belongs to $\cD_v$.
\end{proof}
\begin{lemma}\label{lem:B-spin}
$[{\bra{\mathrm L_{\spn}}}S_1\cdots S_{n-1}{\ket{\mathrm R_{\spn}}},{H_1}]=0$ for $n\geq2$.
\end{lemma}
\begin{proof}
For $n\geq3$, the matrices $X_{i,i+1}^{\spn}$ in {\S\ref{app:B-spin}}
satisfy \eqref{eq:B-sp-interior}--\eqref{eq:B-sp-right}, as follows by
substituting \eqref{eq:B-spin-transfer} and moving the shifts
past the coefficients using \eqref{eq:D-relations}.
\begin{align}
 [S_{i-1}S_iS_{i+1},{H_1^{(i)}}]
 &=X_{i-1,i}^{\spn}S_{i+1}-S_{i-1}X_{i,i+1}^{\spn}&& (2\leq i\leq n-2),
 \label{eq:B-sp-interior}\\
 {\bra{\mathrm L_{\spn}}}[S_1S_2,{H_1^{(1)}}]&=-{\bra{\mathrm L_{\spn}}}X_{1,2}^{\spn},\label{eq:B-sp-left}\\
 [S_{n-2}S_{n-1}{\ket{\mathrm R_{\spn}}},{H_1^{(n-1)}}]
 &=X_{n-2,n-1}^{\spn}{\ket{\mathrm R_{\spn}}}.\label{eq:B-sp-right}
\end{align}
By \eqref{eq:D-relations}, $S_j$ commutes with ${H_1^{(i)}}$ for
$1\leq i\leq n-2$ and $|j-i|\geq2$, and
${\ket{\mathrm R_{\spn}}}$ commutes with ${H_1^{(i)}}$ for $1\leq i\leq n-2$.
Also, $S_j$ commutes with ${H_1^{(n-1)}}$ for $j\leq n-3$.
Expand $[{\bra{\mathrm L_{\spn}}}S_1\cdots S_{n-1}{\ket{\mathrm R_{\spn}}},\sum_i {H_1^{(i)}}]$
and substitute \eqref{eq:B-sp-interior}--\eqref{eq:B-sp-right}.
As in the proof of \Cref{lem:B-nonspin}, each term containing
$X_{i,i+1}^{\spn}$ occurs twice with opposite signs.
For $n=2$, substituting \eqref{eq:B-spin-transfer} and using
\eqref{eq:D-relations} gives
$[{\bra{\mathrm L_{\spn}}}S_1{\ket{\mathrm R_{\spn}}},{H_1}]=0$.
\end{proof}

\subsubsection{{\texorpdfstring{Formulas for the $q$-difference Toda Hamiltonians}{Formulas for the q-difference Toda Hamiltonians}}}
\begin{theorem}\label{thm:B-identification}
For $n\geq2$, the $q$-difference Toda Hamiltonians are
\begin{equation}\label{eq:B-formulas}
 \begin{aligned}
 {H_i}&=[u^i]\mathcal G_{\mathrm{B}}(u) &&(1\leq i<n),\\
 {H_n}&=\sum_{\sigma\in\{\pm1\}^n}
 {b_\sigma}(Y)T_{\lambda_\sigma}.
 \end{aligned}
\end{equation}
\end{theorem}
\begin{proof}
The operators on the right belong to $\cD_q^+$. Setting $Y=0$ and replacing each $T_\nu$ by $x^\nu$
gives $f_i(x)$ by \Cref{lem:B-zero}.
Commutation with ${H_1}$ follows from
\Cref{lem:B-nonspin,lem:B-spin-transfer,lem:B-spin}.
Apply \Cref{lem:recognition}.
\end{proof}

\begin{samepage}
\subsection{Type \texorpdfstring{$\mathrm{D}_n^{(1)}$}{D(n)(1)}}\label{subsec:explicit-D}
\subsubsection{\texorpdfstring{The first $q$-difference Toda Hamiltonian}{The first q-difference Toda Hamiltonian}}
In type $\mathrm D_n$, \eqref{eq:D-relations} and \Cref{subsec:invariant-generators} give
\[
 T_kY_i=q^{\delta_{k,i}-\delta_{k,i+1}}Y_iT_k\ (i<n),\qquad
 T_kY_n=q^{\delta_{k,n-1}+\delta_{k,n}}Y_nT_k.
\]
\end{samepage}
The first {$q$-difference Toda Hamiltonian} is
\begin{align}\label{eq:D-H1}
 {H_1}={}&T_1+\sum_{k=2}^n(1-Y_{k-1})T_k
 +\sum_{k=1}^{n-2}(1-Y_k)T_k^{-1}\notag\\
 &+(1-Y_{n-1})(1-Y_n)T_{n-1}^{-1}+(1-Y_n)T_n^{-1},
\end{align}
by the $\mathrm{D}_n^{(1)}$ formula following (3.39) in \cite[\S3.3.2, Theorem~3.9]{DiFrancescoKedem}.

\subsubsection{Transfer matrices and half-spin coefficients}
Use $\Xi=(0,+,-,\pairlabel)$ and ${\bra{\mathrm L}}=(1,1,1,1)$, with
$|\xi|$ and $\chi(\xi)$ defined in \Cref{subsubsec:B-transfer}. Put
\begin{equation}\label{eq:D-C}
 C_{\mathrm{D}}(Y_i)=C_{\mathrm{B}}(Y_i).
\end{equation}
For $1\leq i\leq n-2$, put
$L_i(u)_{\xi,\xi'}=C_{\mathrm{D}}(Y_i)_{\xi,\xi'}T_i^{\chi(\xi)}u^{|\xi|}$.
{At the half-spin nodes, set
\[\setlength{\arraycolsep}{3pt}\medmuskip=1.25mu
 C_{n-1}=
 \begin{pmatrix}
 1&1-Y_{n-1}&1-Y_n&1-Y_{n-1}-Y_n\\
 1&1&1&1\\
 (1-Y_{n-1})(1-Y_n)&(1-Y_{n-1})(1-q^{-1}Y_{n-1})&(1-Y_n)(1-q^{-1}Y_n)&(1-Y_{n-1})(1-Y_n)\\
 1-q(Y_{n-1}+Y_n)&1-Y_{n-1}&1-Y_n&1
 \end{pmatrix}
\]
and $L_{n-1}(u)_{\xi,\xi'}=(C_{n-1})_{\xi,\xi'}T_{n-1}^{\chi(\xi)}u^{|\xi|}$.}
The right boundary vector is
\begin{equation}\label{eq:D-end}
 {\ket{\mathrm R(u)}}=\begin{pmatrix}
 1\\
 uT_n\\
 uT_n^{-1}\\
 u^2
 \end{pmatrix}.
\end{equation}
Define
\begin{equation}\label{eq:D-G}
 \mathcal G_{\mathrm{D}}(u)={\bra{\mathrm L}}L_1(u)\cdots L_{n-1}(u){\ket{\mathrm R(u)}}.
\end{equation}
For $\sigma\in\{\pm1\}^n$, put $\lambda_\sigma=\frac12\sum_k\sigma_k\eps_k\in P$ and
\begin{align}\label{eq:D-spin-coeff}
 {b_\sigma}(Y)={}&
 \prod_{i=1}^{n-2}(1-Y_i)^{\1_{\{\sigma_i=-1,\sigma_{i+1}=1\}}}\notag\\*
 &\times(1-Y_{n-1})^{\1_{\{\sigma_{n-1}=-1,\sigma_n=1\}}}
 (1-Y_n)^{\1_{\{\sigma_{n-1}=-1,\sigma_n=-1\}}}.
\end{align}

\subsubsection{\texorpdfstring{The coefficient of $u$ and the specialization at $Y=0$}{The coefficient of u and the specialization at Y=0}}
\begin{lemma}\label{lem:D-first}
$[u]\mathcal G_{\mathrm{D}}(u)={H_1}$.
\end{lemma}
\begin{proof}
Taking the coefficient of $u$ in \eqref{eq:D-G} gives exactly
\eqref{eq:D-H1}.
\end{proof}
\begin{lemma}\label{lem:D-zero}
One has
\begin{equation}
 \mathcal G_{\mathrm{D}}(u)|_{Y=0}=\prod_k(1+uT_k)(1+uT_k^{-1}),
 \qquad {b_\sigma}(0)=1\quad(\sigma\in\{\pm1\}^n).
 \label{eq:GDu}
\end{equation}
\end{lemma}
\begin{proof}
Set ${\ket{c_i}}={}^t(1,uT_i,uT_i^{-1},u^2)$.
Then $L_i|_{Y=0}={\ket{c_i}}{\bra{\mathrm L}}$ and
${\ket{\mathrm R}}|_{Y=0}=\ket{c_n}$.
The formula \eqref{eq:GDu} follows from
$\braket{\mathrm L}{c_i}=(1+uT_i)(1+uT_i^{-1})$.
The assertion about ${b_\sigma}$ follows from \eqref{eq:D-spin-coeff}.
\end{proof}

\subsubsection{\texorpdfstring{Commutation with $H_1$ at non-spin nodes}{Commutation with H1 at non-spin nodes}}
\label{subsec:D-nonspin-commutation}
Write ${H_1}=\sum_{i=1}^{n-2}{H_1^{(i)}}$, where
\begin{align*}
 {H_1^{(1)}}&=T_1+(1-Y_1)(T_1^{-1}+T_2),\\
 {H_1^{(i)}}&=(1-Y_i)(T_i^{-1}+T_{i+1})\quad(2\leq i\leq n-3),\\
 {H_1^{(n-2)}}&=(1-Y_{n-2})(T_{n-2}^{-1}+T_{n-1})
 +(1-Y_{n-1})(1-Y_n)T_{n-1}^{-1}
 +(1-Y_n)T_n^{-1}+(1-Y_{n-1})T_n.
\end{align*}
\begin{lemma}\label{lem:D-nonspin}
For $1\leq i\leq n-2$, $\bigl[[u^i]\mathcal G_{\mathrm{D}}(u),{H_1}\bigr]=0$.
\end{lemma}
\begin{proof}
The matrices ${X_{i,i+1}}$ in \S\ref{app:B-nonspin} satisfy
\begin{equation}\label{eq:D-ns-local}
\begin{aligned}
 [L_{i-1}L_iL_{i+1},{H_1^{(i)}}]
 &={X_{i-1,i}}L_{i+1}-L_{i-1}{X_{i,i+1}}
 &\quad&(2\leq i\leq n-3),\\
 {\bra{\mathrm L}}[L_1L_2,{H_1^{(1)}}]&=-{\bra{\mathrm L}}{X_{1,2}},\\
 [L_{n-3}L_{n-2}L_{n-1}{\ket{\mathrm R}},{H_1^{(n-2)}}]
 &={X_{n-3,n-2}}L_{n-1}{\ket{\mathrm R}}.
\end{aligned}
\end{equation}
The three commutator identities follow entrywise from \eqref{eq:D-relations},
\eqref{eq:D-C}, the formula for $L_{n-1}$ at the half-spin nodes, and \eqref{eq:D-end}. By \eqref{eq:D-relations},
$L_j$ commutes with ${H_1^{(i)}}$ for $1\leq i\leq n-3$ and $|j-i|\geq2$,
$L_{n-1}{\ket{\mathrm R}}$ commutes with ${H_1^{(i)}}$ for $1\leq i\leq n-3$,
and $L_j$ commutes with ${H_1^{(n-2)}}$ for $j\leq n-4$.
As in the proof of \Cref{lem:B-nonspin}, the two terms containing
each $X_{i,i+1}$ cancel. For $n=4$ only the two boundary terms occur.
Hence $[\mathcal G_{\mathrm D}(u),H_1]=0$.
\end{proof}

\subsubsection{\texorpdfstring{Commutation with $H_1$ at the half-spin nodes}{Commutation with H1 at the half-spin nodes}}
\label{subsec:D-spin-commutation}
For the transfer matrices, define $\widehat\cD_v$ as in
\Cref{subsec:B-spin-commutation}, now with the coroot lattice of
$\mathrm{D}_n$, and write $T_k^{1/2}=T_{\eps_k/2}$.
Index the rows and columns by $(+,-)$.
For $\varepsilon\in\{1,-1\}$ and $1\leq i\leq n-2$, set
\begin{equation}\label{eq:D-S}
 S_i(\varepsilon)=\begin{pmatrix}
 T_i^{1/2}&T_i^{1/2}\\
 \varepsilon(1-Y_i)T_i^{-1/2}&\varepsilon T_i^{-1/2}
 \end{pmatrix},\qquad {\bra{\mathrm L_{\spn}}}=(1,1),
\end{equation}
and
\begin{equation}\label{eq:D-s}
 S_{n-1}(\varepsilon)=
 \begin{pmatrix}
 T_{n-1}^{1/2}&T_{n-1}^{1/2}\\
 \varepsilon(1-Y_{n-1})T_{n-1}^{-1/2}&\varepsilon(1-Y_n)T_{n-1}^{-1/2}
 \end{pmatrix},\qquad
 {\ket{\mathrm R_{\spn}(\varepsilon)}}=\begin{pmatrix}
 T_n^{1/2}\\
 \varepsilon T_n^{-1/2}
 \end{pmatrix}.
\end{equation}
Put $\mathcal S(\varepsilon)={\bra{\mathrm L_{\spn}}}S_1(\varepsilon)\cdots
S_{n-1}(\varepsilon){\ket{\mathrm R_{\spn}(\varepsilon)}}$.
Its expansion has shifts $T_{\lambda_\sigma}$ with $\lambda_\sigma\in P$,
so $\mathcal S(\varepsilon)\in\cD_v$.
\begin{lemma}\label{lem:D-spin-transfer}
For $\delta\in\{1,-1\}$,
\[
 \sum_{\substack{\sigma\in\{\pm1\}^n\\\prod_k\sigma_k=\delta}}
 {b_\sigma}(Y)T_{\lambda_\sigma}
 =\frac{\mathcal S(1)+\delta\mathcal S(-1)}2.
\]
\end{lemma}
\begin{proof}
Expand the matrix product over $\sigma\in\{\pm1\}^n$.
The summand indexed by $\sigma$ is
\[
 \varepsilon^{\#\{k:\sigma_k=-1\}}
 {b_\sigma}(Y)T_{\lambda_\sigma}.
\]  Since $(-1)^{\#\{k:\sigma_k=-1\}}=\prod_k\sigma_k$,
$(\mathcal S(1)+\delta\mathcal S(-1))/2$ retains exactly the terms with
$\prod_k\sigma_k=\delta$.
\end{proof}
\begin{lemma}\label{lem:D-spin}
For $\varepsilon\in\{1,-1\}$, $[\mathcal S(\varepsilon),{H_1}]=0$.
\end{lemma}
\begin{proof}
We suppress $\varepsilon$ in $S_i(\varepsilon)$ and $\ket{\mathrm R_{\spn}(\varepsilon)}$.
For each $\varepsilon$, the matrices $X_{i,i+1}^{\spn,\varepsilon}$
in \S\ref{app:D-spin} satisfy
\begin{equation}\label{eq:D-sp-local}
\begin{aligned}
 [S_{i-1}S_iS_{i+1},{H_1^{(i)}}]
 &=X_{i-1,i}^{\spn,\varepsilon}S_{i+1}
 -S_{i-1}X_{i,i+1}^{\spn,\varepsilon}
 &\quad&(2\leq i\leq n-3),\\
 {\bra{\mathrm L_{\spn}}}[S_1S_2,{H_1^{(1)}}]&=-{\bra{\mathrm L_{\spn}}}X_{1,2}^{\spn,\varepsilon},\\
 [S_{n-3}S_{n-2}S_{n-1}{\ket{\mathrm R_{\spn}}},{H_1^{(n-2)}}]
 &=X_{n-3,n-2}^{\spn,\varepsilon}S_{n-1}{\ket{\mathrm R_{\spn}}}.
\end{aligned}
\end{equation}
Substituting \eqref{eq:D-S}--\eqref{eq:D-s} and using
\eqref{eq:D-relations} verifies \eqref{eq:D-sp-local}.
Equation \eqref{eq:D-relations} also shows that $S_j$ commutes with ${H_1^{(i)}}$
for $1\leq i\leq n-3$ and $|j-i|\geq2$, that $S_{n-1}{\ket{\mathrm R_{\spn}}}$ commutes
with ${H_1^{(i)}}$ for $1\leq i\leq n-3$, and that $S_j$ commutes with
${H_1^{(n-2)}}$ for $j\leq n-4$.
Expand $[\mathcal S(\varepsilon),\sum_i {H_1^{(i)}}]$ and substitute
\eqref{eq:D-sp-local}. Each term containing
$X_{i,i+1}^{\spn,\varepsilon}$ occurs twice with opposite signs,
as in the proof of \Cref{lem:D-nonspin}.
\end{proof}

\subsubsection{{\texorpdfstring{Formulas for the $q$-difference Toda Hamiltonians}{Formulas for the q-difference Toda Hamiltonians}}}
\begin{theorem}\label{thm:D-identification}
For $n\geq4$, the $q$-difference Toda Hamiltonians are
\begin{equation}\label{eq:D-formulas}
 \begin{aligned}
 {H_i}&=[u^i]\mathcal G_{\mathrm{D}}(u) &&(1\leq i\leq n-2),\\
 {H_{n-1}}&=\sum_{\substack{\sigma\in\{\pm1\}^n\\\prod_k\sigma_k=-1}}
 {b_\sigma}(Y)T_{\lambda_\sigma},\\
 {H_n}&=\sum_{\substack{\sigma\in\{\pm1\}^n\\\prod_k\sigma_k=1}}
 {b_\sigma}(Y)T_{\lambda_\sigma}.
 \end{aligned}
\end{equation}
\end{theorem}
\begin{proof} Setting $Y=0$ and replacing each $T_\nu$ by $x^\nu$
gives $f_i(x)$ by \Cref{lem:D-zero}.
Commutation with ${H_1}$ follows from
\Cref{lem:D-nonspin,lem:D-spin-transfer,lem:D-spin}.
Apply \Cref{lem:recognition}.
\end{proof}

\begin{samepage}
\subsection{Type \texorpdfstring{$\mathrm{C}_n^{(1)}$}{C(n)(1)}}\label{subsec:explicit-C}
\subsubsection{\texorpdfstring{The first $q$-difference Toda Hamiltonian}{The first q-difference Toda Hamiltonian}}
In type $\mathrm C_n$, \eqref{eq:D-relations} and \Cref{subsec:invariant-generators} give
\[
 T_kY_i=q^{\delta_{k,i}-\delta_{k,i+1}}Y_iT_k\ (i<n),\qquad
 T_kY_n=q^{\delta_{k,n}}Y_nT_k.
\]
\end{samepage}
The first {$q$-difference Toda Hamiltonian} is
\begin{equation}\label{eq:C-H1}
 {H_1}=T_1+\sum_{k=2}^n(1-Y_{k-1})T_k
 +\sum_{k=1}^{n-1}(1-Y_k)T_k^{-1}+(1-Y_n)T_n^{-1},
\end{equation}
by the $\mathrm{C}_n^{(1)}$ formula following (3.39) in \cite[\S3.3.2, Theorem~3.9]{DiFrancescoKedem}.

\subsubsection{Transfer matrices}
Use $\Xi=(0,+,-,\pairlabel,0^*)$ and ${\bra{\mathrm L}}=(1,1,1,1,0)$, with
$|\xi|$ and $\chi(\xi)$ as in \Cref{subsubsec:B-transfer}
for $\xi\in\{0,+,-,\pairlabel\}$
and $|0^*|=\chi(0^*)=0$. Put
\begin{equation}\label{eq:C-C}
 C_{\mathrm{C}}(Y_i)_{\xi,\xi'}=
 \begin{cases}
 C_{\mathrm{D}}(Y_i)_{\xi,\xi'} & \text{if }\xi,\xi'\in\{0,+,-,\pairlabel\},\\
 qY_i & \text{if }(\xi,\xi')=(\pairlabel,0^*),\\
 Y_i & \text{if }(\xi,\xi')=(0^*,0^*),\\
 0 & \text{otherwise}.
 \end{cases}
\end{equation}
For $1\leq i\leq n-1$, put
$L_i(u)_{\xi,\xi'}=C_{\mathrm{C}}(Y_i)_{\xi,\xi'}T_i^{\chi(\xi)}u^{|\xi|}$. {The right boundary vector is}
\begin{equation}\label{eq:C-end}
 {\ket{\mathrm R(u)}}=\begin{pmatrix}
 1\\
 uT_n\\
 u(1-Y_n)T_n^{-1}\\
 u^2\\
 Y_n
 \end{pmatrix}.
\end{equation}
Define
\begin{equation}\label{eq:C-G}
 \mathcal G_{\mathrm{C}}(u)={\bra{\mathrm L}}L_1(u)\cdots L_{n-1}(u){\ket{\mathrm R(u)}}.
\end{equation}

\subsubsection{\texorpdfstring{The coefficient of $u$ and the specialization at $Y=0$}{The coefficient of u and the specialization at Y=0}}
\begin{lemma}\label{lem:C-first}
$[u]\mathcal G_{\mathrm{C}}(u)={H_1}$.
\end{lemma}
\begin{proof}
Extracting the coefficient of $u$ in \eqref{eq:C-G} gives
\eqref{eq:C-H1}.
\end{proof}
\begin{lemma}\label{lem:C-zero}
\[
 \mathcal G_{\mathrm{C}}(u)|_{Y=0}=\prod_k(1+uT_k)(1+uT_k^{-1}).
\]
\end{lemma}
\begin{proof}
With ${\ket{c_i}}={}^t(1,uT_i,uT_i^{-1},u^2,0)$, one has
$L_i|_{Y=0}={\ket{c_i}}{\bra{\mathrm L}}$ and
${\ket{\mathrm R}}|_{Y=0}=\ket{c_n}$.
The formula follows from
$\braket{\mathrm L}{c_i}=(1+uT_i)(1+uT_i^{-1})$.
\end{proof}

\subsubsection{Commutation with \texorpdfstring{$H_1$}{H1}}
\label{subsec:C-commutation}
For $n\geq3$, write ${H_1}=\sum_{i=1}^{n-1}{H_1^{(i)}}$, where
\begin{align*}
 {H_1^{(1)}}&=T_1+(1-Y_1)(T_1^{-1}+T_2),\\
 {H_1^{(i)}}&=(1-Y_i)(T_i^{-1}+T_{i+1})\quad(2\leq i\leq n-2),\\
 {H_1^{(n-1)}}&=(1-Y_{n-1})(T_{n-1}^{-1}+T_n)+(1-Y_n)T_n^{-1}.
\end{align*}
\begin{lemma}\label{lem:C-commute}
For $n\geq2$ and $1\leq i\leq n$, $\bigl[[u^i]\mathcal G_{\mathrm{C}}(u),{H_1}\bigr]=0$.
\end{lemma}
\begin{proof}
For $n\geq3$, \S\ref{app:C} gives matrices $X_{i,i+1}$ satisfying
\begin{equation}\label{eq:C-local}
\begin{aligned}
 [L_{i-1}L_iL_{i+1},{H_1^{(i)}}]
 &=X_{i-1,i}L_{i+1}-L_{i-1}X_{i,i+1}
 &\quad&(2\leq i\leq n-2),\\
 {\bra{\mathrm L}}[L_1L_2,{H_1^{(1)}}]&=-{\bra{\mathrm L}}X_{1,2},\\
 [L_{n-2}L_{n-1}{\ket{\mathrm R}},H_1^{(n-1)}]
 &=X_{n-2,n-1}{\ket{\mathrm R}}.
\end{aligned}
\end{equation}
Substituting \eqref{eq:C-C}--\eqref{eq:C-end} and using
\eqref{eq:D-relations} verifies \eqref{eq:C-local}.
The relations \eqref{eq:D-relations} also show that $L_j$ commutes
with ${H_1^{(i)}}$ for $1\leq i\leq n-2$ and $|j-i|\geq2$, that
${\ket{\mathrm R}}$ commutes with ${H_1^{(i)}}$ for $1\leq i\leq n-2$,
and that $L_j$ commutes with $H_1^{(n-1)}$ for $j\leq n-3$.
The same cancellation as in the proof of \Cref{lem:B-nonspin} gives
$[\mathcal G_{\mathrm C}(u),H_1]=0$ for $n\ge3$.
For $n=3$ only the boundary terms occur.
For $n=2$, expanding \eqref{eq:C-G} and using
\eqref{eq:D-relations} gives
$\bigl[[u^{2}]\mathcal G_{\mathrm{C}}(u),{H_1}\bigr]=0$,
and the case $i=1$ is \Cref{lem:C-first}.
\end{proof}

\subsubsection{{\texorpdfstring{Formulas for the $q$-difference Toda Hamiltonians}{Formulas for the q-difference Toda Hamiltonians}}}
\begin{theorem}\label{thm:C-identification}
For $n\geq2$, the $q$-difference Toda Hamiltonians are
\begin{equation}\label{eq:C-formulas}
 {H_i}=[u^i]\mathcal G_{\mathrm{C}}(u)\qquad(1\leq i\leq n).
\end{equation}
\end{theorem}
\begin{proof}
By \Cref{lem:C-zero,lem:C-commute}, we may apply
\Cref{lem:recognition} to $[u^i]\mathcal G_{\mathrm C}(u)$.
\end{proof}

\subsection{\texorpdfstring{Pieri identities for the {$q$-difference} Toda Hamiltonians}{Pieri identities for the q-difference Toda Hamiltonians}}
\label{subsec:construction-Whittaker-map}

\begin{lemma}\label{lem:Whittaker-generators}
In types $\mathrm{B}_n$, $\mathrm{C}_n$, and $\mathrm{D}_n$, the operators
$H_i$ are commuting elements of $\cD_q^+$. The assignment $f_i\mapsto H_i$
therefore defines a $\C$-algebra homomorphism
$\kappa:R(T)^W\to\cD_q^+$.
\end{lemma}
\begin{proof}
By \Cref{thm:B-identification,thm:D-identification,thm:C-identification},
$H_i\in\cD_q^+$ since the entries of $L_k(u)$ and the corresponding boundary vectors
lie in $\cD_q^+[u]$ and the coefficients in \eqref{eq:B-spin-coeff} and
\eqref{eq:D-spin-coeff} lie in $\C[Y]$.
By \Cref{prop:universal}, $H_i\mathcal K=f_i(x)\mathcal K$.
Since the $H_i$ act $\F$-linearly, $[H_i,H_j]\mathcal K=0$ for every $i,j$.
\Cref{lem:faithfulness} gives $[H_i,H_j]=0$. The homomorphism now follows
from \eqref{eq:invariant-generators}, since the $f_i$ freely generate $R(T)^W$.
\end{proof}

\begin{lemma}\label{lem:Whittaker-boundary}
Write $H_i=\sum_{\nu\in P}a_\nu^{f_i}(Y;q)T_\nu$. Then
\begin{equation}\label{eq:Whittaker-coefficient-vanishing}
 a_\nu^{f_i}(q^\lambda;q)=0
 \qquad(\lambda\in P_+,\ \lambda+\nu\notin P_+).
\end{equation}
\end{lemma}
\begin{proof}
Fix $\nu\in P$. By \eqref{eq:dfk-pieri-limit} and the coefficientwise
limit proved in \Cref{subsec:Pieri-limits},
\[
 \lim_{t\to\infty} b_{i,\nu}^{\mathfrak{g}}(t^\rho Y^{-1};q^{-1},t)
 =a_\nu^{f_i}(Y;q).
\]
For the two denominator factors in \eqref{eq:dfk-denominator-factors},
put $d=\langle\beta,\rho\rangle>0$.
At $s=t^\rho Y^{-1}$, dividing each factor by its highest power of $t$ gives
\[
 \begin{aligned}
 t^{-d}(1-q^a s^\beta)
   &=t^{-d}-q^aY^{-\beta} &&\longrightarrow -q^aY^{-\beta},\\
 1-q^at^{-1}s^{-\beta}
   &=1-q^at^{-1-d}Y^\beta &&\longrightarrow 1
 \end{aligned}
 \qquad(t\to\infty).
\]
Write
$b_{i,\nu}^{\mathfrak g}(t^\rho Y^{-1};q^{-1},t)=N(t^{-1},Y)/D(t^{-1},Y)$
after dividing numerator and denominator
by the highest power of $t$ in the denominator.
Then $D(0,Y)=cY^\gamma$ for some nonzero scalar $c$ and $\gamma\in Q^\vee$.
Since $N/D$ has a limit as $t\to\infty$ for generic $Y$,
the Laurent polynomial $N(t^{-1},Y)$
has no positive powers of $t$.
For $\lambda\in P_+$, $D(0,q^\lambda)=cq^{\langle\gamma,\lambda\rangle}\ne0$,
so we may set $Y=q^\lambda$ and $t^{-1}=0$ in either order. Thus
\[
 a_\nu^{f_i}(q^\lambda;q)
 =\frac{N(0,q^\lambda)}{D(0,q^\lambda)}
 =\lim_{t\to\infty} b_{i,\nu}^{\mathfrak g}(q^{-\lambda}t^\rho;q^{-1},t).
\]
If $\lambda+\nu\notin P_+$, this limit is zero
by \eqref{eq:dfk-finite-vanishing}
of \Cref{prop:dfk-finite-Pieri}, proving~\eqref{eq:Whittaker-coefficient-vanishing}.
\end{proof}

\begin{proof}[Proof of \Cref{prop:dfk-Whittaker-Pieri}]
Take $t\to\infty$ in \eqref{eq:dfk-finite-Pieri} of
\Cref{prop:dfk-finite-Pieri} at fixed $\lambda\in P_+$.
By the denominator calculation in the proof of \Cref{lem:Whittaker-boundary},
the coefficient of each shift $T_\nu$ tends to $a_\nu^{f_i}(q^\lambda;q)$.
By \eqref{eq:monic-limit}, $P_\lambda^{\mathfrak g}$ and each
$P_{\lambda+\nu}^{\mathfrak g}$ in the sum tend to $\Pi_\lambda$ and
$\Pi_{\lambda+\nu}$, respectively. This gives \eqref{eq:dfk-Whittaker-Pieri}.
\end{proof}

\begin{proof}[Proof of \Cref{prop:q-Whittaker-map} in types $\mathrm B_n$, $\mathrm C_n$, and $\mathrm D_n$]
By \Cref{lem:Whittaker-generators}, the assignment $f_i\mapsto H_i$
defines a $\C$-algebra homomorphism $\kappa:R(T)^W\to\cD_q^+$.
By \eqref{eq:invariant-generators} and linearity, it suffices to prove
\eqref{eq:finite-Pieri} for monomials in the $f_i$.
We induct on the degree. The case $f=1$ is immediate, and
\Cref{prop:dfk-Whittaker-Pieri} gives the case $f=f_i$.
Suppose \eqref{eq:finite-Pieri} holds for $f=g$ and every $\lambda\in P_+$,
where $g$ is a monomial in the $f_i$, and write
$\kappa(g)=\sum_{\mu\in P}a_\mu^g(Y;q)T_\mu$.
Fix $\lambda\in P_+$ and abbreviate $\Pi_\eta=\Pi_\eta(x;q^{-1})$ for $\eta\in P_+$.
To expand $\kappa(f_i g)=H_i\kappa(g)$, we use the
commutation relation \eqref{eq:D-relations} in the form
$T_\nu a_\mu^g(Y;q)=a_\mu^g(q^\nu Y;q)T_\nu$.
Here $(q^\nu Y)_j=q^{\langle\alpha_j^\vee,\nu\rangle}Y_j$.
At $Y=q^\lambda$ we have $q^\nu Y=q^{\lambda+\nu}$, so \eqref{eq:weight-action} gives
\[
 \bigl(\kappa(f_i g)\Pi_\bullet\bigr)(\lambda)
 =\sum_{\nu\in P} a_\nu^{f_i}(q^\lambda;q)
 \left(\sum_{\substack{\mu\in P\\\lambda+\nu+\mu\in P_+}}
 a_\mu^g(q^{\lambda+\nu};q)\Pi_{\lambda+\nu+\mu}\right).
\]
By \Cref{lem:Whittaker-boundary}, $a_\nu^{f_i}(q^\lambda;q)=0$
unless $\lambda+\nu\in P_+$. For each remaining $\nu$, the inner sum is
$(\kappa(g)\Pi_\bullet)(\lambda+\nu)$ by \eqref{eq:weight-action}
and hence equals $g(x)\Pi_{\lambda+\nu}$ by induction.
The Pieri identity \eqref{eq:dfk-Whittaker-Pieri} now gives
\[
 \bigl(\kappa(f_i g)\Pi_\bullet\bigr)(\lambda)
 =\sum_{\substack{\nu\in P\\\lambda+\nu\in P_+}}
 a_\nu^{f_i}(q^\lambda;q)g(x)\Pi_{\lambda+\nu}
 =f_i(x)g(x)\Pi_\lambda.
\]

We show that \eqref{eq:finite-Pieri} determines $\kappa(f)$ uniquely for each $f\in R(T)^W$.
Let $D=\sum_\nu a_\nu(Y;q)T_\nu$ be the difference of two operators in $\cD_q^+$
satisfying \eqref{eq:finite-Pieri} for the same $f$. For sufficiently dominant
$\lambda$, we have $\lambda+\nu\in P_+$ for every shift in $D$.
Since $(D\Pi_\bullet)(\lambda)=0$, \eqref{eq:weight-action} and the linear independence of
the $\Pi_{\lambda+\nu}$ (\Cref{subsec:Macdonald}) give $a_\nu(q^\lambda;q)=0$
for every $\nu$. The points $q^\lambda$ for such $\lambda$ are Zariski dense
over $\C(q)$, so every $a_\nu$ vanishes identically and $D=0$.
Thus \eqref{eq:finite-Pieri} characterizes the homomorphism of
\Cref{lem:Whittaker-generators}. In particular, $\kappa(f_i)=H_i$.

If $\kappa(f)=0$, then \eqref{eq:finite-Pieri} at $\lambda=0$
gives $f(x)=0$, since $\Pi_0(x;q^{-1})=1$. {Thus $\kappa$ is injective.}
{The coefficients of $\kappa(f)$ belong to $\C[q^{\pm1}][Y_j\mid j\in I]$,
so they are regular at $q=1$.}

By \Cref{lem:B-zero,lem:D-zero,lem:C-zero} and
\Cref{thm:B-identification,thm:D-identification,thm:C-identification},
setting $Y=0$ and $T_\nu=x^\nu$ in $H_i$ gives $f_i(x)$.
Since this specialization and $\kappa$ are algebra homomorphisms,
the assertion follows from \eqref{eq:invariant-generators}.
\end{proof}

\appendix

\section{Type \texorpdfstring{$\mathrm{A}_{n-1}$}{A(n-1)}}\label{app:type-A}
We prove \Cref{prop:q-Whittaker-map} in type $\mathrm A_{n-1}$ and recover
the presentation of Maeno--Naito--Sagaki.

\subsection{\texorpdfstring{$q$-difference Toda Hamiltonians}{q-difference Toda Hamiltonians}}\label{subsec:explicit-A}
Let $G=SL_n(\C)$ with $n\ge2$ and $I=\{1,\ldots,n-1\}$.

We pass from $GL_n$ to $SL_n$ by setting $x_1\cdots x_n=1$.
Put $\mathbf1_n=(1,\ldots,1)$ and $P=\Z^n/\Z\mathbf1_n$.
Let $\eps_k$ be the $k$th coordinate vector and $\bar\eps_k$ its class
in $P$. Put ${x}_k={x}^{\bar\eps_k}$ and $T_k=T_{\bar\eps_k}$.
Since $\sum_k\bar\eps_k=0$, we have $T_1\cdots T_n=1$.
The simple roots and coroots are
$\alpha_i=\bar\eps_i-\bar\eps_{i+1}$ and
$\alpha_i^\vee=\eps_i-\eps_{i+1}$, respectively,
and
\[
 f_i=\chi_{\varpi_i},\qquad
 f_i({x})=e_i({x}_1,\ldots,{x}_n)\qquad(i\in I).
\]
In type $\mathrm{A}_{n-1}$, define the {$q$-difference Toda} Hamiltonians $H_i$
by the formula of Di Francesco--Kedem \cite[(2.12)]{DiFrancescoKedem}.
\begin{equation}\label{eq:A-Pieri}
 H_i\mathrel{\coloneqq}\sum_{\substack{J\subset\{1,\ldots,n\}\\|J|=i}}
 \left(\prod_{\substack{j\in J,\ j>1\\j-1\notin J}}(1-Y_{j-1})\right)
 T_{\sum_{j\in J}\bar\eps_j}
 \qquad(1\leq i<n).
\end{equation}

\begin{lemma}[{Di Francesco--Kedem \cite[(2.1)--(2.2), (2.10)--(2.12)]{DiFrancescoKedem}}]\label{lem:A-descent}
For $\bar\lambda\in P_+$, choose a partition
$\lambda\in\Z^n$ with $\bar\lambda=\lambda+\Z\mathbf1_n$.
Let $P_\lambda$ and $\Pi_\lambda$ be the $GL_n$ Macdonald
and $q$-Whittaker polynomials before setting $x_1\cdots x_n=1$.
Their images in the quotient by $x_1\cdots x_n-1$ are independent of the choice of $\lambda$.
Denote the image of $\Pi_\lambda$ by $\Pi_{\bar\lambda}$.
For $1\le i<n$,
{%
\begin{equation}\label{eq:A-multiplication}
 f_i(x)\Pi_{\bar\lambda}
 =\sum_{\substack{J\subset\{1,\ldots,n\},\ |J|=i\\
                  \bar\lambda+\sum_{j\in J}\bar\eps_j\in P_+}}
 \left(\prod_{\substack{j\in J,\ j>1\\j-1\notin J}}
       (1-q^{\lambda_{j-1}-\lambda_j})\right)
 \Pi_{\bar\lambda+\sum_{j\in J}\bar\eps_j}.
\end{equation}}
\end{lemma}
\begin{proof}
Put $\det({x})={x}_1\cdots {x}_n$.
The Macdonald operators $D_k$ of \cite[(2.1)]{DiFrancescoKedem} satisfy
\[
 D_k\bigl(\det({x})^cP_\lambda\bigr)
 =q^{-kc}\det({x})^cD_kP_\lambda\qquad(c\geq0).
\]
The eigenvalue of $D_k$ at $\lambda+c\mathbf1_n$ is $q^{-kc}$ times its eigenvalue at $\lambda$.
Monicity, uniqueness, and the coefficientwise limit therefore give
\[
 P_{\lambda+c\mathbf1_n}=\det({x})^cP_\lambda,
 \qquad
 \Pi_{\lambda+c\mathbf1_n}=\det({x})^c\Pi_\lambda
\]
whenever both indices are partitions. For $c<0$, apply the identities at $\lambda+c\mathbf1_n$ with shift $-c$.
Every $\bar\lambda\in P_+$ has a unique representative with $\lambda_n=0$,
which is a partition. Any other partition representing $\bar\lambda$ differs
from it by $c\mathbf1_n$, so both images are independent of the choice when $\det(x)=1$.

The $GL_n$ Pieri formula
\cite[(2.10)--(2.12)]{DiFrancescoKedem} has the coefficients in
\eqref{eq:A-multiplication}, obtained by setting
$Y_i=q^{\lambda_i-\lambda_{i+1}}$ in \eqref{eq:A-Pieri}.
The differences $\lambda_i-\lambda_{i+1}$ are unchanged under
$\lambda\mapsto\lambda+c\mathbf1_n$.
If a shift indexed by $J$ in \eqref{eq:A-Pieri}
leaves $P_+$, then $j\in J$, $j-1\notin J$, and
$\lambda_{j-1}=\lambda_j$ for some $j>1$.
Its coefficient contains $1-Y_{j-1}=0$.
This proves \eqref{eq:A-multiplication}.
\end{proof}

For $\Phi=\mathrm A_{n-1}$, the image of $P_\lambda$
in \Cref{lem:A-descent} agrees with
$P_{\bar\lambda}^{\mathfrak g}(x;q^{-1},t)$
of \Cref{subsec:Macdonald}.

\subsection{The maps and the quantum relations}\label{subsec:A-map-proof}
\begin{proposition}\label{prop:A-results}
{In type $\mathrm A_{n-1}$, the assignment $f_i\mapsto H_i$,
with $H_i$ given by \eqref{eq:A-Pieri}, defines the $q$-Whittaker map
of \Cref{prop:q-Whittaker-map}.}
With $\cP$ and $\widehat H_f$ as in \eqref{eq:def-P-symbol} and \eqref{eq:J-operator},
\Cref{thm:main,thm:presentation,thm:J-annihilation} hold for $G=SL_n(\C)$.
\end{proposition}
\begin{proof}
The operators in \eqref{eq:A-Pieri} commute
\cite[(2.10)--(2.12)]{DiFrancescoKedem} and satisfy
\eqref{eq:A-multiplication} by \Cref{lem:A-descent}.
Since the $f_i=\chi_{\varpi_i}$ freely generate $R(T)^W$
\cite[Theorem~6.1, Lemma~6.3]{SteinbergRegular}, the assignment
$f_i\mapsto H_i$ extends uniquely to an algebra homomorphism ${\kappa}$.
Each $H_i$ in \eqref{eq:A-Pieri} belongs to $\cD_q^+$ and specializes to
$e_i(T_1,\ldots,T_n)$ at $Y=0$.
This gives the specialization in \Cref{prop:q-Whittaker-map} by multiplicativity.
As in the proof of \Cref{lem:A-descent}, every shift in
\eqref{eq:A-Pieri} that leaves $P_+$ has zero coefficient.
Thus products of the $H_i$ act by the restricted sums in
\eqref{eq:weight-action}. Repeated application of \eqref{eq:A-multiplication}
gives \eqref{eq:finite-Pieri} for every $f\in R(T)^W$
and every $\lambda\in P_+$.
As in \Cref{subsec:construction-Whittaker-map}, \eqref{eq:finite-Pieri}
determines $\kappa$ uniquely. Thus $\kappa(f_i)$ is the operator $H_i$ in \eqref{eq:A-Pieri}.
Injectivity follows from \eqref{eq:finite-Pieri},
and {regularity at $q=1$ follows from $\kappa(f)\in\cD_q^+$.}

\Cref{prop:global-sections} applies to $SL_n$.
The shifts in \eqref{eq:A-Pieri} form $W\varpi_i$, and their coefficients
are $1$ at $Y=0$, as required in \Cref{lem:Borel-finite-generation}.
The proofs of \Cref{thm:main,thm:presentation,thm:J-annihilation} therefore apply without change.
\end{proof}

For an explicit formula for the polynomials in
\eqref{eq:fundamental-Borel-generators}, put $L_i=y^{-\varpi_i}$ for
$1\leq i<n$, $L_0=L_n=1$, and $c_i=1-\NovikovQ_i$. {Then}
\begin{equation}\label{eq:A-Borel-generators}
 {\mathcal R_i}(L,\NovikovQ)=
 \sum_{\substack{J\subset\{1,\ldots,n\}\\|J|=i}}
 \left(\prod_{\substack{1\leq k<n\\k\notin J,\ k+1\in J}}c_k\right)
 \prod_{k\in J}\frac{L_k}{L_{k-1}}
 \qquad(1\leq i<n).
\end{equation}
In type $\mathrm{A}_{n-1}$,
$\chi_{\varpi_i}^\vee=\chi_{\varpi_{n-i}}$, and
$\mathcal R_i(L,\NovikovQ)=\cP(\chi_{\varpi_{n-i}};y,\NovikovQ)$.
The formula for $\mathcal R_i$ follows from \eqref{eq:A-Pieri} and
\eqref{eq:def-P-symbol} by replacing each subset $J$ with
$\{1,\ldots,n\}\setminus\{n+1-j\mid j\in J\}$.
The relations ${\mathcal R_i}(L,\NovikovQ)=\chi_{\varpi_i}$ agree with
\cite[(4.1)]{BrahmaHuangIkedaKounoYamaguchi}.
\begin{proposition}[{Maeno--Naito--Sagaki \cite[Theorem~6.1]{MaenoNaitoSagaki}}]\leavevmode\label{prop:A-explicit-Borel}\par\nobreak\noindent
The substitution $L_i\mapsto[\cO_{G/B}(-\varpi_i)]$ induces an
isomorphism of $R(T)[\![\NovikovQ]\!]$-algebras
\[
 \frac{R(T)[\![\NovikovQ]\!][L_1^{\pm1},\ldots,L_{n-1}^{\pm1}]}
 {({\mathcal R_i}(L,\NovikovQ)-\chi_{\varpi_i}\mid1\leq i<n)}
 \xrightarrow{\ \sim\ }\QK_T(SL_n/B).
\]
\end{proposition}

Write $X_j$ for the variable denoted by $x_j$ in
\cite[Theorem~6.1]{MaenoNaitoSagaki}, with $n$ there replaced by $n-1$. To recover \eqref{eq:A-Borel-generators},
set $c_0=c_n=1$ and substitute $1-X_j=(c_{j-1}/c_j)(L_j/L_{j-1})$.
For $a_j=\1_{\{j\in J\}}$, the exponent of $c_j$ in the term indexed by $J$
becomes $a_j(1-a_{j+1})+a_{j+1}-a_j=a_{j+1}(1-a_j)$ for $j<n$,
as in \eqref{eq:A-Borel-generators}.
The relation of degree $n$ is $\prod_{j=1}^n(1-X_j)=1$.
Thus each $1-X_j$ is a unit, and the inverse substitution is
$L_j=c_j\prod_{k=1}^j(1-X_k)$ for $1\le j<n$.\par

\begin{example}[Type $\mathrm{A}_1$]\label{ex:A1}
Put $\NovikovQ=\NovikovQ_1$ and $f=f_1$. Here $\iota=\mathrm{id}$, and we have
\[
 H_1=T_{\varpi_1}+(1-Y_1)T_{-\varpi_1},\qquad
 f=x^{\varpi_1}+x^{-\varpi_1}.
\]
Thus \eqref{eq:def-P-symbol} gives
\[
 \cP(f;y,\NovikovQ)
 =(1-\NovikovQ)y^{\varpi_1}
 +y^{-\varpi_1}.
\]
With $p=[\cO_{G/B}(-\varpi_1)]$, one has
${\mathscr L}(\varpi_1)=p^{\star(-1)}$, and the relation becomes
\[
 p\star p-(x^{\varpi_1}+x^{-\varpi_1})p+(1-\NovikovQ)=0,
\]
or equivalently
\[
 (1-x^{\varpi_1}p)\star(1-x^{-\varpi_1}p)=\NovikovQ.
\]

For the $\cJ$-function, let $U$ act by $UF(\NovikovQ)=F(q\NovikovQ)$
and let $p$ act by the classical product. Equation~\eqref{eq:J-operator} becomes
\[
 \widehat H_f=(1-q^{-1}\NovikovQ)p^{-1}U^{-1}+pU.
\]
Multiplying $(\widehat H_f-f)\cJ=0$ on the left by $pU$ gives
\[
 (1-x^{\varpi_1}pU)(1-x^{-\varpi_1}pU)\cJ(\NovikovQ,q)=\NovikovQ\cJ(\NovikovQ,q).
\]
Comparing coefficients of $\NovikovQ^d$ and using $\cJ(0,q)=[\cO_{G/B}]$, we obtain
\[
 \cJ(\NovikovQ,q)=\sum_{d\geq0}
 \frac{\NovikovQ^d}{\displaystyle\prod_{k=1}^d
 (1-x^{\varpi_1}pq^k)(1-x^{-\varpi_1}pq^k)}.
\]
\end{example}

\section{{Matrices for the commutator calculations}}
\label{app:commutator-matrices}
We give the matrices used in the proofs of
\Cref{lem:B-nonspin,lem:B-spin,lem:D-nonspin,lem:D-spin,lem:C-commute}.
{For the non-spin nodes, write
\[
 X_{i,i+1}(u)=(1-q)\bigl(a_{\xi,\xi'}\bigr)_{\xi,\xi'},
\]
where $\xi$ and $\xi'$ index the rows and columns, respectively.}

\subsection{\texorpdfstring{Non-spin nodes in types $\mathrm B_n$ and $\mathrm D_n$}{Non-spin nodes in types B(n) and D(n)}}\label{app:B-nonspin}
The matrices $X_{i,i+1}(u)$ in the proofs of \Cref{lem:B-nonspin,lem:D-nonspin}
are the same, with $1\le i\le n-2$ in type $\mathrm B_n$ and $1\le i\le n-3$ in type $\mathrm D_n$.
{The commutation relations are
\[
\begin{aligned}
 T_iY_i&=qY_iT_i, & T_iY_{i+1}&=Y_{i+1}T_i,\\
 T_{i+1}Y_i&=q^{-1}Y_iT_{i+1}, & T_{i+1}Y_{i+1}&=qY_{i+1}T_{i+1}.
\end{aligned}
\]
Order the rows and columns by $(0,+,-,\pairlabel)$.
We have $a_{+,-}=0$. The remaining coefficients are
{\begin{align*}
 a_{0,0}&=\Bigl(u(Y_{i+1}-Y_i)+qu^2Y_{i+1}(1-Y_i)T_{i+1}-u^2Y_i(1-Y_{i+1})T_{i+1}^{-1}\Bigr),\\
 a_{0,+}&=\Bigl((1+u^2)Y_{i+1}(1-Y_i)T_{i+1}\\*
 &\quad{}+u(1-Y_{i+1})((1+q^{-1})Y_{i+1}-(1+Y_{i+1})Y_i)\\*
 &\quad{}-u^2Y_i(1-Y_{i+1})(1-q^{-1}Y_{i+1})T_{i+1}^{-1}\Bigr),\\
 a_{0,-}&=- Y_i(u+u^2T_{i+1}^{-1}),\\
 a_{0,\pairlabel}&=\Bigl(Y_{i+1}(1-Y_i)T_{i+1}+u(Y_{i+1}-Y_i)-u^2Y_i(1-Y_{i+1})T_{i+1}^{-1}\Bigr),\\[1mm]
 a_{+,0}&= u^2Y_{i+1}(1+quT_{i+1})T_i,\\
 a_{+,+}&= uY_{i+1}\Bigl((1+u^2)T_{i+1}+u(1+q^{-1})(1-Y_{i+1})\Bigr)T_i,\\
 a_{+,\pairlabel}&= uY_{i+1}(T_{i+1}+u)T_i,\\[1mm]
 a_{-,0}&= u\Bigl(qu^2Y_{i+1}(1-Y_i)(1-q^{-1}Y_i)T_{i+1}\\*
 &\quad{}+u(1-Y_i)((1+Y_i)Y_{i+1}-(1+q^{-1})Y_i)\\*
 &\quad{}-(1+u^2)Y_i(1-Y_{i+1})T_{i+1}^{-1}\Bigr)T_i^{-1},\\
 a_{-,+}&= u\Bigl((1+u^2)Y_{i+1}(1-Y_i)(1-q^{-1}Y_i)T_{i+1}\\*
 &\quad{}+u(1+q^{-1})(1-Y_i)(1-Y_{i+1})(Y_{i+1}-Y_i)\\*
 &\quad{}-(1+u^2)Y_i(1-Y_{i+1})(1-q^{-1}Y_{i+1})T_{i+1}^{-1}\Bigr)T_i^{-1},\\
 a_{-,-}&=- uY_i\Bigl(u(1+q^{-1})(1-Y_i)+(1+u^2)T_{i+1}^{-1}\Bigr)T_i^{-1},\\
 a_{-,\pairlabel}&= u\Bigl(Y_{i+1}(1-Y_i)(1-q^{-1}Y_i)T_{i+1}\\*
 &\quad{}+u(1-Y_i)((1+Y_i)Y_{i+1}-(1+q^{-1})Y_i)\\*
 &\quad{}-(1+u^2)Y_i(1-Y_{i+1})T_{i+1}^{-1}\Bigr)T_i^{-1},\\[1mm]
 a_{\pairlabel,0}&= u^2\Bigl(qu^2Y_{i+1}(1-Y_i)T_{i+1}+u(Y_{i+1}-Y_i)-qY_i(1-Y_{i+1})T_{i+1}^{-1}\Bigr),\\
 a_{\pairlabel,+}&= u^2\Bigl((1+u^2)Y_{i+1}(1-Y_i)T_{i+1}\\*
 &\quad{}+u(1-Y_{i+1})((1+q^{-1})Y_{i+1}-(1+Y_{i+1})Y_i)\\*
 &\quad{}-qY_i(1-Y_{i+1})(1-q^{-1}Y_{i+1})T_{i+1}^{-1}\Bigr),\\
 a_{\pairlabel,-}&=- u^2Y_i(u+qT_{i+1}^{-1}),\\
 a_{\pairlabel,\pairlabel}&= u^2\Bigl(Y_{i+1}(1-Y_i)T_{i+1}+u(Y_{i+1}-Y_i)-qY_i(1-Y_{i+1})T_{i+1}^{-1}\Bigr).
\end{align*}}}

\subsection{\texorpdfstring{The spin node in type $\mathrm B_n$}{The spin node in type B(n)}}\label{app:B-spin}
{For $1\leq i\leq n-2$, set}
\begin{equation}\label{eq:B-Xspin}
{ X_{i,i+1}^{\spn}=(1-q)\begin{pmatrix}
 Y_{i+1}T_i^{1/2}T_{i+1}^{1/2}&0\\[1mm]
 Y_{i+1}(1-Y_i)T_i^{-1/2}T_{i+1}^{1/2}-Y_i(1-Y_{i+1})T_i^{-1/2}T_{i+1}^{-1/2}
 &-Y_iT_i^{-1/2}T_{i+1}^{-1/2}
 \end{pmatrix}.}
\end{equation}

\subsection{\texorpdfstring{The half-spin nodes in type $\mathrm D_n$}{The half-spin nodes in type D(n)}}\label{app:D-spin}
{For $1\leq i\leq n-3$ and $\varepsilon=\pm1$, set}
\begin{equation}\label{eq:D-Xspin}
{ X_{i,i+1}^{\spn,\varepsilon}=(1-q)\begin{pmatrix}
 \varepsilon Y_{i+1}T_i^{1/2}T_{i+1}^{1/2}&0\\[1mm]
 Y_{i+1}(1-Y_i)T_i^{-1/2}T_{i+1}^{1/2}
 {}-\varepsilon Y_i(1-Y_{i+1})T_i^{-1/2}T_{i+1}^{-1/2}
 &-\varepsilon Y_iT_i^{-1/2}T_{i+1}^{-1/2}
 \end{pmatrix}.}
\end{equation}

\subsection{{Type \texorpdfstring{$\mathrm{C}_n$}{C(n)}}}\label{app:C}
\leavevmode Order the rows and columns by $(0,+,-,\pairlabel,0^*)$.
For $1\le i\le n-2$, the upper left $4\times4$ block of $X_{i,i+1}(u)$
is the matrix in \S\ref{app:B-nonspin}. The four additional nonzero coefficients are
\begin{align*}
 a_{0,0^*}&=-qu^2Y_{i+1}(1-Y_i)T_{i+1},\\
 a_{+,0^*}&=-qu^3Y_{i+1}T_iT_{i+1},\\
 a_{-,0^*}&=-qu^3Y_{i+1}(1-Y_i)(1-q^{-1}Y_i)T_i^{-1}T_{i+1},\\
 a_{\pairlabel,0^*}&=-qu^4Y_{i+1}(1-Y_i)T_{i+1}.
\end{align*}
The row indexed by $0^*$ is zero.

\section{Expanded formulas in types \texorpdfstring{$\mathrm{B}_n$, $\mathrm{C}_n$, and $\mathrm{D}_n$}{B(n), C(n), and D(n)}}\label{app:expanded}
We expand the formulas of
\Cref{thm:B-identification,thm:D-identification,thm:C-identification}
as finite sums over shifts. 

\subsection{\texorpdfstring{Non-spin nodes}{Non-spin nodes}}
We place all coefficients before the shifts $T_\nu$ as in
\Cref{subsec:difference-operators}.

Let $\mathrm{X}_n$ denote one of the types
$\mathrm{B}_n$, $\mathrm{C}_n$, or $\mathrm{D}_n$, with $n\geq2$ in types
$\mathrm{B}_n$ and $\mathrm{C}_n$, and $n\geq4$ in type $\mathrm{D}_n$. Put
\[
 \Xi_0=\{0,+,-,\pairlabel\},\qquad
 \Xi_{\mathrm{B}_n}=\Xi_{\mathrm{D}_n}=\Xi_0,\qquad \Xi_{\mathrm{C}_n}=\Xi_0\cup\{0^*\},
\]
and set
\[
 \begin{gathered}
 |0|=|0^*|=0,\quad |+|=|-|=1,\quad |\pairlabel|=2,\\
 \chi(+)=1,\quad\chi(-)=-1,\quad
 \chi(0)=\chi(\pairlabel)=\chi(0^*)=0.
 \end{gathered}
\]
For $\xi=(\xi_1,\ldots,\xi_n)\in\Xi_{{\mathrm{X}_n}}^{n}$ and
$b\in\{-1,0,1\}$, write
\[
 D(\xi)=\sum_{k=1}^{n-1}|\xi_k|,\qquad
 \nu_{\xi,b}^{{\mathrm{X}_n}}
 =\sum_{k=1}^{n-1}\chi(\xi_k)\eps_k+b\eps_n.
\]
Write $H_i^{\mathrm X_n}$ for $H_i$ in type $\mathrm X_n$.
With the coefficients in \eqref{eq:expanded-cB}--\eqref{eq:expanded-E}, we have
\begin{equation}\label{eq:expanded-nonspin}
 H_i^{{\mathrm{X}_n}}=
 \sum_{\substack{\xi\in\Xi_{{\mathrm{X}_n}}^{n}\\\xi_1\in\Xi_0}}
 \sum_{b=-1}^{1}
 \left(\prod_{k=1}^{n-1}c^{{\mathrm{X}_n}}_{\xi_k,\xi_{k+1}}(k)\right)
 E^{{\mathrm{X}_n}}_{\xi_n,\,i-D(\xi),\,b}(Y_n)
 T_{\nu_{\xi,b}^{{\mathrm{X}_n}}},
\end{equation}
for $1\leq i<n$ in type $\mathrm{B}_n$, $1\leq i\leq n$ in type $\mathrm{C}_n$,
and $1\leq i\leq n-2$ in type $\mathrm{D}_n$.

In types $\mathrm B_n$ and $\mathrm C_n$, $c^{\mathrm X_n}_{\xi,\xi'}(k)$ is the
$(\xi,\xi')$-entry of \eqref{eq:expanded-cB} and \eqref{eq:expanded-cC}, respectively.
For type $\mathrm D_n$, use \eqref{eq:expanded-cB} for $k\leq n-2$
and \eqref{eq:expanded-cD} for $k=n-1$.
\begin{equation}\label{eq:expanded-cB}
\begin{array}{c|cccc}
 c^{\mathrm{B}_n}_{\xi,\xi'}(k)&0&+&-&\pairlabel\\ \hline
 0&1&1-{Y_k}&1&1-{Y_k}\\
 +&1&1&1&1\\
 -&1-{Y_k}&(1-{Y_k})(1-q^{-1}{Y_k})&1&1-{Y_k}\\
 \pairlabel&1-q{Y_k}&1-{Y_k}&1&1
\end{array}
\end{equation}
\begin{equation}\label{eq:expanded-cC}
\begin{array}{c|ccccc}
 c^{\mathrm{C}_n}_{\xi,\xi'}(k)&0&+&-&\pairlabel&0^*\\ \hline
 0&1&1-{Y_k}&1&1-{Y_k}&0\\
 +&1&1&1&1&0\\
 -&1-{Y_k}&(1-{Y_k})(1-q^{-1}{Y_k})&1&1-{Y_k}&0\\
 \pairlabel&1-q{Y_k}&1-{Y_k}&1&1&q{Y_k}\\
 0^*&0&0&0&0&{Y_k}
\end{array}
\end{equation}
\begin{equation}\label{eq:expanded-cD}
\text{\small$\setlength{\arraycolsep}{2.8pt}\medmuskip=1mu
\begin{array}{@{}c|cccc@{}}
 c^{\mathrm{D}_n}_{\xi,\xi'}(n-1)&0&+&-&\pairlabel\\ \hline
 0&1&1-Y_{n-1}&1-Y_n&1-Y_{n-1}-Y_n\\
 +&1&1&1&1\\
 -&(1-Y_{n-1})(1-Y_n)&(1-Y_{n-1})(1-q^{-1}Y_{n-1})&(1-Y_n)(1-q^{-1}Y_n)&(1-Y_{n-1})(1-Y_n)\\
 \pairlabel&1-q(Y_{n-1}+Y_n)&1-Y_{n-1}&1-Y_n&1
\end{array}$}
\end{equation}
{Table \eqref{eq:expanded-E} gives $E^{{\mathrm{X}_n}}_{\xi,d,b}(Y_n)$.} All unlisted
coefficients are zero.
\begin{equation}\label{eq:expanded-E}
\renewcommand{\arraystretch}{1.12}
\begin{array}{c|rr|ccc}
 \xi&d&b&{\mathrm B_n}&{\mathrm C_n}&{\mathrm D_n}\\ \hline
 0&0&0&1&1&1\\
 0&1&0&-Y_n&0&0\\ \hline
 +&1&1&1&1&1\\ \hline
 -&1&-1&(1-{Y_n})(1-q^{-1}{Y_n})&1-{Y_n}&1\\ \hline
 \pairlabel&1&0&-qY_n&0&0\\
 \pairlabel&2&0&1&1&1\\ \hline
 0^*&0&0&0&Y_n&0
\end{array}
\end{equation}

To obtain \eqref{eq:expanded-nonspin}, expand the product in
\eqref{eq:B-G}, \eqref{eq:C-G}, or \eqref{eq:D-G} over
$\xi_1,\ldots,\xi_n$. The row ${\bra{\mathrm L}}$ restricts $\xi_1$ to $\Xi_0$.
The factor at position $k\leq n-1$ contributes
$c^{{\mathrm{X}_n}}_{\xi_k,\xi_{k+1}}(k)u^{|\xi_k|}
T_k^{\chi(\xi_k)}$, and the $\xi_n$-entry of $\ket{\mathrm R(u)}$ is
\[
 \sum_{d,b}E^{{\mathrm{X}_n}}_{\xi_n,d,b}(Y_n)
 u^dT_n^b.
\]
Every shift commutes with the coefficient factors to its right.
In particular, $T_{n-1}$ commutes with $Y_n$ in types $\mathrm B_n$
and $\mathrm C_n$, while the type $\mathrm D_n$ right boundary vector is independent of $Y_n$.
The total degree in $u$ is $D(\xi)+d$, and the total shift is
$\nu_{\xi,b}^{{\mathrm{X}_n}}$. Taking the coefficient of $u^i$ gives
\eqref{eq:expanded-nonspin}.

\subsection{\texorpdfstring{Spin and half-spin nodes}{Spin and half-spin nodes}}
For $\sigma\in\{\pm1\}^n$, put
$\lambda_\sigma=\frac12\sum_{k=1}^n\sigma_k\eps_k$.
In type $\mathrm{B}_n^{(1)}$,
\begin{equation}\label{eq:expanded-B-spin}
 H_n^{\mathrm{B}_n}=\sum_{\sigma\in\{\pm1\}^n}
 \left(\prod_{i=1}^{n-1}
 (1-Y_i)^{\1_{\{\sigma_i=-1,\sigma_{i+1}=1\}}}\right)
 (1-Y_n)^{\1_{\{\sigma_n=-1\}}}T_{\lambda_\sigma}.
\end{equation}
In type $\mathrm D_n^{(1)}$, let $b_\sigma^{\mathrm D_n}(Y)$ be the coefficient
$b_\sigma(Y)$ in \eqref{eq:D-spin-coeff}.
Then
\begin{equation}\label{eq:expanded-D-spin}
 H_{n-1}^{\mathrm{D}_n}=
 \sum_{\substack{\sigma\in\{\pm1\}^n\\\prod_k\sigma_k=-1}}
 b_\sigma^{\mathrm{D}_n}(Y)T_{\lambda_\sigma},\qquad
 H_n^{\mathrm{D}_n}=
 \sum_{\substack{\sigma\in\{\pm1\}^n\\\prod_k\sigma_k=1}}
 b_\sigma^{\mathrm{D}_n}(Y)T_{\lambda_\sigma}.
\end{equation}

\section{Defining relations in line bundle variables}
\label{app:Borel-generators}
To compute the polynomials $\mathcal R_i$ in \eqref{eq:main-presentation},
we use \Cref{lem:Borel-dual-coefficients} at the non-spin nodes
and sums over signs at the spin nodes.
\Cref{app:low-rank-borel} gives the relations for $\mathrm B_2,\mathrm B_3,\mathrm D_4$.

\subsection{Non-spin nodes}
\begin{lemma}\label{lem:Borel-dual-coefficients}
{For $f\in R(T)^W$, we have}
\begin{equation}\label{eq:alternative-P-symbol}
 \cP(f;y,\NovikovQ)=\sum_{\lambda\in P}a_\lambda^{f^\vee}(\NovikovQ^\iota;1)
 \prod_i(1-\NovikovQ^{\iota\alpha_i^\vee})^{\langle\alpha_i^\vee,\lambda\rangle}
 y^{\iota\lambda}.
\end{equation}
\end{lemma}
\begin{proof}
Fix $\lambda\in P$.
For $\mu,\mu+\lambda\in P_+$, \eqref{eq:coefficient-transpose}
in the proof of \Cref{lem:normalized-Pieri} gives
\[
 a_{-\lambda}^f(q^{\mu+\lambda};q)
 =a_\lambda^{f^\vee}(q^\mu;q)\frac{d_{\mu+\lambda}(q)}{d_\mu(q)}.
\]
The points $q^\mu$ for such $\mu$ are Zariski dense over $\C(q)$.
Expanding the ratio by \eqref{eq:d-lambda} therefore gives the identity
\[
 a_{-\lambda}^f(q^\lambda Y;q)
 =a_\lambda^{f^\vee}(Y;q)
 \frac{\displaystyle\prod_{\substack{i\in I,\,k\in\Z\\
                   0<k\le\langle\alpha_i^\vee,\lambda\rangle}}(1-q^kY_i)}
      {\displaystyle\prod_{\substack{i\in I,\,k\in\Z\\
                   \langle\alpha_i^\vee,\lambda\rangle<k\le 0}}(1-q^kY_i)}.
\]
Setting $q=1$ with $Y$ fixed gives
\[
 a_{-\lambda}^f(Y;1)
 =a_\lambda^{f^\vee}(Y;1)\prod_i(1-Y_i)^{\langle\alpha_i^\vee,\lambda\rangle}
 \qquad\text{in }\C[Y_i,(1-Y_i)^{-1}\mid i\in I].
\]
Set $Y=\NovikovQ^\iota$ and compare the coefficient of $y^{\iota\lambda}$
in \eqref{eq:def-P-symbol} to obtain \eqref{eq:alternative-P-symbol}.
\end{proof}

Let $\mathrm{X}_n$ denote one of the types
$\mathrm{B}_n$, $\mathrm{C}_n$, or $\mathrm{D}_n$.
Recall from \Cref{subsec:Borel-presentation} that
\begin{equation}\label{eq:Borel-line-variables}
 L_i=y^{-\varpi_i},\qquad
 \chi_i=\chi_{\varpi_i}\qquad(1\leq i\leq n).
\end{equation}
The matrices below have entries in
$\C[L_i^{\pm1},\NovikovQ_i,(1-\NovikovQ_i)^{-1}\mid i\in I][u]$. 
The polynomials $\mathcal R_i$ belong to
$\C[L_1^{\pm1},\ldots,L_n^{\pm1}][\NovikovQ]$ by \Cref{def:specialized-map}.

{Put $L_0=1$ and $\NovikovQ_0=0$.} For $1\leq k<n$ in type $\mathrm{B}_n$,
$1\leq k\leq n$ in type $\mathrm{C}_n$, and $1\leq k\leq n-2$
in type $\mathrm{D}_n$, set
\begin{equation}\label{eq:Borel-coordinate-monomials}
 \ell_k=\frac{(1-\NovikovQ_k)L_{k-1}}{(1-\NovikovQ_{k-1})L_k}.
\end{equation}
In type $\mathrm{B}_n$, also set
\[
 \ell_n=\frac{(1-\NovikovQ_n)^2L_{n-1}}{(1-\NovikovQ_{n-1})L_n^2}.
\]
In type $\mathrm{D}_n$, also set
\[
 \ell_{n-1}=\frac{(1-\NovikovQ_{n-1})(1-\NovikovQ_n)L_{n-2}}{(1-\NovikovQ_{n-2})L_{n-1}L_n},
 \qquad \ell_n=\frac{(1-\NovikovQ_n)L_{n-1}}{(1-\NovikovQ_{n-1})L_n}.
\]
For $1\le k<n$, define $M_k^{\mathrm B_n}(u)$ and $M_k^{\mathrm C_n}(u)$
by \eqref{eq:Borel-B-matrix} and \eqref{eq:Borel-C-matrix}, respectively.
Set $M_k^{\mathrm D_n}(u)=M_k^{\mathrm B_n}(u)$ for $k\leq n-2$.
\begin{align}
 M_k^{{\mathrm{B}_n}}(u)
 &=\operatorname{diag}(1,u\ell_k,u\ell_k^{-1},u^2)
 \begin{pmatrix}
 1&1-\NovikovQ_k&1&1-\NovikovQ_k\\
 1&1&1&1\\
 1-\NovikovQ_k&(1-\NovikovQ_k)^2&1&1-\NovikovQ_k\\
 1-\NovikovQ_k&1-\NovikovQ_k&1&1
 \end{pmatrix},\label{eq:Borel-B-matrix}\\
 M_k^{{\mathrm{C}_n}}(u)
 &=\operatorname{diag}(1,u\ell_k,u\ell_k^{-1},u^2,1)
 \begin{pmatrix}
 1&1-\NovikovQ_k&1&1-\NovikovQ_k&0\\
 1&1&1&1&0\\
 1-\NovikovQ_k&(1-\NovikovQ_k)^2&1&1-\NovikovQ_k&0\\
 1-\NovikovQ_k&1-\NovikovQ_k&1&1&\NovikovQ_k\\
 0&0&0&0&\NovikovQ_k
 \end{pmatrix},\label{eq:Borel-C-matrix}\\
 M_{n-1}^{{\mathrm{D}_n}}(u)
 &=\operatorname{diag}(1,u\ell_{n-1},u\ell_{n-1}^{-1},u^2)\label{eq:Borel-D-matrix}\\*
 &\quad{}\times\begin{pmatrix}
 1&1-\NovikovQ_{n-1}&1-\NovikovQ_n&1-\NovikovQ_{n-1}-\NovikovQ_n\\
 1&1&1&1\\
 (1-\NovikovQ_{n-1})(1-\NovikovQ_n)&(1-\NovikovQ_{n-1})^2&(1-\NovikovQ_n)^2&(1-\NovikovQ_{n-1})(1-\NovikovQ_n)\\
 1-\NovikovQ_{n-1}-\NovikovQ_n&1-\NovikovQ_{n-1}&1-\NovikovQ_n&1
 \end{pmatrix}.\notag
\end{align}
{The right boundary vectors are}
\begin{align}
 \ket{\mathrm R_{\mathrm B_n}(u)}&=
 \begin{pmatrix}
 1-u\NovikovQ_n\\
 u\ell_n\\
 u(1-\NovikovQ_n)^2\ell_n^{-1}\\
 u^2-u\NovikovQ_n
 \end{pmatrix},\label{eq:Borel-B-column}\\[2mm]
 \ket{\mathrm R_{\mathrm C_n}(u)}&=
 \begin{pmatrix}
 1\\
 u\ell_n\\
 u(1-\NovikovQ_n)\ell_n^{-1}\\
 u^2\\
 \NovikovQ_n
 \end{pmatrix},\label{eq:Borel-C-column}\\[2mm]
 \ket{\mathrm R_{\mathrm D_n}(u)}&=
 \begin{pmatrix}
 1\\
 u\ell_n\\
 u\ell_n^{-1}\\
 u^2
 \end{pmatrix}.\label{eq:Borel-D-column}
\end{align}
With ${\bra{\mathrm L_{\mathrm{B}_n}}}={\bra{\mathrm L_{\mathrm{D}_n}}}=(1,1,1,1)$
and ${\bra{\mathrm L_{\mathrm{C}_n}}}=(1,1,1,1,0)$, define
\begin{equation}\label{eq:Borel-generating-polynomial}
 \mathcal F_{{\mathrm{X}_n}}(u)=
 {\bra{\mathrm L_{\mathrm{X}_n}}} M_1^{{\mathrm{X}_n}}(u)\cdots M_{n-1}^{{\mathrm{X}_n}}(u){\ket{\mathrm R_{\mathrm{X}_n}(u)}},
 \qquad F_i(L,\NovikovQ)=[u^i]\mathcal F_{{\mathrm{X}_n}}(u).
\end{equation}
Here $i$ ranges over the non-spin nodes.
The factors in \eqref{eq:Borel-generating-polynomial} are obtained from
\eqref{eq:B-G}, \eqref{eq:C-G} and \eqref{eq:D-G} by setting $q=1$,
$Y_j=\NovikovQ_j$ and $T_j=\ell_j$.
Indeed, $\ell_k=y^{\eps_k}\prod_j(1-\NovikovQ_j)^{\langle\alpha_j^\vee,\eps_k\rangle}$.
In odd type $\mathrm D_n$, the involution $\iota$ in \eqref{eq:alternative-P-symbol}
exchanges $\NovikovQ_{n-1}$ and $\NovikovQ_n$ and inverts $\ell_n$. This interchanges the $+$ and $-$
columns of \eqref{eq:Borel-D-matrix} and the corresponding rows of
\eqref{eq:Borel-D-column}, leaving their product unchanged.
Since $f_i^\vee=f_i$ at a non-spin node,
\Cref{lem:Borel-dual-coefficients} gives $F_i(L,\NovikovQ)=\cP(f_i;y,\NovikovQ)$.
Set $F_0=1$ and $F_i=0$
for $i<0$. By \eqref{eq:fundamental-Borel-generators}
and the character identities in \Cref{subsec:invariant-generators}, we obtain
\begin{equation}\label{eq:Borel-nonspin-generators}
 \begin{array}{c|c|c}
 {\mathrm{X}_n}&{\mathcal R_i}(L,\NovikovQ)&\text{range}\\\hline
 \mathrm{B}_n&F_i+F_{i-1}&1\leq i<n\\
 \mathrm{C}_n&F_i-F_{i-2}&1\leq i\leq n\\
 \mathrm{D}_n&F_i&1\leq i\leq n-2.
 \end{array}
\end{equation}

\subsection{Spin nodes}
For $\sigma=(\sigma_1,\ldots,\sigma_n)\in\{\pm1\}^n$, put
\begin{align*}
 m_\sigma^{\mathrm B}(L)
 &=L_n^{\sigma_n}\prod_{i=1}^{n-1}
      L_i^{(\sigma_i-\sigma_{i+1})/2},\\
 m_\sigma^{\mathrm D}(L)
 &=\left(\prod_{i=1}^{n-2}L_i^{(\sigma_i-\sigma_{i+1})/2}\right)
      L_{n-1}^{(\sigma_{n-1}-\sigma_n)/2}
      L_n^{(\sigma_{n-1}+\sigma_n)/2},\\
 b_\sigma^{\mathrm B}(\NovikovQ)
 &=\left(\prod_{i=1}^{n-1}
      (1-\NovikovQ_i)^{\1_{\{\sigma_i=-1,\ \sigma_{i+1}=1\}}}\right)
      (1-\NovikovQ_n)^{\1_{\{\sigma_n=-1\}}},\\
 b_\sigma^{\mathrm D}(\NovikovQ)
 &=\left(\prod_{i=1}^{n-2}
      (1-\NovikovQ_i)^{\1_{\{\sigma_i=-1,\ \sigma_{i+1}=1\}}}\right)
      (1-\NovikovQ_{n-1})^{\1_{\{\sigma_{n-1}=-1,\ \sigma_n=1\}}}
      (1-\NovikovQ_n)^{\1_{\{\sigma_{n-1}=-1,\ \sigma_n=-1\}}}.
\end{align*}
For $\lambda_\sigma=\frac12\sum_{k=1}^n\sigma_k\eps_k$, the exponent
of $L_j$ in either monomial is $\langle\alpha_j^\vee,\lambda_\sigma\rangle$.
In type $\mathrm{B}_n$, we have
\begin{equation}\label{eq:Borel-B-spin-generator}
 {\mathcal R_n}(L,\NovikovQ)=\sum_{\sigma\in\{\pm1\}^n}
 b_\sigma^{\mathrm B}(\NovikovQ)m_\sigma^{\mathrm B}(L).
\end{equation}
In type $\mathrm{D}_n$, we have
\begin{equation}\label{eq:Borel-D-spin-generators}
 {\mathcal R_{n-1}}(L,\NovikovQ)=\sum_{\substack{\sigma\in\{\pm1\}^n\\\prod_k\sigma_k=-1}}
 b_\sigma^{\mathrm D}(\NovikovQ)m_\sigma^{\mathrm D}(L),\qquad
 {\mathcal R_n}(L,\NovikovQ)=\sum_{\substack{\sigma\in\{\pm1\}^n\\\prod_k\sigma_k=1}}
 b_\sigma^{\mathrm D}(\NovikovQ)m_\sigma^{\mathrm D}(L).
\end{equation}

Apply \eqref{eq:def-P-symbol} to $f=\chi_i^\vee=\chi_{\iota(i)}$,
using \eqref{eq:expanded-B-spin} and \eqref{eq:expanded-D-spin}.
In type $\mathrm D_n$ with $n$ odd, $\iota$ changes the sign of $\eps_n$ alone.
Replacing $\sigma_n$ by $-\sigma_n$ in the sum reverses the parity
and interchanges the conditions at $n-1$ and $n$, cancelling the interchange
of $\NovikovQ_{n-1}$ and $\NovikovQ_n$ in \eqref{eq:def-P-symbol}.
This gives \eqref{eq:Borel-B-spin-generator} and \eqref{eq:Borel-D-spin-generators}.

If $\varpi_i$ is minuscule, the polynomial ${\mathcal R_i}$ has the form
\begin{equation}\label{eq:Borel-minuscule-comparison}
 {\mathcal R_i}(L,\NovikovQ)=\sum_{\mu\in W\varpi_i}
 \left(\prod_{\substack{k\in I\\\langle\alpha_k^\vee,\mu\rangle=-1}}(1-\NovikovQ_k)\right)
 \prod_{k\in I}L_k^{\langle\alpha_k^\vee,\mu\rangle}.
\end{equation}
Thus ${\mathcal R_i}=\chi_i$ is the relation of
\cite[Theorem~1.1, \S4]{BrahmaHuangIkedaKounoYamaguchi}. The indices are $i=n$ in type $\mathrm{B}_n$,
$i=1$ in type $\mathrm{C}_n$, and $i=1,n-1,n$ in type $\mathrm{D}_n$.

\subsection{Examples in small ranks}\label{app:low-rank-borel}
We give the polynomials $\mathcal R_i$ explicitly in types
$\mathrm{B}_2$, $\mathrm{B}_3$, and $\mathrm{D}_4$, with the notation of
\eqref{eq:Borel-line-variables}.

\subsubsection{{Type \texorpdfstring{$\mathrm{B}_2$}{B2}}}
The fundamental weights are
\[
 \varpi_1=\eps_1,\qquad
 \varpi_2=\tfrac12(\eps_1+\eps_2),
\]
and the {fundamental characters} are
\begin{align*}
 \chi_1&=1+x^{\eps_1}+x^{-\eps_1}+x^{\eps_2}+x^{-\eps_2},\\
 \chi_2&=x^{\varpi_2}+x^{\varpi_1-\varpi_2}
       +x^{-\varpi_1+\varpi_2}+x^{-\varpi_2}.
\end{align*}
The polynomials are
\begin{align}
 {\mathcal R_1}(L,\NovikovQ)&={1+L_1}+(1-\NovikovQ_1)\frac{L_2^2}{L_1}
       +\frac{1-\NovikovQ_1}{L_1}+(1-\NovikovQ_2)^2\frac{L_1}{L_2^2}
       +\NovikovQ_1\NovikovQ_2-2\NovikovQ_2,
 \label{eq:B2-borel-F1}\\
 {\mathcal R_2}(L,\NovikovQ)&=L_2+(1-\NovikovQ_2)\frac{L_1}{L_2}
       +(1-\NovikovQ_1)\frac{L_2}{L_1}+\frac{1-\NovikovQ_2}{L_2}.
 \label{eq:B2-borel-F2}
\end{align}

\subsubsection{{Type \texorpdfstring{$\mathrm{B}_3$}{B3}}}
The fundamental weights are
\[
 \varpi_1=\eps_1,\qquad \varpi_2=\eps_1+\eps_2,\qquad
 \varpi_3=\tfrac12(\eps_1+\eps_2+\eps_3).
\]
The characters are
\begin{align*}
 \chi_1&=1+\sum_{k=1}^3(x^{\eps_k}+x^{-\eps_k}),\\
 \chi_2&=\chi_1+2+\sum_{1\leq k<\ell\leq3}
 (x^{\eps_k}+x^{-\eps_k})(x^{\eps_\ell}+x^{-\eps_\ell}),\\
 \chi_3&=\sum_{\sigma\in\{\pm1\}^3}
 x^{\frac12\sum_{k=1}^3\sigma_k\eps_k}.
\end{align*}
The polynomials are
\begin{equation}\label{eq:B3-borel-F1}
\begin{aligned}
 {\mathcal R_1}(L,\NovikovQ)={}&1+L_1+(1-\NovikovQ_1)\frac{L_2}{L_1}+(1-\NovikovQ_2)\frac{L_3^2}{L_2}\\
 &+\frac{1-\NovikovQ_1}{L_1}+(1-\NovikovQ_2)\frac{L_1}{L_2}
 +(1-\NovikovQ_3)^2\frac{L_2}{L_3^2}+\NovikovQ_2\NovikovQ_3-2\NovikovQ_3,
\end{aligned}
\end{equation}
\begin{equation}\label{eq:B3-borel-F2}
\begin{aligned}
 {\mathcal R_2}(L,\NovikovQ)={}&L_2+(1-\NovikovQ_1)^2\frac{L_2}{L_1^2}
       +(1-\NovikovQ_2)\frac{L_1^2+1}{L_2}\\
 &+\frac{L_3^2}{L_2}
   \left(1-\NovikovQ_2+(1-\NovikovQ_2)L_1+\frac{(1-\NovikovQ_1)(1-\NovikovQ_2)}{L_1}
         +(1-\NovikovQ_1)\frac{L_2}{L_1}+(1-\NovikovQ_2)^2\frac{L_1}{L_2}\right)\\
 &+(1-\NovikovQ_3)^2\frac{L_2}{L_3^2}
   \left(1+L_1+\frac{1-\NovikovQ_1}{L_1}
         +(1-\NovikovQ_1)\frac{L_2}{L_1}+\frac{L_1}{L_2}\right)\\
 &+\bigl(1+\NovikovQ_3(\NovikovQ_2-2)\bigr)\left(L_1+\frac{1-\NovikovQ_1}{L_1}\right)\\
 &+(1-2\NovikovQ_3)\left((1-\NovikovQ_1)\frac{L_2}{L_1}+(1-\NovikovQ_2)\frac{L_1}{L_2}\right)\\
 &+3-2(\NovikovQ_1+\NovikovQ_2+\NovikovQ_3)+\NovikovQ_1\NovikovQ_2+\NovikovQ_2\NovikovQ_3,
\end{aligned}
\end{equation}
\begin{equation}\label{eq:B3-borel-F3}
\begin{aligned}
 {\mathcal R_3}(L,\NovikovQ)={}&L_3+(1-\NovikovQ_3)\frac{L_2}{L_3}
       +(1-\NovikovQ_2)\frac{L_1L_3}{L_2}+(1-\NovikovQ_3)\frac{L_1}{L_3}
       +(1-\NovikovQ_1)\frac{L_3}{L_1}\\
 &+(1-\NovikovQ_1)(1-\NovikovQ_3)\frac{L_2}{L_1L_3}
       +(1-\NovikovQ_2)\frac{L_3}{L_2}+\frac{1-\NovikovQ_3}{L_3}.
\end{aligned}
\end{equation}
The relation for $i=3$ appears in
\cite[Example~4.2]{BrahmaHuangIkedaKounoYamaguchi}.

\subsubsection{{Type \texorpdfstring{$\mathrm{D}_4$}{D4}}}
We use
\[
 \begin{gathered}
 \varpi_1=\eps_1,\qquad \varpi_2=\eps_1+\eps_2,\\
 \varpi_3=\tfrac12(\eps_1+\eps_2+\eps_3-\eps_4),\qquad
 \varpi_4=\tfrac12(\eps_1+\eps_2+\eps_3+\eps_4).
 \end{gathered}
\]
The characters are
\begin{align*}
 \chi_1&=\sum_{k=1}^4(x^{\eps_k}+x^{-\eps_k}),\\
 \chi_2&=4+\sum_{1\leq k<\ell\leq4}
          (x^{\eps_k}+x^{-\eps_k})(x^{\eps_\ell}+x^{-\eps_\ell}),\\
 \chi_3&=\sum_{\substack{\sigma\in\{\pm1\}^4\\\prod_k\sigma_k=-1}}
          x^{\frac12\sum_{k=1}^4\sigma_k\eps_k},\qquad
 \chi_4=\sum_{\substack{\sigma\in\{\pm1\}^4\\\prod_k\sigma_k=1}}
          x^{\frac12\sum_{k=1}^4\sigma_k\eps_k}.
\end{align*}
The polynomials are
\begin{equation}\label{eq:D4-borel-F1}
\begin{aligned}
 {\mathcal R_1}(L,\NovikovQ)={}&L_1+(1-\NovikovQ_1)\frac{L_2}{L_1}
       +(1-\NovikovQ_2)\frac{L_3L_4}{L_2}
       +(1-\NovikovQ_3)\frac{L_4}{L_3}+(1-\NovikovQ_4)\frac{L_3}{L_4}\\
 &+(1-\NovikovQ_3)(1-\NovikovQ_4)\frac{L_2}{L_3L_4}
       +(1-\NovikovQ_2)\frac{L_1}{L_2}+\frac{1-\NovikovQ_1}{L_1},
\end{aligned}
\end{equation}
\begin{equation}\label{eq:D4-borel-F2}
\begin{aligned}
 {\mathcal R_2}(L,\NovikovQ)={}&L_2+\frac{1-\NovikovQ_2}{L_2}
       +(1-\NovikovQ_2)\frac{L_1^2+L_3^2+L_4^2}{L_2}\\
 &+L_2\left(\frac{(1-\NovikovQ_1)^2}{L_1^2}+\frac{(1-\NovikovQ_3)^2}{L_3^2}
                     +\frac{(1-\NovikovQ_4)^2}{L_4^2}\right)\\
 &+\left(1+\frac{1-\NovikovQ_2}{L_2}\right)
       \Bigl((1-\NovikovQ_2)\frac{L_1L_3L_4}{L_2}
             +(1-\NovikovQ_1)\frac{L_3L_4}{L_1}\\
 &\qquad{}+(1-\NovikovQ_3)\frac{L_1L_4}{L_3}+(1-\NovikovQ_4)\frac{L_1L_3}{L_4}\Bigr)\\
 &+(1+L_2)\Bigl((1-\NovikovQ_1)(1-\NovikovQ_3)(1-\NovikovQ_4)\frac{L_2}{L_1L_3L_4}
             +(1-\NovikovQ_3)(1-\NovikovQ_4)\frac{L_1}{L_3L_4}\\
 &\qquad{}+(1-\NovikovQ_1)(1-\NovikovQ_4)\frac{L_3}{L_1L_4}
             +(1-\NovikovQ_1)(1-\NovikovQ_3)\frac{L_4}{L_1L_3}\Bigr)\\
 &+4-2(\NovikovQ_1+\NovikovQ_2+\NovikovQ_3+\NovikovQ_4)+\NovikovQ_2(\NovikovQ_1+\NovikovQ_3+\NovikovQ_4),
\end{aligned}
\end{equation}
\begin{equation}\label{eq:D4-borel-F3}
\begin{aligned}
 {\mathcal R_3}(L,\NovikovQ)={}&L_3+(1-\NovikovQ_3)\frac{L_2}{L_3}
       +(1-\NovikovQ_2)\frac{L_1L_4}{L_2}
       +(1-\NovikovQ_4)\frac{L_1}{L_4}+(1-\NovikovQ_1)\frac{L_4}{L_1}\\
 &+(1-\NovikovQ_1)(1-\NovikovQ_4)\frac{L_2}{L_1L_4}
       +(1-\NovikovQ_2)\frac{L_3}{L_2}+\frac{1-\NovikovQ_3}{L_3},
\end{aligned}
\end{equation}
\begin{equation}\label{eq:D4-borel-F4}
\begin{aligned}
 {\mathcal R_4}(L,\NovikovQ)={}&L_4+(1-\NovikovQ_4)\frac{L_2}{L_4}
       +(1-\NovikovQ_2)\frac{L_1L_3}{L_2}
       +(1-\NovikovQ_3)\frac{L_1}{L_3}+(1-\NovikovQ_1)\frac{L_3}{L_1}\\
 &+(1-\NovikovQ_1)(1-\NovikovQ_3)\frac{L_2}{L_1L_3}
       +(1-\NovikovQ_2)\frac{L_4}{L_2}+\frac{1-\NovikovQ_4}{L_4}.
\end{aligned}
\end{equation}

In the nonequivariant specialization $x^\mu=1$,
the characters $(\chi_1,\ldots,\chi_n)$ become $(5,4)$ in type
$\mathrm{B}_2$, $(7,21,8)$ in type $\mathrm{B}_3$, and $(8,28,8,8)$
in type $\mathrm{D}_4$.

\section{Sums over subsets and signs in types
\texorpdfstring{$\mathrm B_n$, $\mathrm C_n$, and $\mathrm D_n$}{B, C, and D}}
\label{app:subset-Borel-generators}

By \eqref{eq:invariant-generators} and \eqref{eq:full-ideal}, we have
\[
 (\mathcal R_i(L,\NovikovQ)-\chi_i(x)\mid i\in I)
 =(\cP(f_i;y,\NovikovQ)-f_i^\vee(x)\mid i\in I).
\]
Write $F_i(z;\NovikovQ)$ for $\cP(f_i;y,\NovikovQ)$ in the coordinates
of \eqref{eq:Fi-app-comparison}.

Let $L_j=y^{-\varpi_j}$ as in \eqref{eq:Borel-line-variables}.
For $\lambda\in P$, write $z^\lambda$ for the corresponding monomial
in a copy of $\C[P]$, so that $z^\lambda z^\mu=z^{\lambda+\mu}$.
Put $m_j=\langle\alpha_j^\vee,\lambda\rangle$,
so that $\lambda=\sum_j m_j\varpi_j$. The change of coordinates is
\begin{equation}\label{eq:Fi-app-comparison}
 \begin{aligned}
 \NovikovQ_j&\longmapsto\NovikovQ_{\iota(j)},\qquad
 z^{\varpi_j}\longmapsto u_j:=\frac{L_{\iota(j)}}{1-\NovikovQ_{\iota(j)}},\\
 z^\lambda&\longmapsto\prod_{j=1}^n u_j^{m_j}
 =y^{-\iota\lambda}\prod_{j=1}^n(1-\NovikovQ_{\iota(j)})^{-m_j}.
 \end{aligned}
\end{equation}
Thus $(1-\NovikovQ_j)z^{\varpi_j}$ maps to $L_{\iota(j)}$.
We have $\iota(j)=j$
except in
odd type $\mathrm D_n$, where $\iota$ exchanges $n-1$ and $n$.
{At a non-spin node $i$, \eqref{eq:Fi-app-comparison} sends $F_i(z;\NovikovQ)$
to the coefficient $F_i(L,\NovikovQ)$ in \eqref{eq:Borel-generating-polynomial}.}
At a spin node $i$, $F_i(z;\NovikovQ)$ maps to $\mathcal R_{\iota(i)}$ by
\eqref{eq:fundamental-Borel-generators}.

Use the ordered alphabet
\begin{equation}\label{eq:Fi-app-alphabets}
 [1,\bar1]=
 \begin{cases}
  \{1<\cdots<n<0<\bar n<\cdots<\bar1\},&\mathrm B_n,\\
  \{1<\cdots<n<\bar n<\cdots<\bar1\},&\mathrm C_n,\mathrm D_n.
 \end{cases}
\end{equation}
For letters $a$ and $b$ with $a\le b$ in the order given in
\eqref{eq:Fi-app-alphabets}, we write $[a,b]$ for the set of all letters $c$
such that $a\le c\le b$.
Put $u_0=1$. By \eqref{eq:Fi-app-comparison}, we have
\begin{equation}\label{eq:Fi-app-monomials}
 z_k=z^{\varepsilon_k}\longmapsto
 \begin{cases}
 u_n^2/u_{n-1},&\mathrm B_n,\ k=n,\\
 u_{n-1}u_n/u_{n-2},&\mathrm D_n,\ k=n-1,\\
 u_k/u_{k-1},&\text{otherwise},
 \end{cases}
 \qquad z_{\bar k}=z_k^{-1}.
\end{equation}
In the notation of Appendix~\ref{app:Borel-generators}, the image of $z_k$ is $\ell_k^{-1}$
except for $z_n\mapsto\ell_n$ in odd type $\mathrm D_n$.
In type $\mathrm B_n$, set $z_0=1$.
In types $\mathrm B_n$ and $\mathrm D_n$, we use the notation
\begin{equation}\label{eq:Fi-app-spin-coordinate}
 \prod_{k=1}^n z_k^{\sigma_k/2}
 :=z^{\frac12\sum_{k=1}^n\sigma_k\varepsilon_k},
 \qquad \sigma\in\{\pm1\}^n.
\end{equation}
For the same $\sigma$, define
\begin{equation}\label{eq:Fi-app-spin-bulk}
 \gamma_\sigma(j)=
 \begin{cases}
  1-\NovikovQ_j,&\sigma_j=1,\quad\sigma_{j+1}=-1,\\
  1,&\text{otherwise},
 \end{cases}
 \qquad 1\le j<n.
\end{equation}
For $j=n$, see \eqref{eq:Fi-app-B-spin-terminal}
and \eqref{eq:Fi-app-D-spin-terminal}.

For $J\subseteq[1,\bar1]$, we have $\prod_{c\in J}z_c=z^\lambda$, where
$\lambda=\sum_{k=1}^n(\mathbf1_{\{k\in J\}}-\mathbf1_{\{\bar k\in J\}})\eps_k$.

\begin{proposition}[Non-spin nodes]\label{prop:Fi-app-subset-sum}
For $1\le i<n$ in type $\mathrm B_n$, $1\le i\le n$ in type $\mathrm C_n$,
and $1\le i\le n-2$ in type $\mathrm D_n$, we have
\begin{equation}\label{eq:Fi-app-subset-sum}
 F_i(z;\NovikovQ)=
 \sum_{\substack{J\subseteq[1,\bar1]\\|J|=i}}
 \left(\prod_{a\in[1,\bar1]}\zeta_J(a)\right)
 \prod_{a\in J}z_a ,
\end{equation}
where the factors $\zeta_J(a)$ are given in
\S\S\ref{subsec:Fi-app-B}--\ref{subsec:Fi-app-D}.
\end{proposition}

\begin{proof}
{Throughout the proof, write $a=\NovikovQ_{n-1}$ and $b=\NovikovQ_n$.}
Expand the matrix product in \eqref{eq:Borel-generating-polynomial}.
Write $\xi_j$ for the row index of $M_j^{\mathrm X_n}(u)$ for $j<n$,
and $\xi_n$ for that of the right boundary vector.
In type $\mathrm D_n$ with $n$ odd, \eqref{eq:Fi-app-comparison} exchanges $a$ and $b$ and sends $z_n$ to $\ell_n$.
We therefore interchange the $+$ and $-$ columns of \eqref{eq:Borel-D-matrix}
and the $+$ and $-$ entries of \eqref{eq:Borel-D-column}.
In type $\mathrm B_n$, first separate the term $-ub$ in each of rows
$0$ and $\pairlabel$ of \eqref{eq:Borel-B-column}.
Each of these terms selects only the letter $0$ at $j=n$.
For all other terms we use the following rule.
The index $0$ selects neither $j$ nor $\bar j$, as does $0^*$ in type $\mathrm C_n$.
The index $\pairlabel$ selects both and contributes $u^2z_jz_{\bar j}=u^2$.
In all three types, the indices $+$ and $-$ select $\bar j$ and $j$, respectively.
By \eqref{eq:Fi-app-monomials}, each selected letter $c$ contributes a factor $uz_{c}$.
Group the terms by the set $J$ of selected letters.
Each such term contains the factor $u^{|J|}\prod_{c\in J}z_c$.

In type $\mathrm B_n$, for $j\le n-2$ the second matrix in \eqref{eq:Borel-B-matrix}
gives a factor $1-\NovikovQ_j$ for each of the conditions
$j\in J,\ j+1\notin J$ and $\overline{j+1}\in J,\ \bar j\notin J$.
These factors give \eqref{eq:Fi-app-B-unbarred} and \eqref{eq:Fi-app-B-barred}.
If $0\notin J$, the same matrix gives the two factors at
$j=n-1$, and \eqref{eq:Borel-B-column} contributes $(1-b)^2$ when
$n\in J$ and $\bar n\notin J$, as in
\eqref{eq:Fi-app-B-last}--\eqref{eq:Fi-app-B-last-barred}.
If $0\in J$, the only nonzero contributions have $n,\bar n\notin J$.
Adding columns $0$ and $\pairlabel$ of the second matrix
in \eqref{eq:Borel-B-matrix} at $j=n-1$ and multiplying by $-b$ gives,
in row order,
$b(a-2),-2b,-2b(1-a),b(a-2)$, as in \eqref{eq:Fi-app-B-zero}.

In type $\mathrm C_n$, the upper left $4\times4$ block of the second matrix in
\eqref{eq:Borel-C-matrix} is the second matrix in \eqref{eq:Borel-B-matrix}.
Thus for $j<n$ we obtain a factor $1-\NovikovQ_j$ for each of the two conditions
$j\in J,\ j+1\notin J$ and $\overline{j+1}\in J,\ \bar j\notin J$.
Since the $0^*$-entry of the left boundary vector is zero,
\eqref{eq:Borel-C-matrix} shows that the first $0^*$ must follow $\pairlabel$
and that all subsequent indices are $0^*$.
The extra contribution occurs precisely when
$J\cap[p,\bar p]=\{p,\bar p\}$ for some $p<n$.
For such a $p$, the indices after $\xi_p=\pairlabel$ are either all $0$ or all $0^*$.
After factoring out $u^2$ at position $p$, the two choices contribute
$1-\NovikovQ_p$ and $\NovikovQ_p\cdots\NovikovQ_n$, respectively,
since the $0^*$-entry in \eqref{eq:Borel-C-column} is $\NovikovQ_n$.
Factoring out $1-\NovikovQ_p$
gives the first case of \eqref{eq:Fi-app-C-barred} with $j=p+1$.
The $-$ entry of \eqref{eq:Borel-C-column} contributes the factor
$\zeta_J(n)=1-\NovikovQ_n$ when $n\in J$ and $\bar n\notin J$, as in \eqref{eq:Fi-app-C-unbarred}.

In type $\mathrm D_n$, we have $M_j^{\mathrm D_n}(u)=M_j^{\mathrm B_n}(u)$
for $j\le n-2$, so \eqref{eq:Borel-B-matrix} gives
\eqref{eq:Fi-app-D-unbarred} and \eqref{eq:Fi-app-D-barred}.
At the half-spin nodes, write
$s,t,p,r$ for the indicators of $n-1,\overline{n-1},n,\bar n$ in $J$,
respectively. Except at $(\pairlabel,0)$ and $(0,\pairlabel)$, the
entry of the second matrix in \eqref{eq:Borel-D-matrix} is
{
\[
 (1-a)^{s(1-p)+r(1-t)}(1-b)^{s(1-r)+p(1-t)}.
\]
By \eqref{eq:Fi-app-D-half-spin-nodes} and \eqref{eq:Fi-app-D-last-barred},
this entry equals $\zeta_J(n-1)\zeta_J(n)\zeta_J(\bar n)$.}
For $J\cap[n-1,\overline{n-1}]=\{n-1,\overline{n-1}\}$ or $\{n,\bar n\}$,
the entries $(\pairlabel,0)$ and $(0,\pairlabel)$, respectively,
both equal $1-a-b$.
The factors in \eqref{eq:Fi-app-D-half-spin-nodes} already contribute
$(1-a)(1-b)$ and $1-b$, respectively.
This gives the first two cases of \eqref{eq:Fi-app-D-last-barred}.
Taking the coefficient of $u^i$ now gives \eqref{eq:Fi-app-subset-sum}.
\end{proof}

\subsection{Type \texorpdfstring{$\mathrm B_n$}{B(n)}}\label{subsec:Fi-app-B}
Let $n\ge2$. For $1\le j\le n-2$, put
\begin{equation}\label{eq:Fi-app-B-unbarred}
 \zeta_J(j)=
 \begin{cases}
  1-\NovikovQ_j,&j\in J,\quad j+1\notin J,\\
  1,&\text{otherwise}.
 \end{cases}
\end{equation}
For $2\le j\le n-1$, put
\begin{equation}\label{eq:Fi-app-B-barred}
 \zeta_J(\bar j)=
 \begin{cases}
  1-\NovikovQ_{j-1},&\bar j\in J,\quad\overline{j-1}\notin J,\\
  1,&\text{otherwise}.
 \end{cases}
\end{equation}
For $n$ and $\bar1$, set
\begin{equation}\label{eq:Fi-app-B-last}
 \zeta_J(n)=
 \begin{cases}
  (1-\NovikovQ_n)^2,&n\in J,\quad\bar n\notin J,\\
  1,&\text{otherwise},
 \end{cases}
 \qquad \zeta_J(\bar1)=1.
\end{equation}
For $n-1$ and $\bar n$, set 
\begin{equation}\label{eq:Fi-app-B-penultimate}
 \zeta_J(n-1)=
 \begin{cases}
  1-\NovikovQ_{n-1},&n-1\in J,\quad n,0\notin J,\\
  1,&\text{otherwise},
 \end{cases}
\end{equation}
and
\begin{equation}\label{eq:Fi-app-B-last-barred}
 \zeta_J(\bar n)=
 \begin{cases}
  1-\NovikovQ_{n-1},&\bar n\in J,\quad 0,\overline{n-1}\notin J,\\
  1,&\text{otherwise}.
 \end{cases}
\end{equation}
For the zero letter, set
\begin{equation}\label{eq:Fi-app-B-zero}
 \zeta_J(0)=
 \begin{cases}
  1,&0\notin J,\\[1mm]
  \NovikovQ_n(\NovikovQ_{n-1}-2),
  &J\cap[n-1,\overline{n-1}]
    \in\bigl\{\{0\},\{n-1,0,\overline{n-1}\}\bigr\},\\[2mm]
  -2\NovikovQ_n(1-\NovikovQ_{n-1}),
  &J\cap[n-1,\overline{n-1}]=\{n-1,0\},\\[2mm]
  -2\NovikovQ_n,
  &J\cap[n-1,\overline{n-1}]=\{0,\overline{n-1}\},\\[2mm]
  0,&\text{otherwise}.
 \end{cases}
\end{equation}

For the spin node, set
\begin{equation}\label{eq:Fi-app-B-spin-terminal}
 \gamma_\sigma(n)=
 \begin{cases}
  1-\NovikovQ_n,&\sigma_n=1,\\
  1,&\text{otherwise}.
 \end{cases}
\end{equation}
\begin{proposition}[Spin node in type $\mathrm B_n$]\label{prop:Fi-app-B-spin}
We have
\begin{equation}\label{eq:Fi-app-B-spin}
 F_n(z;\NovikovQ)=
 \sum_{\sigma\in\{\pm1\}^n}
 \left(\prod_{j=1}^n\gamma_\sigma(j)\right)
 \prod_{k=1}^n z_k^{\sigma_k/2}.
\end{equation}
\end{proposition}
We prove \Cref{prop:Fi-app-B-spin,prop:Fi-app-D-spin} together in \S\ref{subsec:Fi-app-D}.

\subsection{Type \texorpdfstring{$\mathrm C_n$}{C(n)}}\label{subsec:Fi-app-C}
Let $n\ge2$. For $1\le j\le n$, put
\begin{equation}\label{eq:Fi-app-C-unbarred}
 \zeta_J(j)=
 \begin{cases}
  1-\NovikovQ_j,&J\cap\{j,j+1\}=\{j\},\\
  1,&\text{otherwise},
 \end{cases}
 \qquad n+1:=\bar n.
\end{equation}
For $2\le j\le n$, put
\begin{equation}\label{eq:Fi-app-C-barred}
 \zeta_J(\bar j)=
 \begin{cases}
  \displaystyle 1+\frac{\NovikovQ_{j-1}\NovikovQ_j\cdots \NovikovQ_n}{1-\NovikovQ_{j-1}},
  &J\cap[j-1,\overline{j-1}]=\{j-1,\overline{j-1}\},\\[3mm]
  1-\NovikovQ_{j-1},&J\cap\{\bar j,\overline{j-1}\}=\{\bar j\},\\
  1,&\text{otherwise},
 \end{cases}
 \qquad\zeta_J(\bar1)=1.
\end{equation}
The factors in \eqref{eq:Fi-app-C-unbarred} and \eqref{eq:Fi-app-C-barred}
agree with those in \cite[Definitions~3.1 and~3.3]{KounoNaito}.
Thus, by \Cref{prop:Fi-app-subset-sum}, the substitution in
\Cref{rem:C-KN-comparison} sends Kouno--Naito's $F_i(z;\NovikovQ)$
to $\cP(f_i;y,\NovikovQ)$ for $1\le i\le n$.

\subsection{Type \texorpdfstring{$\mathrm D_n$}{D(n)}}\label{subsec:Fi-app-D}
Let $n\ge4$. For $1\le j\le n-2$, put
\begin{equation}\label{eq:Fi-app-D-unbarred}
 \zeta_J(j)=
 \begin{cases}
  1-\NovikovQ_j,&J\cap\{j,j+1\}=\{j\},\\
  1,&\text{otherwise}.
 \end{cases}
\end{equation}
For $2\le j\le n-1$, put
\begin{equation}\label{eq:Fi-app-D-barred}
 \zeta_J(\bar j)=
 \begin{cases}
  1-\NovikovQ_{j-1},&J\cap\{\bar j,\overline{j-1}\}=\{\bar j\},\\
  1,&\text{otherwise},
 \end{cases}
 \qquad\zeta_J(\bar1)=1.
\end{equation}
\begin{samepage}
At the half-spin nodes, set
\begin{equation}\label{eq:Fi-app-D-half-spin-nodes}
 \begin{aligned}
 \zeta_J(n-1)
 &=(1-\NovikovQ_{n-1})^{\mathbf1_{\{n-1\in J,\ n\notin J\}}}
   (1-\NovikovQ_n)^{\mathbf1_{\{n-1\in J,\ \bar n\notin J\}}},\\
 \zeta_J(n)
 &=(1-\NovikovQ_n)^{\mathbf1_{\{n\in J,\ \overline{n-1}\notin J\}}},
 \end{aligned}
\end{equation}
and
\begin{equation}\label{eq:Fi-app-D-last-barred}
 \zeta_J(\bar n)=
 \begin{cases}
  \displaystyle\frac{1-\NovikovQ_{n-1}-\NovikovQ_n}{(1-\NovikovQ_{n-1})(1-\NovikovQ_n)},
  &J\cap[n-1,\overline{n-1}]=\{n-1,\overline{n-1}\},\\[3mm]
  \displaystyle\frac{1-\NovikovQ_{n-1}-\NovikovQ_n}{1-\NovikovQ_n},
  &J\cap[n-1,\overline{n-1}]=\{n,\bar n\},\\[3mm]
  1-\NovikovQ_{n-1},
  &\begin{gathered}
    \bar n\in J,\quad\overline{n-1}\notin J,\\
    J\cap[n-1,\overline{n-1}]\ne\{n,\bar n\},
   \end{gathered}\\[2mm]
  1,&\text{otherwise}.
 \end{cases}
\end{equation}

\end{samepage}
For the half-spin nodes, set
\begin{equation}\label{eq:Fi-app-D-spin-terminal}
 \gamma_\sigma(n)=
 \begin{cases}
  1-\NovikovQ_n,&\sigma_{n-1}=1,\quad\sigma_n=1,\\
  1,&\text{otherwise}.
 \end{cases}
\end{equation}
\begin{proposition}[Half-spin nodes in type $\mathrm D_n$]\label{prop:Fi-app-D-spin}
For $i=n-1,n$, we have
\begin{equation}\label{eq:Fi-app-D-spin}
 F_i(z;\NovikovQ)=
 \sum_{\substack{\sigma\in\{\pm1\}^n\\
                 \prod_{k=1}^n\sigma_k=(-1)^{n-i}}}
 \left(\prod_{j=1}^n\gamma_\sigma(j)\right)
 \prod_{k=1}^n z_k^{\sigma_k/2}.
\end{equation}
\end{proposition}
\begin{proof}[Proof of \Cref{prop:Fi-app-B-spin,prop:Fi-app-D-spin}]
Put $\lambda_\sigma=\frac12\sum_k\sigma_k\eps_k$ and
$m_j=\langle\alpha_j^\vee,\lambda_\sigma\rangle$.
For every $j$, we have $m_j\in\{-1,0,1\}$ and
$\gamma_\sigma(j)=(1-\NovikovQ_j)^{\1_{\{m_j=1\}}}$.
Thus \eqref{eq:Fi-app-comparison} sends the summand indexed by $\sigma$ to
\[
 y^{-\iota\lambda_\sigma}
 \prod_j(1-\NovikovQ_{\iota(j)})^{\1_{\{m_j=1\}}-m_j}
 =y^{-\iota\lambda_\sigma}
 \prod_{j:\,m_j=-1}(1-\NovikovQ_{\iota(j)}).
\]
By \Cref{def:specialized-map}, this is the image of the $T_{\lambda_\sigma}$
term in \eqref{eq:expanded-B-spin} or \eqref{eq:expanded-D-spin}
under the specialization defining $\cP(f_i;y,\NovikovQ)$.
\end{proof}
\begin{remark}[Weights in types $\mathrm B_n$, $\mathrm C_n$, and $\mathrm D_n$]\label{rem:Borel-weight-support}
For $i\in I$, write $\cP(f_i;y,\NovikovQ)=\sum_{\mu\in P} b_\mu(\NovikovQ)y^\mu$.
Then
\[
 b_\mu(\NovikovQ)\ne0\ \Longrightarrow\ \mu\in\operatorname{conv}(W\varpi_i),
 \qquad b_{w\varpi_i}(0)=1\quad(w\in W).
\]
At a non-spin node, each exponent in the subset sum \eqref{eq:Fi-app-subset-sum}
has coordinates in $\{0,\pm1\}$ with at most $i$ nonzero entries. Extend its
support to $i$ indices and average over both signs on each added index.
This expresses the exponent as an average of signed sums of $i$ distinct
$\eps_j$, all in $W\varpi_i$ (in type $\mathrm D_n$, $i\le n-2$).
At the spin nodes the exponents in \eqref{eq:Fi-app-B-spin} and
\eqref{eq:Fi-app-D-spin} form $W\varpi_i$. The change of variables
\eqref{eq:Fi-app-comparison} acts on exponents by $-\iota={w_\circ}\in W$.
Finally, $\cP(f_i;y,0)=f_i(y)$, in which each $y^{w\varpi_i}$ has
coefficient $1$.
\end{remark}

\end{document}